\documentclass[reqno]{amsart}
\usepackage{amsmath,amsthm,amssymb,latexsym,fullpage,setspace,graphicx,float,xcolor,verbatim,mathtools,bm}
\usepackage{tikz-cd,tikz,pgfplots}
\usepackage[mode=buildnew]{standalone}
\usetikzlibrary{decorations.markings,math,positioning,graphs}
\usepackage[utf8]{inputenc}
\usepackage[english]{babel}
\usepackage[hidelinks]{hyperref}

\definecolor{myBlue}{RGB}{66,103,135}
\definecolor{myLightBlue}{RGB}{169,205,244}
\definecolor{myRed}{RGB}{242,95,93}
\definecolor{myOrange}{RGB}{249,154,90}
\definecolor{myTan}{RGB}{254,234,173}

\theoremstyle{plain}
\newtheorem{thm}{Theorem}[section]
\newtheorem{cor}[thm]{Corollary}
\newtheorem{lem}[thm]{Lemma}
\newtheorem{prop}[thm]{Proposition}

\theoremstyle{definition}
\newtheorem{defn}[thm]{Definition}
\newtheorem{eg}[thm]{Example}

\theoremstyle{remark}
\newtheorem{remark}[thm]{Remark}

\makeatletter
\@namedef{subjclassname@2020}{
  \textup{2020} Mathematics Subject Classification}
\makeatother

\title{Some metric theory of contracted Farey--Ostrowski expansions}
\author{Slade Sanderson}
\address{Mathematics Institute, University of Warwick, Coventry, CV4 7AL, UK}
\email{slade.sanderson@warwick.ac.uk}

\date{\today}

\def\F{
\mathcal{F}
}

\def\G{
\mathcal{G}
}

\begin{document}

\begin{abstract}
We introduce a new skew product of the Farey map (called the \emph{Farey--Ostrowski map}) which, for each $(x,y)\in[0,1]^2$ with $x$ irrational, generates a \emph{Farey--Ostrowski expansion} of $y$ governed by the Farey expansion of $x$.  Via a `dual' Farey--Ostrowski map---which itself generates `dual' Farey--Ostrowski expansions---we construct the natural extension of our map and obtain the explicit density of its infinite, absolutely continuous invariant measure.

Induced transformations of the natural extension themselves gives rise to `Ostrowski-like' expansions.  As examples, we recover (the natural extension of) the classical Ostrowski map and its expansions while also defining new, Ostrowski-like expansions driven by, e.g., Nakada's $\alpha$-continued fractions, Kraaikamp's $S$-expansions and the author's superoptimal continued fractions.  For our accelerated expansions, we prove inhomogeneous analogues of L\'evy's theorem and of the Doeblin--Lenstra conjecture from the theory of regular continued fractions.  Our metric results extend previous work of Ito and Nakada in the classical Ostrowski case.  
\end{abstract}

\newpage

\maketitle
\tikzset{->-/.style={decoration={markings,mark=at position #1 with {\arrow{>}}},postaction={decorate}}}

\section{Introduction}\label{sec: Introduction}

\subsection{Regular continued fractions and homogeneous Diophantine approximation}\label{subsec: Regular continued fractions and homogeneous Diophantine approximation}

It is well-known that the Gauss map $G:[0,1]\to[0,1]$ defined by $G(0)\coloneqq 0$ and $G(x)\coloneqq 1/x\ (\text{mod}\ 1)$, $x\neq 0$, produces the unique regular continued fraction ({\sc rcf}) expansion $[a_0;a_1,a_2,\dots]$ of each irrational $x$.  The {\sc rcf}-convergents $p_n/q_n=[a_0;a_1,\dots,a_n]$, where $\text{gcd}(p_n,q_n)=1$ and $q_n>0$, are fundamental in homogeneous Diophantine approximation.  For instance, they are classified (for $n>0$) as the \emph{best approximations}\footnote{These are called \emph{best approximations of the second kind} in \cite{K97}.} to $x$, meaning they are precisely the set of coprime integers $p$ and $q>0$ such that if $p'$ and $q'>0$ are  integers for which $|q'x-p'|<|qx-p|$, then $q'>q$ (\cite{K97}).  Letting $||\cdot||$ denote the distance to the nearest integer, this may be reformulated as $||q'x||<||qx||$ implies $q'>q$, i.e., the denominators of {\sc rcf}-convergents are precisely the integers providing the `best approximations' of the Kronecker sequence $qx\ (\text{mod}\ 1)$ to $0\sim 1$ in $S^1$.  Moreover, a classical result of Legendre from 1798 states that if $q|qx-p|<1/2$, then $p=p_n$ and $q=q_n$ for some $n$, i.e., any rational satisfying $|x-p/q|<1/2q^2$ must be a {\sc rcf}-convergent of $x$ (\cite{Le1798}).  Legendre's theorem may similarly be reformulated as $q||qx||<1/2$ implies $q=q_n$; the constant $1/2$ is optimal (meaning the statement no longer holds if $1/2$ is replaced by any smaller value) and is called \emph{Legendre's constant}.  

Several metrical results about {\sc rcf}s can be obtained via the dynamical system $([0,1],\mathcal{B},\mu_G,G)$, where $\mathcal{B}$ denotes the Borel $\sigma$-algebra\footnote{Throughout, $\mathcal{B}$ denotes the Borel $\sigma$-algebra on the appropriate domain, which will be clear by context.} on $[0,1]$ and $\mu_G$ the Gauss (probability) measure, which is ergodic, absolutely continuous with respect to Lebesgue measure\footnote{Similarly, $\lambda$ will denote Lebesgue measure restricted to the appropriate domain.} $\lambda$, $G$-invariant and has density $d\mu_G/d\lambda=1/((\log 2)(1+x))$; see \cite{DK2002B}.  For instance, using the pointwise ergodic theorem, one can prove L\'evy's classical theorem on the growth rate of $q_n$, which was originally shown via probabilistic arguments.
\begin{thm}[L\'evy 1936, \cite{L36}]\label{thm: levy}
For a.e.\footnote{Unless otherwise stated, all `almost every' (a.e.) statements are with respect to $\lambda$.}~$x\in\mathbb{R}$, 
\[\lim_{n\to\infty}\frac1n\log q_n=\frac{\pi^2}{12\log 2}.\]
\end{thm}

The map $G$ acts as the one-sided shift on {\sc rcf}-expansions, i.e., $G([0;a_1,a_2,\dots])=[0;a_2,a_3,\dots]$, so information about {\sc rcf}-expansions is `lost' after each iteration.  The explicit, planar natural extension $([0,1]^2,\mathcal{B},\mu_{\G},\G)$ of $([0,1],\mathcal{B},\mu_G,G)$ introduced in \cite{N1981} and \cite{NIT77} is an invertible dynamical system which retains this lost information.  The map $\G:[0,1]^2\to[0,1]^2$ is defined by $\G(x,x^*)\coloneqq(x,x^*)$ if $x=0$ and 
\begin{equation}\label{eqn: Gauss NE}
\G(x,x^*)\coloneqq \left(\frac1x-a(x),\frac{1}{x^*+a(x)}\right) \quad \text{if} \quad x\neq 0,
\end{equation}
where $a(x)\coloneqq\lfloor1/x\rfloor$, and $\mu_{\G}$ is the ergodic, absolutely continuous invariant probability (a.c.i.p.) with density $d\mu_{\G}/d\lambda=1/((\log2)(1+xx^*)^2)$.  If $(x,x^*)=([0;a_1,a_2,\dots],[0;a_1^*,a_2^*,\dots])$ (with the {\sc rcf}-expansion of $x^*$ finite or infinite), then 
\begin{equation}\label{eqn: NE of G a two-sided shift}
\G(x,x^*)=([0;a_2,a_3,\dots],[0;a_1,a_1^*,a_2^*,\dots]),
\end{equation}
i.e., $\G$ acts as a two-sided shift on {\sc rcf}-expansions.

The natural extension $\G$ is especially well-suited for the study of \emph{approximation coefficients} $q_n||q_nx||=q_n|q_nx-p_n|$, $n>0$.  This is a consequence of Perron's formula (\cite{P1950})
\begin{equation}\label{eqn: perron}
q_n||q_nx||=\frac{1}{[a_{n+1};{a_{n+2},a_{n+3},\dots}]+[0;a_n,a_{n-1},\dots,a_1]}
\end{equation}
and \eqref{eqn: NE of G a two-sided shift}.  Indeed, setting $(x_n,x_n^*)\coloneqq\G^n(x,0)=([0;a_{n+1},a_{n+2},\dots],[0;a_n,\dots,a_1])$, one finds 
\begin{equation}\label{eqn: approx. coeffs in terms of Gauss NE orbit}
q_n||q_nx||=\frac{1}{\frac1{x_n}+x_n^*}=\frac{x_n}{1+x_nx_n^*},
\end{equation}
and hence the approximation coefficients are determined by the $\G$-orbit of $(x,0)$.  With this observation, Bosma, Jager and Wiedijk proved in 1983 the so-called \emph{Doeblin--Lenstra conjecture}\footnote{This conjecture was made first by W.~Doeblin and later, independently, by H.~Lenstra; see \cite{DK2002B}.} on the limiting distribution of approximation coefficients:
\begin{thm}[Bosma--Jager--Wiedijk 1983, \cite{BJW83}]\label{thm: BJW}
For a.e.~$x\in\mathbb{R}$,
\[\lim_{n\to\infty}\frac1n\#\{0\le k<n\ |\ q_k||q_kx||<c\}=\begin{cases}
\frac{c}{\log 2}, & 0\le c\le \frac12,\\
\frac1{\log 2}(1-c+\log(2c)), & 1/2\le c\le 1,\\
\end{cases}\]
for any $c\in[0,1]$.
\end{thm}
\begin{remark}
The proof of this statement is almost a corollary of \eqref{eqn: approx. coeffs in terms of Gauss NE orbit} and the pointwise ergodic theorem applied to the natural extension $\G$.  However, the set of points $(x,0)$ leading to \eqref{eqn: approx. coeffs in terms of Gauss NE orbit} is a null set in $[0,1]^2$, so the ergodic theorem cannot be applied directly.  Bosma--Jager--Wiedijk first show that for a.e.~$x\in(0,1)$, the $\G$-orbit of $(x,0)$ still behaves like that of a `generic' point $(x,x^*)\in [0,1]^2$.  This is essentially due to the fact that for any irrational $x$, $\G$ uniformly contracts points in the fiber above $x$, i.e., $|\G^n(x,x_0^*)-\G^n(x,x_1^*)|\to 0$ uniformly.  (See also \cite{J86}, where Jager proves Theorem \ref{thm: BJW} by first showing that for a.e.~$x$, the $\G$-orbit of $(x,0)$ is $\mu_{\G}$-equidistributed in $[0,1]^2$; this is again due to the fact that $\G$ uniformly contracts fibers.)   
\end{remark}

\begin{remark}
The supremum $1/2$ of values $c$ for which the limiting distribution in Theorem \ref{thm: BJW} is linear is called the \emph{Lenstra constant}.  Note that the Lenstra constant coincides with the aforementioned Legendre constant.  Analogous constants can be defined for several other continued fraction expansions; in \cite{N10}, Nakada shows that it is often the case that when a Legendre constant exists, it coincides with the Lenstra constant.  
\end{remark}

The natural extension $\G$ can also be used to obtain elegant proofs and refinements of several classical results of, e.g., Borel, Hurwitz and Vahlen (\cite{B1903,H1891,V95}); see \cite{DK2002B} and the references therein for these and further applications.

\subsection{Extensions in two transverse directions}\label{subsec: Extensions in two transverse directions}

Several analogues of the results mentioned above have been shown to hold in various settings; we highlight two of these directions.

\subsubsection{Ostrowski expansions and inhomogeneous Diophantine approximation}\label{subsec: Ostrowski expansions and inhomogeneous Diophantine approxmation}

In \cite{I1986}, Ito considers a certain skew product $T$ of the Gauss map $G$ defined on the unit square $\Delta\coloneqq [0,1]^2$ (see \S\ref{sec: The (dual) Ostrowski map, (dual) Ostrowski expansions, and the natural extension} below for details).  Given an irrational $x$, the map $T$ generates a unique expansion of each $y\in[0,1]$ in terms of the {\sc rcf}-expansion $x=[0;a_1,a_2,\dots]$, namely
\begin{equation}\label{eqn: Ost. exp'n}
y=\sum_{n\ge 0}b_{n+1}|\theta_n|=\sum_{n\ge 0}(-1)^nb_{n+1}\theta_n,
\end{equation}
where $\theta_n\coloneqq \theta_n(x)\coloneqq q_nx-p_n$ and the integers $b_n$ satisfy (i) $0\le b_n\le a_n$ and (ii) if $b_n=a_n$, then $b_{n+1}=0$.

Using a `dual algorithm' $T^*$, Ito constructs the natural extension $(\bm \Delta,\mathcal{B},\bm \mu,\bm T)$ of $T$ and---via this natural extension---determines an explicit expression for the density of the unique, a.c.i.p.~$\mu$ for $T$.  The dual map $T^*$ is defined on a certain subset $\Delta^*\subset\mathbb{R}^2$, and---similar to $T$---given a positive irrational $x^*$, $T^*$ generates a unique expansion of $y^*\in[-x^*,1]$ in terms of the {\sc rcf}-expansion $[a_0^*;a_1^*,a_2^*,\dots]$ of $x^*$, namely
\begin{equation}\label{eqn: dual Ost. exp'n}
y^*=\sum_{n\ge 0}b_{n}^*\theta_{n-1}^*,
\end{equation}
where $\theta_n^*\coloneqq \theta_n(x^*)=q_n^*x^*-p_n^*$, with $p_n^*/q_n^*$ the $n^\text{th}$ {\sc rcf}-convergent of $x^*$ (and with the convention that $\theta_{-1}^*=-1$).  In this case the integers $b_n^*$ satisfy (i) $0\le b_n^*\le a_n^*$ and (ii) if $b_{n+1}^*=a_{n+1}^*$, then $b_n^*=0$.  The dual map $T^*$ also has a unique, a.c.i.p.~$\mu^*$ whose density is determined explicitly via $(\bm \Delta,\mathcal{B},\bm \mu,\bm T)$ (\cite{I1986}).

The maps $T$ and $T^*$ are called the \emph{Ostrowski map} and \emph{dual Ostrowski map}, respectively; the expansions \eqref{eqn: Ost. exp'n} and \eqref{eqn: dual Ost. exp'n} are called the \emph{Ostrowski expansion} of $y$ with respect to $x$ and the \emph{dual Ostrowski expansion} of $y^*$ with respect to $x^*$, respectively\footnote{
The expansion \eqref{eqn: dual Ost. exp'n} is often referred to as the Ostrowski expansion in the literature.  We choose to call this (and the underlying map $T^*$) the `dual' following the presentation of Ito and the fact that $T$ has a simpler definition than $T^*$; see \S\ref{sec: The (dual) Ostrowski map, (dual) Ostrowski expansions, and the natural extension}.}.  Loosely speaking, $T$ and $T^*$ are `dual' to one another in the following sense: $b_1\cdots b_n$ comes from an Ostrowski expansion if and only if $b_n\cdots b_1=b_1^*\cdots b_n^*$ comes from a dual Ostrowski expansion (see \cite{I1986} and \S\ref{subsec: The natural extension of the (dual) Ostrowski map} below for details).

While {\sc rcf}s are fundamental in homogeneous Diophantine approximation, (dual) Ostrowski expansions play an important role in inhomogeneous Diophantine approximation; see, e.g., \cite{RS92} for an overview as well as the more recent monograph \cite{BHV2020} and articles \cite{BL2023,BKLR2021}.  Indeed, setting 
\begin{equation}\label{eqn: Qn and Pn}
Q_n\coloneqq \sum_{j=0}^{n-1}(-1)^jb_{j+1}q_j \quad \text{and} \quad P_n\coloneqq \sum_{j=0}^{n-1}(-1)^jb_{j+1}p_j,
\end{equation}
one may rewrite \eqref{eqn: Ost. exp'n} as $y=\lim_{n\to \infty} (Q_nx-P_n)=\lim_{n\to \infty} Q_nx\ (\text{mod}\ 1)$.  Hence the Ostrowski expansion of $y$ with respect to $x$ gives a sequence\footnote{Throughout, $\mathbb{N}_+$ denotes the positive integers while $\mathbb{N}$ denotes the non-negative integers.} $(Q_nx)_{n\in\mathbb{N}_+}$ from $\{qx\}_{q\in\mathbb{Z}}$ with limit point $y$ in $S^1$.  Similarly, setting 
\begin{equation}\label{eqn: Qn^* and Pn^*}
Q_n^*\coloneqq \sum_{j=0}^{n}b_{j}^*q_{j-1}^* \quad \text{and} \quad P_n^*\coloneqq \sum_{j=0}^{n}b_{j}^*p_{j-1}^*.
\end{equation}
one may rewrite \eqref{eqn: dual Ost. exp'n} as $y^*=\lim_{n\to \infty} (Q_n^*x^*-P_n^*)=\lim_{n\to \infty} Q_n^*x^*\ (\text{mod}\ 1)$, and the dual Ostrowski expansion of $y^*$ with respect to $x^*$ gives a subsequence $(Q_n^*x^*)_{n\in\mathbb{N}_+}$ of the Kronecker sequence $(qx^*)_{q\in\mathbb{N}_+}$ with limit point $y^*$ in $S^1$.

In \cite{IN1988}, Ito and Nakada use the natural extension\footnote{That the natural extension of the dual $T^*$ is the inverse of the natural extension of $T$ is not explicitly stated in \cite{I1986} or \cite{IN1988}, but it is not difficult to check; see Remark \ref{rmk: bm T^*=bm T^{-1}} below.} $\bm T^*=\bm T^{-1}$ of $T^*$ to prove analogues of Theorems \ref{thm: levy} and \ref{thm: BJW} for dual Ostrowski expansions.  
\begin{thm}[Ito--Nakada 1988, \cite{IN1988}]\label{thm: Ito-Nakada's Levy and BJW}
For almost all $(x^*,y^*)$ with $x^*\in[0,1]$ and $y^*\in [-x^*,1-x^*]$,
\[\lim_{n\to\infty}\frac1n\log Q_n^*=\frac{\pi^2}{12\log2}\]
and
\[\lim_{n\to\infty}\frac{1}{n}\#\{0\le k<n\ |\ q_k^*||Q_k^*x^*-y^*||<c\}=c(2-c)\]
for any $c\in[0,1]$.
\end{thm}

\begin{remark}\label{rmk: limiting dist. gap}
Note that Ito and Nakada consider the limiting distribution of the quantities $q_k^*||Q_k^*x^*-y^*||$.  To our knowledge, the limiting distribution of $Q_k^*||Q_k^*x^*-y^*||$---which is in some sense a more `natural' analogue of the classical case (Theorem \ref{thm: BJW})---is not found in the existing literature.  An application of our results fills this gap; see Theorem \ref{thm: inhomogeneous BJW for Ostrowski} below.
\end{remark}

For further background and applications of the (dual) Ostrowski map/expansion to the combinatorics of words and to Sturmian sequences, see the survey \cite{B2001} and Chapter 6 of \cite{Fo2002}.

\subsubsection{The Farey map and mediant convergents}\label{subsubsec: The Farey map and mediant convergents}

The \emph{mediant convergents} (or simply \emph{mediants}) of an irrational $x$ are rationals of the form
\begin{equation}\label{eqn: mediants}
\frac{\lambda p_j+p_{j-1}}{\lambda q_j+q_{j-1}}, \qquad \lambda<a_{j+1}, \quad \lambda\in\mathbb{N}_+.
\end{equation}
Mediants are of interest as they satisfy another (though weaker) best approximation\footnote{The $p/q$ described are called \emph{best approximations of the first kind} in \cite{K97}.} property (\cite{K97}): if $p/q\in\mathbb{Q}$ with $q>0$ is such that for any $p'/q'\in\mathbb{Q}$ with $q'>0$, $|x-p'/q'|<|x-p/q|$ implies $q'>q$, then $p/q$ is a {\sc rcf}-convergent or mediant of $x$.  

As {\sc rcf}-convergents arise by truncating the {\sc rcf}-expansion of $x$, the set of all {\sc rcf}-convergents and mediants arise---via finite truncation---as \emph{Farey convergents} $u_n/s_n$ of the \emph{Farey expansion}
\begin{equation}\label{eqn: Farey expansion}
x=1-\varepsilon_1-\cfrac{(-1)^{\varepsilon_1}}{2-\varepsilon_2-\cfrac{(-1)^{\varepsilon_2}}{2-\varepsilon_3-\ddots}}
\end{equation}
(or \emph{Lehner expansion} of $x+1$; see \S\ref{subsubsec: Farey expansions} below and \cite{DK2000,DKS2025,lehner_94} for details).  Here each $\varepsilon_n\in\{0,1\}$ is determined by the orbit of $x$ under the Farey (tent) map $F:[0,1]\to[0,1]$ defined by
\[F(x)=\begin{cases}
\frac{x}{1-x}, & x\le 1/2,\\
\frac{1-x}{x}, & x> 1/2.
\end{cases}\] 
The dynamical system $([0,1],\mathcal{B},\mu_F,F)$ is conservative and ergodic, where $\mu_F$ is the unique (up to a positive scalar), infinite, $\sigma$-finite, absolutely continuous invariant measure (a.c.i.m.)~with density $d\mu_F/d\lambda=1/x$ (\cite{KMS2016}).  It is well-known that the Farey map is a `slow' version of the Gauss map (see, for instance, Example 11.4.2 of \cite{DK2021}):
\begin{prop}\label{prop: Gauss is jump trans. of Farey}
For any $x\neq 0$, $G(x)=F^{a(x)}(x)$ where $a(x)=\lfloor1/x\rfloor$.  In particular, the Gauss map $G$ is the jump transformation of the Farey map $F$ associated to the interval $(1/2,1]$. 
\end{prop}

In \cite{I1989}, Ito constructs the natural extension\footnote{Ito's natural extension map is defined on the unit square; the one given here is isomorphic to Ito's via the map $(x,x^*)\mapsto (x,1/(x^*+1))$.  While we shall not explicitly mention this below, the reader who consults \cite{I1989}\label{ftnt: Ito NE change of coords} and the later papers \cite{DKS2025,DKS2026} should have this isomorphism in mind.\label{fnt: Ito isomorphism}} $([0,1]\times[0,\infty),\mathcal{B},\mu_{\F},\F)$ of $([0,1],\mathcal{B},\mu_F,F)$, where $\F:[0,1]\times[0,\infty)\to[0,1]\times[0,\infty)$ is defined by
\begin{equation}\label{eqn: Ito's NE of Farey}
\F(x,x^*)\coloneqq \begin{cases}
\left(\frac{x}{1-x},x^*+1\right), & x\le 1/2,\\
\left(\frac{1-x}{x},\frac{1}{x^*+1}\right), & x> 1/2,
\end{cases}
\end{equation}
and $\mu_{\F}$ is the conservative, ergodic, infinite, $\sigma$-finite a.c.i.m.~with density $d\mu_{\F}/d\lambda=1/(1+xx^*)^2$.  By inducing on a particular subregion $R_0\subset [0,1]\times[0,\infty)$, Ito obtains a finite-measure dynamical system $(R_0,\mathcal{B},(\mu_{\F})|_{R_0},\F_{R_0})$ which naturally `extracts' the subsequence $(u_n^{R_0}/s_n^{R_0})_{n\ge 0}$ of Farey convergents consisting of all {\sc rcf}-convergents and \emph{nearest mediants}, i.e., those fractions in \eqref{eqn: mediants} with $\lambda=1$ or $a_{j+1}-1$.  With this induced system, Ito proves the following analogue of Theorems \ref{thm: levy} and \ref{thm: BJW}:
\begin{thm}[Ito 1989, \cite{I1989}]\label{thm: Ito's Levy and BJW}
For a.e.~$x\in (0,1)$, 
\[\lim_{n\to\infty}\frac1n\log s_n^{R_0}=\frac{\pi^2}{24\log 2}\]
and
\[\lim_{n\to\infty}\frac1n\#\{0\le k<n\ |\ s_k^{R_0}||s_k^{R_0}x||<c\}=\begin{cases}
\frac{c}{2\log 2}, & 0\le c\le 1,\\
\frac1{2\log 2}(2-c+2\log c), & 1\le c\le 2,\\
\end{cases}\]
for any $c\in[0,2]$.
\end{thm}

Using various methods, similar analogues of Theorems \ref{thm: levy} and \ref{thm: BJW} have been proven in, e.g., \cite{B1990,BY1996,J91,K1991}  for different subsequences of the Farey convergents $(u_n/s_n)_{n\ge 0}$.  All of these results---and more---find a unified treatment in \cite{DKS2025}, where the authors extend Ito's approach to more general induced systems $(R,\mathcal{B},(\mu_{\F})|_R,\F_R)$ which `extract' desired subsequences $(u_n^R/s_n^R)_{n\ge 0}$ of $(u_n/s_n)_{n\ge 0}$.  For instance, the {\sc rcf}-convergents $(p_n/q_n)_{n\ge 0}$ themselves form a subsequence of the Farey convergents $(u_n/s_n)_{n\ge 0}$, and these may be extracted by the induced system corresponding to $R_1=[0,1]^2$.  In \cite{BY1996}, Brown and Yin had earlier observed\footnote{Up to the isomorphism of Footnote \ref{fnt: Ito isomorphism}.} that in this case $(R_1,\mathcal{B},(\mu_{\F})|_{R_1},\F_{R_1})\cong([0,1]^2,\mathcal{B},\mu_{\G},\G)$, giving an analogue of Proposition \ref{prop: Gauss is jump trans. of Farey} on the level of natural extensions:
\begin{thm}[Brown--Yin 1996, \cite{BY1996}]\label{thm: Brown--Yin}
The natural extension $([0,1]^2,\mathcal{B},\mu_{\G},\G)$ of the Gauss map is an induced system of the natural extension $([0,1]\times[0,\infty),\mathcal{B},\mu_{\F},\F)$ of the Farey map.
\end{thm}
Brown and Yin remark that this theorem `gives an abstract justification of the statement that any result derived from [the Gauss map] $G$ or [its natural extension $\G$] can be obtained from [the Farey natural extension $\F$].'

\subsection{Farey--Ostrowski expansions}\label{subsec: Farey--Ostrowski expansions}

In this article, we introduce a map which simultaneously plays the role of both (i) a `slow, Farey' map to the Ostrowski map $T$ (Proposition \ref{prop: T_is_jump_trans}), and (ii) a `skew, Ostrowski' map to the Farey map $F$ (Remark \ref{rmk: F_O a skew product of F}).  For each $(x,y)\in\Omega\coloneqq\Delta=[0,1]^2$ with $x$ irrational, our \emph{Farey--Ostrowski map} $F_O:\Omega\to \Omega$ (defined in \eqref{eqn: F_O}) generates a unique \emph{Farey--Ostrowski expansion} of $y$ with respect to $x$,
\begin{equation}\label{eqn: Farey--Ostrowski expn}
y=\sum_{n\ge 0}\delta_{n+1}|\theta_{j_n}|,
\end{equation}
where the non-decreasing sequence of non-negative integers $(j_n)_{n\ge 0}$ and the digits $\delta_n\in\{0,1\}$ are determined by the $F_O$-orbit of $(x,y)$ (see \eqref{eqn: zn_epsn_deltn} and \eqref{eqn: j_n}).  Similar to the Ostrowski expansion,
\begin{equation}\label{eqn: Sn and Un}
S_n\coloneqq \sum_{k=0}^{n-1}(-1)^{j_k}\delta_{k+1}q_{j_k} \quad \text{and} \quad U_n\coloneqq \sum_{k=0}^{n-1}(-1)^{j_k}\delta_{k+1}p_{j_k}
\end{equation}
define integer sequences for which $y=\lim_{n\to\infty} (S_nx-U_n)=\lim_{n\to\infty}S_nx\ (\text{mod}\ 1)$.  These integers play the role of the Farey convergents $u_n/s_n$ of \S\ref{subsubsec: The Farey map and mediant convergents}, but for Ostrowski expansions:
\[\{S_n\}_{n\ge 0}=\{Q_j+(-1)^j\lambda q_j\ |\ \lambda\le b_{j+1},\ j,\lambda\in\mathbb{N}\}\]
and
\[\{U_n\}_{n\ge 0}=\{P_j+(-1)^j\lambda p_j\ |\ \lambda\le b_{j+1},\ j,\lambda\in\mathbb{N}\};\]
a more precise description is given in \eqref{eqn: U_n, S_n in terms of P_j, Q_j} below.  

We show that, like the Farey map $F$, the Farey--Ostrowksi map $F_O$ admits a unique (up to positive scalar), infinite, $\sigma$-finite, a.c.i.m.~$\nu$ (Theorem \ref{thm: existence_of_aci_measure}) and---following Ito's approach in \cite{I1986}---we determine explicitly the density of $\nu$ by constructing the natural extension $(\bm \Omega,\mathcal{B},\bm \nu,\bm F_O)$ of $(\Omega,\mathcal{B},\nu,F_O)$.  
\begin{thm}\label{thm: density_of_acim_of_F_O}
The a.c.i.m.~$\nu$ of the Farey--Ostrowski map $F_O$ has density 
\[\frac{d\nu}{d\lambda}=\begin{cases}
\frac{1}{x}+\frac1{x^2},\ & x\ge y,\\
\frac{1}{x},\ & x<y.\\
\end{cases}\]
\end{thm}

Our natural extension is similarly built using $F_O$ and a \emph{dual Farey--Ostrowski map} $F_O^*:\Omega^*\to\Omega^*$ (defined in \eqref{eqn: F_O^* explicit}), where $\Omega^*$ is the set of $(x^*,y^*)\in\mathbb{R}^2$ such that $x^*\ge 0$ and $-x^*\le y^*\le 1$.  For each $x^*$ irrational, the dual map $F_O^*$ generates a \emph{dual Farey--Ostrowski expansion}
\begin{equation}\label{eqn: dual Farey--Ostrowski expn}
y^*=\sum_{n\ge 1}\delta_n^*\theta_{j_n^*}^*,
\end{equation}
where the non-decreasing sequence of integers $(j_n^*)_{n\ge 0}$ and the digits $\delta_n^*\in\{0,1\}$ are determined by the $F_O^*$-orbit of $(x^*,y^*)$ (see \eqref{eqn: zn_epsn_deltn_dual} and \eqref{eqn: j_n^*}).  Setting 
\begin{equation}\label{eqn: Sn^* and Un^*}
S_n^*\coloneqq \sum_{k=1}^{n}\delta_{k}^*q_{j_k^*}^* \quad \text{and} \quad U_n^*\coloneqq \sum_{k=1}^{n}\delta_{k}^*p_{j_k^*}^*,
\end{equation}
one has $y^*=\lim_{n\to\infty}(S_n^*x^*-U_n^*)=\lim_{n\to\infty} S_n^*x^*\ (\text{mod}\ 1)$.  The dual Farey--Ostrowski map and expansions satisfy similar analogies as noted above for the Farey--Ostrowski map/expansions; see \S\ref{sec: The dual Farey--Ostrowski map}.  In particular, the integers $S_n^*$ and $U_n^*$ play the role of Farey convergents for dual Ostrowski expansions:
\[\{S_n^*\}_{n\ge 0}=\{Q_j^*+\lambda q_j^*\ |\ \lambda\le b_{j+1}^*,\ j,\lambda\in\mathbb{N}\}\]
and
\[\{U_n^*\}_{n\ge 0}=\{P_j^*+\lambda p_j^*\ |\ \lambda\le b_{j+1}^*,\ j,\lambda\in\mathbb{N}\};\]
see \eqref{eqn: S_n^*, U_n^* in terms of Q_j^*, P_j^*} below.  

\begin{remark}\label{rmk: Farey--Ost. Diophantine motivation}
We shall see in Proposition \ref{prop: negative Legendre thm. for Ostrowski} that while the quantities $|S_n|\cdot ||S_nx-y||$ and $S_n^* ||S_n^*x^*-y^*||$ can---in general---be arbitrarily large, they can also be arbitrarily small, \emph{even for $S_n\notin\{Q_j\}_{j\ge 0}$ and $S_n^*\notin \{Q_j^*\}_{j\ge 0}$ not coming from (dual) Ostrowski expansions}.\footnote{The integers $S_n^*$ appear in Theorem 2 of \cite{CRS1994}, where the authors consider subsequences of positive integers $q$ realising $\liminf_{q>0}q ||qx-y||$.  They claim that their result is implicit in work of Cassels (\cite{C1954}) and is stated in equivalent forms by Descombes (\cite{D1956a,D1956b}) and S\'os (\cite{S1958}), but---as Komatsu remarks in \cite{K1997}---`the links between the expansion they actually use and the cited results are not at all clear.'
}  In particular, the (dual) Ostrowski expansion does not satisfy a `Legendre-type' theorem analogous to {\sc rcf}s: there is no $c>0$ such that $|Q|\cdot ||Qx-y||<c$ implies $Q=Q_n$ (nor $Q^* ||Q^*x^*-y^*||<c$ implies $Q^*=Q_n^*$).  The integers $Q=S_n$ and $Q^*=S_n^*$ coming from (dual) Farey--Ostrowski expansions furnish (for some $n$) counterexamples of \emph{very good approximations} which do not come from (dual) Ostrowski expansions, further motivating our interest in the (dual) Farey--Ostrowski map.  See also \cite{BI2009} on the failure of the Ostrowski expansion to provide `best left approximations' to $y$.
\end{remark}

The Farey--Ostrowski natural extension $\bm F_O$ is both a `Farey-analogue' of the Ostrowski natural extension $\bm T$ and an `Ostrowski-analogue' of the Farey natural extension $\F$.  For instance, the Farey natural extension $\F$ is a factor of the Farey--Ostrowski natural extension $\bm F_O$ (Remark \ref{rmk: Farey NE a factor of F_O NE}), just as the Gauss natural extension $\G$ is a factor of the Ostrowski natural extension $\bm T$ (Remark \ref{rmk: Gauss NE a factor of Ost NE}).  Moreover, the Ostrowski natural extension $\bm T$ is an induced transformation of the Farey--Ostrowski natural extension $\bm F_O$ (Theorem \ref{thm: Brown-Yin analogue}), just as the Gauss natural extension $\G$ is an induced transformation of the Farey natural extension $\F$ (Theorem \ref{thm: Brown--Yin}).  

\begin{remark}\label{rmk: Farey and Ostrowski results derived from F_O NE}
As with the aforementioned statement of Brown and Yin, these facts imply that any result derived from the Farey natural extension $\F$ (and hence the Gauss map $G$ or its natural extension $\G$) or from the Ostrowski map $T$ or its natural extension $\bm T$ can be obtained from the Farey--Ostrowski natural extension $\bm F_O$.
\end{remark}

Like in the Ostrowski case, the natural extension of the dual Farey--Ostrowski map $F_O^*$ is the inverse $\bm F_O^*=\bm F_O^{-1}$ of the natural extension of the Farey--Ostrowksi map $F_O$ (Lemma \ref{lem: F_O_NE_map_bijective}).  Building on the statement prior to Remark \ref{rmk: Farey and Ostrowski results derived from F_O NE}, we consider general induced transformations $(\bm R,\mathcal{B},\bm \nu_R,\bm F_{O,\bm R})$ and $(\bm R,\mathcal{B},\bm \nu_R,\bm F_{O,\bm R}^*)$ where $\bm \nu_R=\bm \nu|_{\bm R}$, $\bm F_{O,\bm R}=(\bm F_O)|_{\bm R}$ and $\bm F_{O,\bm R}^*=(\bm F_O^*)|_{\bm R}$ for any measurable $\bm R\subset\bm \Omega$ with $0<\bm \nu(\bm R)<\infty$.   As in \cite{DKS2025,I1989}, these induced systems naturally `extract' subsequences $(S_n^{\bm R})_{n\ge 0}$, $(U_n^{\bm R})_{n\ge 0}$, $(S_n^{*,\bm R})_{n\ge 0}$, $(U_n^{*,\bm R})_{n\ge 0}$ of the integers $(S_n)_{n\ge 0}$, $(U_n)_{n\ge 0}$, $(S_n^*)_{n\ge 0}$, $(U_n^*)_{n\ge 0}$, respectively, coming from (dual) Farey--Ostrowski expansions.  We prove the following inhomogeneous analogue of L\'evy's theorem:
\begin{thm}\label{thm: simplified inhom. Levy}
For a.e.~$(x,y)\in\Omega$ and a.e.~$(x^*,y^*)\in\Omega^*$,
\[\lim_{n\to\infty}\frac1n\log |S_n^{\bm R}|=\lim_{n\to\infty}\frac1n\log S_n^{*,\bm R}=\frac{\pi^2}{12\bm\nu(\bm R)}\]
for any relatively compact $\bm R\subset\bm \Omega$ with $\bm\nu(\bm R)>0$ and $\bm \nu(\partial \bm R)=0$.
\end{thm}
\begin{remark}
For the particular region $\bm R$ for which the induced transformation $\bm F_{O,\bm R}$ is the Ostrowski natural extension $\bm T$, we recover the integers $S_n^{\bm R}=Q_n$, $U_n^{\bm R}=P_n$, $S_n^{*,\bm R}=Q_n^*$ and $U_n^{*,\bm R}=P_n^*$ of the (dual) Ostrowski expansion, so this result extends the first statement of Ito and Nakada's theorem; see \S\ref{subsubsec: (Dual) Ostrowski expansions}.
\end{remark}

We likewise obtain inhomogeneous analogues of the Doeblin--Lenstra conjecture (cf.~Theorem \ref{thm: BJW} the second statements of Theorems \ref{thm: Ito-Nakada's Levy and BJW} and \ref{thm: Ito's Levy and BJW}): 
\begin{thm}\label{thm: simplified inhom. BJW}
For a.e.~$(x,y)\in\Omega$ and a.e.~$(x^*,y^*)\in\Omega^*$,
\[\lim_{n\to\infty}\frac1{n}\#\left\{0\le k<n \mid |S_k^{\bm R}|\cdot||S_k^{\bm R}x-y||<c \right\}
\quad \text{and} \quad
\lim_{n\to\infty}\frac1{n}\#\left\{0\le k<n \mid S_k^{*,\bm R}||S_k^{*,\bm R}x^*-y^*||<c \right\}\]
both exist and equal the same quantity (depending only on $c$ and $\bm R$) for any $c>0$ and any relatively compact $\bm R\subset\bm \Omega$ with $\bm\nu(\bm R)>0$ and $\bm \nu(\partial \bm R)=0$.  
\end{thm}

The quantity asserted in the previous result is the $\bm \nu_{\bm R}$-measure of a certain subregion of $\bm R$ determined by $c$ (Theorem \ref{thm: general limiting distributions}).  As a corollary of this, we obtain explicit limiting distributions of $|Q_n|\cdot ||Q_nx-y||$ and $Q_n^*||Q_n^*x^*-y^*||$ for (dual) Ostrowski expansions; see Remark \ref{rmk: limiting dist. gap} above and Theorem \ref{thm: inhomogeneous BJW for Ostrowski} below. 

\subsubsection{Inhmogeneous Perron formulas and relative equidistribution}\label{subsubsec: Inhmogeneous Perron formulas and relative equidistribution}
 
Some of the main tools in the proof of Theorem \ref{thm: simplified inhom. BJW} are inhomogenous `Perron-like' formulas that allow us to express $|S_n^{\bm R}|\cdot||S_n^{\bm R}x-y||$ and $S_n^{*,\bm R}||S_n^{*,\bm R}x^*-y^*||$ in terms of the $\bm F_O$-orbit of $\bm z=(x,y,0,0)$ and the $\bm F_O^*$-orbit of $\bm z^*=(0,0,x^*,y^*)$, respectively (Theorem \ref{thm: approx. of (dual) Farey--Ostrowski expns in terms of orbit} and Remark \ref{rmk: distance to nearest integer for large n}).  However, as in Bosma, Jager and Wiedijk's proof of the classical Doeblin--Lenstra conjecture, the fact that $\bm z$ and $\bm z^*$ belong to $\bm \nu$-null sets prevents us from directly applying ergodic theorems to such points.  In our setting, we face the further obstacle of an infinite measure space.  Inspired by Jager's proof of Theorem \ref{thm: BJW}, we prove in Theorem \ref{thm: NE rel. equid.} that for a.e.~$(x,y)\in \Omega$ and a.e.~$(x^*,y^*)\in\Omega^*$, the $\bm F_O$-orbit of $\bm z=(x,y,0,0)$ and the $\bm F_O^*$-orbit of $\bm z^*=(0,0,x^*,y^*)$ are \emph{$\bm \nu$-relatively equidistributed}---a generalisation of equidistribution due to Gerl (\cite{G1971A}) which concerns sequences in possibly non-compact, infinite measure spaces.  This result---together with the first statement of Theorem \ref{thm: Ito-Nakada's Levy and BJW}---is also central to our proof of Theorem \ref{thm: simplified inhom. Levy}. 

Theorem \ref{thm: NE rel. equid.} is a consequence of a more general relative equidistribution result (for precise assumptions and definitions, see \S\ref{subsubsec: Proof of Theorem ref{thm: general rel. equid. thm}} below).  Recycling notation, let $(X,\mathcal{B},m,T)$ be a factor of a conservative, ergodic, (possibly infinite) measure-preserving system $(\bm X,\mathcal{B},\bm m,\bm T)$ with factor map $\bm \varphi:\bm X\to X$.  We prove:

\begin{thm}\label{thm: general rel. equid. thm}
If $\bm T$ uniformly contracts fibers, then for $m$-a.e.~$x$ in the factor space $X$, the orbit $(\bm T^n(\bm x))_{n\ge 0}$ is $\bm m$-relatively equidistributed for any $\bm x$ in the fiber $\bm \varphi^{-1}(\{x\})\subset \bm X$ above $x$.
\end{thm}

\begin{remark}\label{rmk: applications of general rel. equid. thm}
The proof of Theorem \ref{thm: general rel. equid. thm} closely follows that of Theorem 4.8 of \cite{DKS2025} (together with the corrigendum \cite{DKS2025_cor}) concerning the Farey map $F$ and its natural extension $\F$; see Remark \ref{rmk: on Thm. 4.8 of DKS} below.  We include a proof both (i) for completeness and (ii) due to the fact that this general statement may be of independent interest, as it applies to a broad collection of number-theoretic dynamical systems and their natural extensions.  By \cite{AS2019}, these include not only the Farey and Gauss maps, but also: Ralston's continued fraction map (\cite{R2014}); Nakada's $\alpha$-continued fraction maps (\cite{N1981}); Rosen's continued fraction maps (\cite{BKS2000,R1954}); Chan's continued fraction map (\cite{Ch2004}); Hurwitz's complex continued fraction map (\cite{H1887,N1976}); and multidimensional continued fraction algorithms such as Brun's and Selmer's (\cite{AN1993,B1958,S1961}; see Remark \ref{rmk: on AS examples} below).
\end{remark}

\subsection{Contracted Farey--Ostrowski expansions}\label{subsec: Contracted Farey--Ostrowski expansions}

In 1855, Seidel introduced an acceleration technique called \emph{contraction}, which---under mild assumptions---allows one to produce from a given (generalised) continued fraction a new continued fraction whose convergents are any prescribed subsequence of the original convergents (\cite{S1855}).  In \cite{DKS2026}, contraction is coupled with the induced systems $(R,\mathcal{B},(\mu_{\F})|_R,\F_R)$ from \cite{DKS2025} to define \emph{contracted Farey expansions} whose convergents are precisely the subsequences $(u_n^R/s_n^R)_{n\ge 0}$ mentioned in \S\ref{subsubsec: The Farey map and mediant convergents} above.  

The authors show that one can determine the contracted Farey expansion of $x$ without any a priori knowledge of the Farey expansion of $x$: the digits of the contracted Farey expansion are expressed solely in terms of the orbit of $(x,0)$ under the induced map $\F_R$.  In this sense, each of the induced systems $(R,\mathcal{B},(\mu_{\F})|_R,\F_R)$ gives a continued fraction algorithm, and the authors show that several existing continued fraction algorithms are realised in this framework.  For instance, for each $0<\alpha\le 1$, the natural extension of Nakada's $\alpha$-continued fraction map is realised with explicitly given $R$ (cf.~\cite{KSS2012}).  This one-parameter family of maps contains the regular (Gauss), Minnigerode's nearest integer (\cite{M1873}) and Hurwitz's singular (\cite{H1889}) continued fraction algorithms.  Moreover, Kraaikamp's family of $S$-expansions (\cite{K1991})---which itself contains Minkowski's diagonal (\cite{M1900}), Bosma's optimal (\cite{B1987}) and the natural extensions of Nakada's $\alpha$-continued fraction algorithms for $1/2\le \alpha\le 1$---are also realised by inducing $\F$.  Hence the above remark of Brown and Yin---that any result derived from the Gauss system can be derived from $\F$---extends \emph{to each of these (families of) algorithms}.

In \cite{S2026}, the author considers a certain subfamily of contracted Farey expansions\footnote{These ideas are technically applied to the natural extension $\G$ of the Gauss map, but by Theorem \ref{thm: Brown--Yin} above, they may also be seen within the Farey natural extension $\F$.  This is done in the thesis \cite{S2025}.}---called \emph{superoptimal continued fractions}---which improve in various ways on Bosma's optimal continued fractions.  In particular, for any $0<\varepsilon\le 1/2$, one may specify an induced region $R$ such that for a.e.~$x$, the convergents $(u_n^R/s_n^R)_{n\ge 0}$ of the contracted Farey expansion are \emph{precisely} the rationals $p/q$ for which $q|qx-p|=q||qx||<\varepsilon$.  Essentially due a classical theorem of Hurwitz (\cite{H1891}), when $\varepsilon\ge 1/\sqrt{5}$, `a.e.~$x$' may be replaced by `every irrational $x$' in the previous sentence (Corollary 3.9 of \cite{S2026}).  Superoptimal continued fractions also contain (and improve on) Minkowski's diagonal continued fractions, which are realised when $\varepsilon=1/2$.

For any $\bm R\subset\bm \Omega$ with non-empty interior, we likewise apply Seidel's contraction technique to produce---for a.e.~$(x,y)\in\bm\Omega$---a contracted Farey expansion of $x$ with convergents $u_n^{\bm R}/s_n^{\bm R}$ `extracted' by the induced system $(\bm R,\mathcal{B},\bm \nu_{\bm R},\bm F_{O,\bm R})$.  Moreover, we obtain a series---called a \emph{contracted Farey--Ostrowski expansion}---converging to $y$ whose partial series are precisely $S_n^{\bm R}x-U_n^{\bm R}$.  Hence each of our induced systems defines an `Ostrowski-like' expansion of $y$.  A similar construction holds for the dual case.  

From the remarks above (and the fact that the Farey natural extension $\F$ is a factor of the Farey--Ostrowski natural extension $\bm F_O$), we thus obtain Ostrowski-like expansions `driven by' the dynamics of each of the aforementioned (families of) continued fraction algorithms.  Moreover, using our inhomogeneous Perron formulas, we obtain for any $\varepsilon>0$ an algorithm such that, for a.e.~$(x,y)$, the contracted Farey--Ostrowski expansion satisfies $|S_n^{\bm R}|\cdot ||S_n^{\bm R}x-y||<\varepsilon$ for each $n$, and similarly in the dual case.

\subsection{Organisation}\label{subsec: Organisation}

This paper is organised as follows.  We recall the definitions and basic facts about the (dual) Ostrowski map and expansion in \S\ref{sec: The (dual) Ostrowski map, (dual) Ostrowski expansions, and the natural extension}.  In \S\ref{sec: The Farey--Ostrowski map}, we define our Farey--Ostrowski map $F_O$ and show how it produces both Farey and Farey--Ostrowksi expansions, and likewise in \S\ref{sec: The dual Farey--Ostrowski map} for the dual map $F_O^*$ and dual expansions.  Both maps are employed in \S\ref{sec: The natural extension of the (dual) Farey--Ostrowski map} to produce the natural extension $(\bm \Omega,\mathcal{B},\bm \nu, \bm F_O)$ of $(\Omega,\mathcal{B},\nu,F_O)$ (and similarly in the dual case).  The natural extension is used to compute the density from Theorem \ref{thm: density_of_acim_of_F_O}, and we likewise compute the density of the unique (up to positive scalar), $\sigma$-finite, a.c.i.m.~$\nu^*$ for the dual map $F_O^*$ (Theorem \ref{thm: invariant measure and NE of dual FO}).  Our inhomogeneous Perron formulas---relating the Diophantine quantities $|S_n|\cdot ||S_nx-y||$ and $S_n^*||S_n^*x^*-y^*||$ to orbits under $\bm F_O$ and $\bm F_O^*$, respectively---are given in \S\ref{subsec: (Inhomogeneous) Perron formulas}.  We introduce our induced transformations in \S\ref{sec: Inducing contractions} and show how these can be used to produce the contracted (dual) Farey expansions and contracted (dual) Farey--Ostrowski expansions described in \S\ref{subsec: Contracted Farey--Ostrowski expansions}.  Section \ref{sec: Metric theory} concerns the metric theory of our expansions.  We prove the aforementioned general relative equidistribution result (Theorem \ref{thm: general rel. equid. thm}) and apply this to orbits under the Farey--Ostrowski natural extension and its dual (Theorem \ref{thm: NE rel. equid.}).  This latter result is used to prove our inhomogeneous analogues of L\'evy's theorem and---together with our inhomogenous Perron formulas---the Doeblin--Lenstra conjecture (Theorems \ref{thm: simplified inhom. Levy} and \ref{thm: simplified inhom. BJW}); these statements are contained in the broader statements of Theorems \ref{thm: inhomog. Levy} and \ref{thm: general limiting distributions}, respectively.  Several computations are included in an appendix (\S\ref{Appendix}). 

\bigskip 

{\noindent \bf Acknowledgements.}  
The author thanks Val\'erie Berth\'e for many helpful discussions and suggestions that greatly improved this article.  

This project was supported by: the ERC grant DynAMiCs (101167561); the Symbolic Dynamics and Arithmetic Expansions (SymDynAr) Project, co-funded by ANR (ANR-23-CE40-0024) and FWF (I 6750); and the EPSRC grant Computational Ergodic Theory, Hyperbolic Geometry and Spectral Theory (UKRI2026).  This work was also partially supported by the Simons Foundation grant (award no. SFI-MPS-T-Institutes-00010825) and from State Treasury funds as part of a task commissioned by the Minister of Science and Higher Education under the project `Organization of the Simons Semesters at the Banach Center - New Energies in 2026-2028' (agreement no. MNiSW/2025/DAP/491).

\begin{center}
    \includegraphics[width=0.8\textwidth]{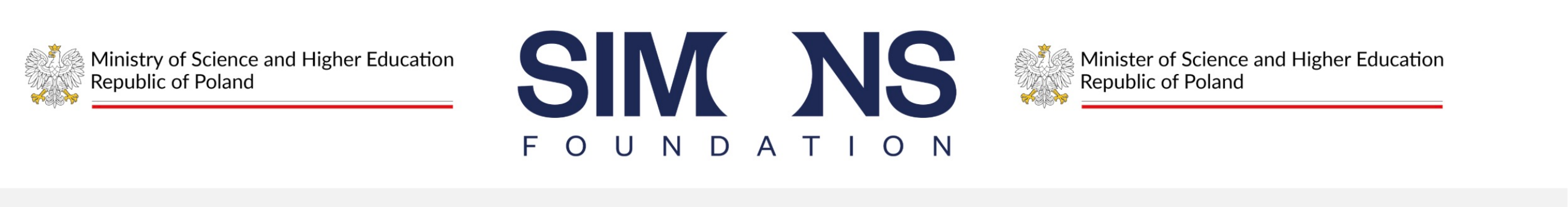}
\end{center}

\section{The (dual) Ostrowski map, (dual) Ostrowski expansions, and the natural extension}\label{sec: The (dual) Ostrowski map, (dual) Ostrowski expansions, and the natural extension}

\subsection{The Ostrowski map and Ostrowski expansions}\label{subsec: The Ostrowski map and Ostrowski expansions}

\begin{figure}[t]
\includestandalone[width=.3\textwidth]{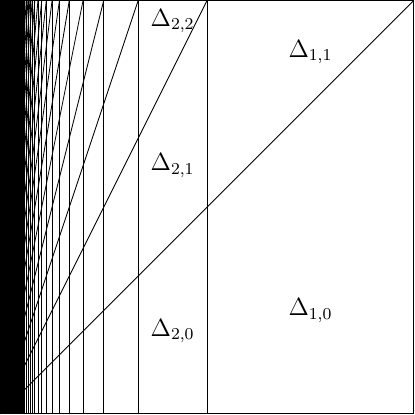}
\caption{The fundamental partition of $\Delta$ for the Ostrowski map $T$.} 
\label{fig: fund_partn_T}
\end{figure}

We define and recall some basic facts about the Ostrowski map $T$ and Ostrowski expansions \eqref{eqn: Ost. exp'n}; for details, see \cite{I1986}.  For $a,b\in\mathbb{Z}$, set
\[B_{a,b}\coloneqq\begin{pmatrix}
0 & 0 & 1\\
0 & 1 & b\\
1 & 0 & a
\end{pmatrix}.\]
Note that $\det (B_{a,b})=-1$, and 
\[B_{a,b}^{-1}=\begin{pmatrix}
-a & 0 & 1\\
-b & 1 & 0\\
1 & 0 & 0
\end{pmatrix}.\]
Set $\Delta\coloneqq [0,1]^2$ and define $a,b:\Delta\setminus (\{0\}\times [0,1])\to \mathbb{N}$, where for $z=(x,y)\in \Delta$ with $x\neq 0$,  
\begin{equation}\label{eqn: a and b}
a(z)\coloneqq \left\lfloor\frac1x\right\rfloor \quad \text{and} \quad b(z)\coloneqq \left\lfloor\frac{y}{x}\right\rfloor.
\end{equation}
Notice that $a(z)\ge 1$ and $0\le b(z)\le a(z)$.  Now, for each $a\in\mathbb{N}_+$ and $b\in\{0,1,\dots,a\}$, define
\begin{equation}\label{eqn: Delta_ab}
\Delta_{a,b}\coloneqq \left\{z\in \Delta \mid a(z)=a \ \text{and}\ b(z)=b\right\}=\left\{z=(x,y)\in \Delta\ \middle|\ \frac{1}{a+1}<x\le \frac{1}{a}\ \text{and}\ bx\le y<(b+1)x\right\};
\end{equation}
see Figure \ref{fig: fund_partn_T}.

\begin{remark}
Throughout, for a matrix $A=(a_{ij})_{i,j\in\{1,2,3\}}\in\mathrm{GL}_3\mathbb{R}$ and point $z=(x,y)\in \mathbb{R}^2$ for which $a_{31}x+a_{32}y+a_{33}\neq 0$, we let $A\cdot z$ denote the action of $A$ on $z$ via homography, i.e., 
\[A\cdot z\coloneqq\left(\frac{a_{11}x+a_{12}y+a_{13}}{a_{31}x+a_{32}y+a_{33}},\frac{a_{21}x+a_{22}y+a_{23}}{a_{31}x+a_{32}y+a_{33}}\right).\]
\end{remark}

The \emph{Ostrowski map} $T:\Delta\to \Delta$ is defined by $T(0,y)\coloneqq (0,y)$ and
\begin{equation*}
T(z)\coloneqq B_{a,b}^{-1}\cdot z=\left(\frac1x-a,\frac{y}{x}-b\right), \qquad z=(x,y)\in\Delta_{a,b}.
\end{equation*}
For $z=(x,y)\in \Delta$ with $x$ irrational and $n\in\mathbb{N}$, let 
\[a_{n+1}=a_{n+1}(z)\coloneqq a(T^n(z)) \quad \text{and} \quad b_{n+1}=b_{n+1}(z)\coloneqq b(T^n(z)).\]
The digits $a_{n+1}$ yield the {\sc rcf}-expansion $x=[0;a_1,a_2,\dots]$ while the digits $b_{n+1}$ yield the \emph{Ostrowski expansion} \eqref{eqn: Ost. exp'n} of $y$ with respect to $x$.  One can show that $T$ maps the interior of $\Delta_{a,b}$ diffeomorphically onto the interior of (i) $\Delta$ if $b<a$ or (ii) $\cup_{a'} \Delta_{a',0}$ if $b=a$.  In particular, this implies that the sequences $(a_n)_{n>0}$ and $(b_n)_{n>0}$ satisfy (i) $0\le b_n\le a_n$ and (ii) if $b_n=a_n$, then $b_{n+1}=0$; see \cite{I1986}.  For $n\in\mathbb{N}_+$, set
\[\mathcal{A}_T(n)\coloneqq\{(a_1(z)\cdots a_n(z),b_1(z)\cdots b_n(z)) \mid z\in\Delta\}\subset \mathbb{N}_+^n\times \mathbb{N}^n,\]
and let $\mathcal{A}_T\coloneqq\cup_n\mathcal{A}_T(n)$ denote the set of all \emph{$T$-admissible words}.  Statistical properties of such words can be obtained from the pointwise ergodic theorem together with the following:

\begin{thm}[Theorem 1 and Corollary to Theorem 2, \cite{I1986}]\label{thm: Ostrowski invariant measure}
The Ostrowski map admits an a.c.i.p.~$\mu$ which is equivalent to Lebesgue.  Moreover, the dynamical system $(\Delta,\mathcal{B},\mu,T)$ is exact (and hence ergodic).  The density of $\mu$ is
\[\frac{d\mu}{d\lambda}=\begin{cases}
\frac1{2\log 2}\frac{x+3}{(1+x)^2}, & y<x,\\
\frac1{2\log 2}\frac{x+2}{(1+x)^2}, & y\ge x.
\end{cases}\]
\end{thm}

Ito determines the density $d\mu/d\lambda$ after constructing the natural extension of $(\Delta,\mathcal{B},\mu,T)$ (\cite{I1986}; see also \S\ref{subsec: The natural extension of the (dual) Ostrowski map} below).  

\subsection{The dual Ostrowski map and dual Ostrowski expansions}\label{subsec: The dual Ostrowski map and dual Ostrowski expansions}

\begin{figure}[t]
\includestandalone[width=.172\textwidth]{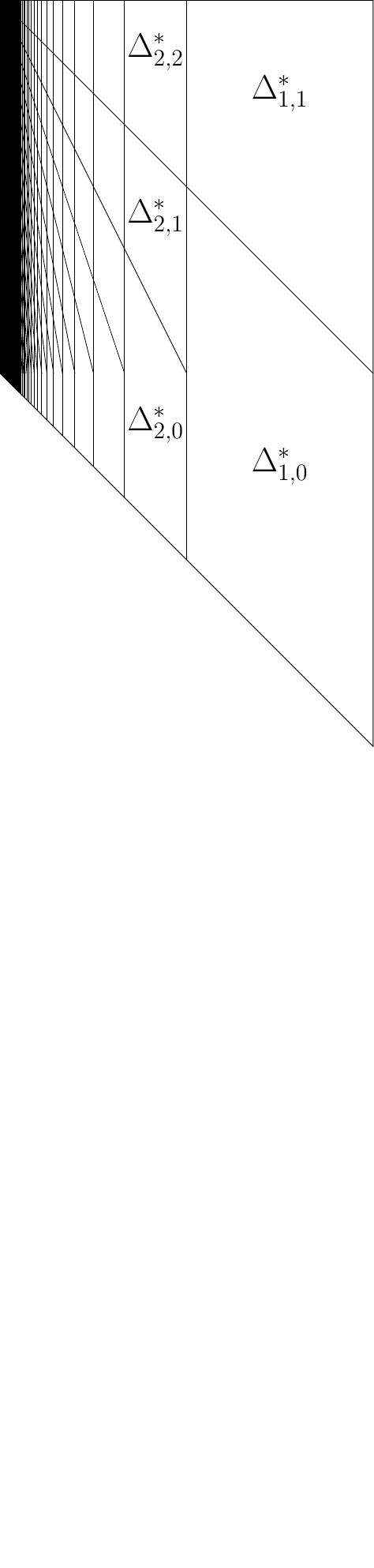}
\hspace{30pt}
\includestandalone[width=.55\textwidth]{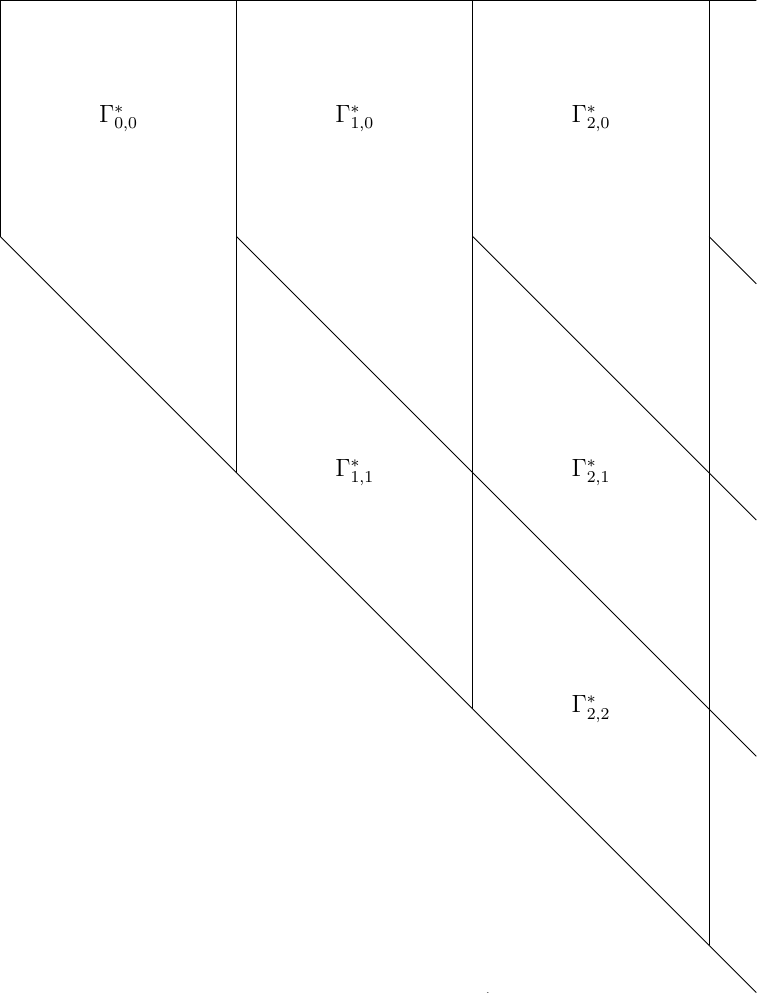}
\caption{Left: The fundamental partition of $\Delta^*$ for the dual Ostrowski map $T^*$.  Right: The region $\Gamma^*$ and its subregions $\Gamma_{a,b}^*$.}
\label{fig: Delta^* and Gamma^*}
\end{figure}

For $a,b\in\mathbb{Z}$, set
\[B_{a,b}^*\coloneqq\begin{pmatrix}
0 & 0 & 1\\
0 & -1 & b\\
1 & 0 & a
\end{pmatrix}.\]
Note that $\det (B_{a,b}^*)=1$, and 
\[(B_{a,b}^*)^{-1}=\begin{pmatrix}
-a & 0 & 1\\
b & -1 & 0\\
1 & 0 & 0
\end{pmatrix}.\]
Set $\Delta^*\coloneqq \{z^*=(x^*,y^*) \mid 0\le x^*\le 1,\ -x^*\le y^*\le 1\}$, and define $a^*,b^*:\Delta^*\setminus (\{0\}\times [0,1])\to \mathbb{N}$ by
\[a^*(z^*)\coloneqq \left\lfloor\frac1{x^*}\right\rfloor \quad \text{and} \quad b^*(z^*)\coloneqq \max\left(\left\lfloor\frac1{x^*}\right\rfloor-\left\lfloor\frac{1-y^*}{x^*}\right\rfloor,0\right).\]
Notice that $a^*(z^*)\ge 1$ and $0\le b^*(z^*)\le a^*(z^*)$.  Now, for each $a\in\mathbb{N}_+$ and $b\in\{0,1,\dots,a\}$, define
\begin{align}\label{eqn: Delta^a_b^*}
\Delta_{a,b}^*\coloneqq & \left\{z^*\in \Delta^* \mid a^*(z^*)=a \ \text{and}\ b^*(z^*)=b\right\}\\
=&\begin{cases}\left\{z^*=(x^*,y^*)\in \Delta^*\ \middle|\ \frac{1}{a+1}<x^*\le \frac{1}{a}\ \text{and}\ 1-(a-b+1)x^*< y^*\le 1-(a-b)x^*\right\}, & b>0,\\
\left\{z^*=(x^*,y^*)\in \Delta^*\ \middle|\ \frac{1}{a+1}<x^*\le \frac{1}{a}\ \text{and}\ y^*\le 1-ax^*\right\}, & b=0;
\end{cases}\notag
\end{align}
see the left-hand side of Figure \ref{fig: Delta^* and Gamma^*}.

The \emph{dual Ostrowski map} $T^*:\Delta^*\to \Delta^*$ is defined by $T^*(0,y^*)\coloneqq (0,y^*)$ and
\begin{equation*}
T^*(z^*)\coloneqq (B_{a,b}^*)^{-1}\cdot z^*=\left(\frac1{x^*}-a,b-\frac{y^*}{x^*}\right), \qquad z^*=(x^*,y^*)\in \Delta_{a,b}^*.
\end{equation*}
While dual Ostrowski expansions are typically defined for $(x^*,y^*)\in \Delta^*$ (or the subset for which $y^*\le 1-x^*$), it will be useful below to have a larger domain.  Set $\Gamma^*\coloneqq\{(x^*,y^*)\in \mathbb{R}^2 \mid x^*\ge 0, -x^*\le y^*\le 1\}$, and for $z^*=(x^*,y^*)\in\Gamma^*$, let
\[a_0^*=a_0^*(z^*)\coloneqq \lfloor x^*\rfloor \quad \text{and} \quad b_0^*=b_0^*(z^*)\coloneqq \max(a_0^*-\lfloor x^*+y^*\rfloor,0).\]
Define
\begin{align}\label{eqn: Gamma_ab^*}
\Gamma_{a,b}^*&\coloneqq \{z^*\in\Gamma^* \mid (a_0^*(z^*),b_0^*(z^*))=(a,b)\}\\
&=\begin{cases}
\{z^*=(x^*,y^*)\in\Gamma^* \mid a\le x^*<a+1\ \text{and}\ a-b-x^*\le y^*<a-b+1-x^*\}, & b>0,\\
\{z^*=(x^*,y^*)\in\Gamma^* \mid a\le x^*<a+1\ \text{and}\ a-x^*\le y^*\}, & b=0;
\end{cases}\notag
\end{align}
see the right-hand side of Figure \ref{fig: Delta^* and Gamma^*}.  For $z^*\in\Gamma^*$ with $x^*$ irrational, set $z_0^*=(x_0^*,y_0^*)\coloneqq (x^*-a_0^*,y^*+b_0^*)\in \Delta^*$, and for $n\in\mathbb{N}$, let
\[a_{n+1}^*=a_{n+1}^*(z^*)\coloneqq a^*((T^*)^n(z_0^*)) \quad \text{and} \quad b_{n+1}^*=b_{n+1}^*(z^*)\coloneqq b^*((T^*)^n(z_0^*)).\]
The digits $a_{n+1}^*$ yield the {\sc rcf}-expansion $x^*=[a_0^*;a_1^*,a_2^*,\dots]$ while the digits $b_{n+1}^*$ yield the \emph{dual Ostrowski expansion} \eqref{eqn: dual Ost. exp'n} of $y^*$ with respect to $x^*$.
\begin{remark}\label{rmk: theta_n^* depends on fractional part}
It is not difficult to check that $\theta_n(x^*)=\theta_n(x_0^*)$ for all $n$, i.e., the quantities $\theta_n^*$ in \eqref{eqn: dual Ost. exp'n} only depend on the fractional part of $x^*$.
\end{remark}

One can show that $T^*$ maps the interior of $\Delta_{a,b}^*$ diffeomorphically onto the interior of (i) $\Delta^*\setminus \cup_{a'}\Delta_{a',a'}^*$ if $b>0$ or (ii) $\Delta^*$ if $b=0$.  In particular, this implies that the sequences $(a_n^*)_{n>0}$ and $(b_n^*)_{n>0}$ satisfy (i) $0\le b_n^*\le a_n^*$ and (ii) if $b_{n+1}^*=a_{n+1}^*$, then $b_n^*=0$; see \cite{I1986}.  For $n\in\mathbb{N}_+$, set
\[\mathcal{A}_T^*(n)\coloneqq\{(a_1^*(z^*)\cdots a_n^*(z^*),b_1^*(z^*)\cdots b_n^*(z^*)) \mid z^*\in\Delta^*\}\subset \mathbb{N}_+^n\times \mathbb{N}^n,\]
and let $\mathcal{A}_T^*\coloneqq\cup_n\mathcal{A}_T^*(n)$ denote the set of all \emph{$T^*$-admissible words}.  As with $T$, statistical properties of $T^*$-admissible words can be derived from the following result, which is obtained through the natural extension of $(\Delta,\mathcal{B},\mu,T)$:

\begin{thm}[Corollary to Theorem 2, \cite{I1986}]\label{thm: dual Ostrowski invariant measure}
The dual Ostrowski map admits an ergodic, a.c.i.p.~$\mu^*$ which is equivalent to Lebesgue.  The density of $\mu^*$ is
\[\frac{d\mu^*}{d\lambda}=\begin{cases}
\frac1{2\log 2}\frac{x^*+2}{(1+x^*)^2}, & y^*<1-x^*,\\
\frac1{2\log 2}\frac{1}{(1+x^*)^2}, & y^*\ge 1-x^*.
\end{cases}\]
\end{thm}

\subsection{The natural extension of the (dual) Ostrowski map}\label{subsec: The natural extension of the (dual) Ostrowski map}

\begin{figure}[t]
\includestandalone[width=1\textwidth]{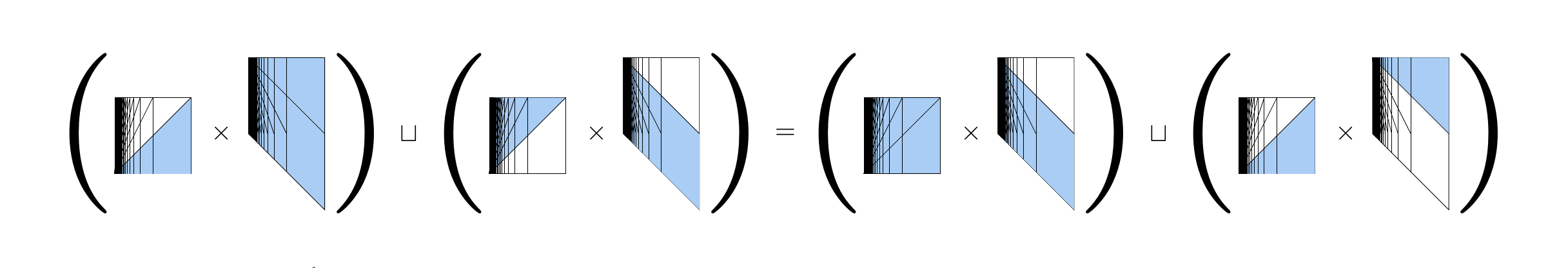}
\caption{Schematic representation of the natural extension domain $\bm\Delta$ as defined in \eqref{eqn: bm Delta}.  The symbols $\times$ and $\sqcup$ connote Cartesian products and disjoint unions, respectively.}\label{fig: natl_extn_T_schematic}
\end{figure}

The map $T^*$ is dual to $T$ in the following sense: 
\[(a_1\cdots a_n,b_1\cdots b_n)\in\mathcal{A}_T \quad \iff \quad (a_n\cdots a_1,b_n\cdots b_1)\in\mathcal{A}^*_T;\]
see \cite{I1986} and (part (a) of) Definition 27 of \cite{S2000}.  Using this duality, Ito constructs the natural extension $(\bm{\Delta},\mathcal{B},\bm{\mu},\bm{T})$ of $(\Delta,\mathcal{B},\mu,T)$.  Letting
\begin{align*}
\Delta_D\coloneqq&\{(x,y)\in \Delta \mid y<x\},  &\Delta_U\coloneqq& \Delta\setminus\Delta_D,\\
\Delta^*_D\coloneqq& \{(x^*,y^*)\in\Delta^* \mid y^*\le 1-x^*\},  &\Delta^*_U\coloneqq& \Delta^*\setminus \Delta^*_D
\end{align*}
(here `D' and `U' represent `down' and `up,' respectively), the natural extension domain is defined as
\begin{equation}\label{eqn: bm Delta}
\bm{\Delta}\coloneqq (\Delta_D\times \Delta^*)\sqcup (\Delta_U\times \Delta^*_D)=(\Delta\times \Delta^*_D)\sqcup (\Delta_D\times \Delta^*_U);
\end{equation}
see the schematic representation in Figure \ref{fig: natl_extn_T_schematic}.  
The map $\bm{T}:\bm{\Delta}\to\bm{\Delta}$ is defined for $(z,z^*)=(x,y,x^*,y^*)\in \bm{\Delta}$ by $\bm T(0,y,x^*,y^*)\coloneqq (0,y,x^*,y^*)$ and
\[\bm{T}(z,z^*)\coloneqq (B_{a,b}^{-1}\cdot z,B_{a,b}^*\cdot z^*)=\left(\frac1x-a,\frac{y}{x}-b,\frac{1}{x^*+a},\frac{b-y^*}{x^*+a}\right), \qquad z\in \Delta_{a,b},\]
and $\bm{\mu}$ is the $\bm{T}$-invariant probability measure with density
\begin{equation}\label{eqn: bm mu density}
\frac{d\bm{\mu}}{d\lambda}=\frac{1}{(\log 2)(1+xx^*)^3}.
\end{equation}
Computing marginal densities, Ito obtains the expressions for $d\mu/d\lambda$ and $d\mu^*/d\lambda$ in Theorems \ref{thm: Ostrowski invariant measure} and \ref{thm: dual Ostrowski invariant measure}.

\begin{remark}\label{rmk: Gauss NE a factor of Ost NE}
The natural extension $\G$ of the Gauss map from \eqref{eqn: Gauss NE} is obtained as a factor of $\bm T$ via the projection $(x,y,x^*,y^*)\mapsto (x,x^*)$.
\end{remark}

In \cite{IN1988}, Ito and Nakada use the natural extension $(\bm \Delta,\mathcal{B},\bm \mu,\bm T^*)$ of $(\Delta^*,\mathcal{B},\mu^*,T^*)$ to obtain metrical results (Theorem \ref{thm: Ito-Nakada's Levy and BJW} above) on dual Ostrowski expansions \eqref{eqn: dual Ost. exp'n}.  Here $\bm T^*:\bm \Delta\to \bm \Delta$ is defined for $(z,z^*)=(x,y,x^*,y^*)\in\bm \Delta$ by $\bm T^*(x,y,0,y^*)\coloneqq (x,y,0,y^*)$ and
\[\bm T^*(z,z^*)\coloneqq (B_{a,b}\cdot z,(B_{a,b}^*)^{-1}\cdot z^*)=\left(\frac{1}{x+a},\frac{y+b}{x+a},\frac{1}{x^*}-a,b-\frac{y^*}{x^*}\right), \qquad z^*\in \Delta_{a,b}^*,\]
and $\bm \mu$ is the invariant measure defined by \eqref{eqn: bm mu density}.  

\begin{remark}\label{rmk: bm T^*=bm T^{-1}}
While not explicitly stated in \cite{I1986} or \cite{IN1988}, $\bm T^*=\bm T^{-1}$ is the inverse of $\bm T$.  This follows from the definitions of these maps and the easily verified fact that if $\bm T(z_0,z_0^*)=(z_1,z_1^*)$, then $(a(z_0),b(z_0^*))=(a^*(z_1),b^*(z_1^*))$.
\end{remark}

Notice that if $(z,z^*)=(x,y,x^*,y^*)\in\bm \Delta$ with {\sc rcf}-expansion $x=[0;a_1,a_2,\dots]$ and Ostrowski expansion $y=\sum_{n\ge 0}b_{n+1}|\theta_n|$, then
\[\bm T^n(z,z^*)=\left((B_{a_1,b_1}\cdots B_{a_n,b_n})^{-1}\cdot z,(B_{a_n,b_n}^*\cdots B_{a_1,b_1}^*)\cdot z^*\right).\]
Similarly, if $(z,z^*)=(x,y,x^*,y^*)\in\bm \Delta$ with {\sc rcf}-expansion $x^*=[0;a_1^*,a_2^*,\dots]$ and dual Ostrowski expansion $y^*=\sum_{n\ge 0}b_{n+1}^*\theta_n^*$, then
\[(\bm T^*)^n(z,z^*)=\left((B_{a_n^*,b_n^*}\cdots B_{a_1^*,b_1^*})\cdot z,(B_{a_1^*,b_1^*}^*\cdots B_{a_n^*,b_n^*}^*)^{-1}\cdot z^*\right).\]
The entries of these four matrix products---which are needed below---can be determined explicitly; proofs of the following statements are included in the appendix (Lemmas \ref{lem: product of B_ab's} and \ref{lem: product of B_ab^*'s}).  

\begin{lem}\label{lem: product of B_ab's and B_ab^*'s}
With notation as above, for each $n\ge 1$, 
\[B_{a_1,b_1}\cdots B_{a_n,b_n}=\begin{pmatrix}
p_{n-1} & 0 & p_n\\
\alpha_{n-1} & 1 & \alpha_n\\
q_{n-1} & 0 & q_n\\
\end{pmatrix}
\quad \text{and} \quad 
B_{a_n,b_n}^*\cdots B_{a_1,b_1}^*=\begin{pmatrix}
p_{n-1} & 0 & q_{n-1}\\
(-1)^{n-1}P_n & (-1)^n & (-1)^{n-1}Q_n\\
p_n & 0 & q_n\\
\end{pmatrix},
\]
where $p_n/q_n$ denotes the $n^\text{th}$ {\sc rcf}-convergent of $x$, $P_n$ and $Q_n$ are the integers defined by \eqref{eqn: Qn and Pn}, and $\alpha_n\coloneqq p_nQ_n-q_nP_n$, $n\ge 0$.  Moreover,
\[
B_{a_1^*,b_1^*}^*\cdots B_{a_n^*,b_n^*}^*=\begin{pmatrix}
p_{n-1}^* & 0 & p_n^*\\
\alpha_{n-1}^* & (-1)^n & \alpha_n^*\\
q_{n-1}^* & 0 & q_n^*\\
\end{pmatrix}
\quad \text{and} \quad
B_{a_n^*,b_n^*}\cdots B_{a_1^*,b_1^*}=\begin{pmatrix}
p_{n-1}^* & 0 & q_{n-1}^*\\
P_n^* & 1 & Q_n^*\\
p_n^* & 0 & q_n^*\\
\end{pmatrix},
\]
where $p_n^*/q_n^*$ denotes the $n^\text{th}$ {\sc rcf}-convergent of $x^*$, $P_n^*$ and $Q_n^*$ are the integers defined by \eqref{eqn: Qn^* and Pn^*}, and $\alpha_n^*\coloneqq p_n^*Q_n^*-q_n^*P_n^*$, $n\ge 0$.
\end{lem}

\section{The Farey--Ostrowski map}\label{sec: The Farey--Ostrowski map}

In this section, we introduce the Farey--Ostrowksi map and show how it produces expansions of the form \eqref{eqn: Farey--Ostrowski expn}.  In \S\ref{subsec: The Farey--Ostrowski map and its dynamics}, we define our map $F_O$ and note that it is both (i) a skew product of the Farey map $F$ (Remark \ref{rmk: F_O a skew product of F}) like the Ostrowski map $T$ is a skew product of the Gauss map $G$ and (ii) a `deceleration' of the Ostrowski map $T$ (Proposition \ref{prop: T_is_jump_trans}) like the Farey map $F$ is a `deceleration' of the Gauss map $G$.  Moreover, we prove the existence and uniqueness (up to a positive scalar) of an a.c.i.m.~$\nu$ for $F_O$ (Theorem \ref{thm: existence_of_aci_measure}).  In \S\ref{subsec: Farey and Farey--Ostrowski expansions}, we show how $F_O$ simultaneously produces---for each $(x,y)\in[0,1]^2$ with $x$ irrational---the Farey expansion \eqref{eqn: Farey expansion} of $x$ and the Farey--Ostrowski expansion \eqref{eqn: Farey--Ostrowski expn} of $y$ with respect to $x$.

\subsection{The Farey--Ostrowski map and its dynamics}\label{subsec: The Farey--Ostrowski map and its dynamics}

\subsubsection{The Farey--Ostrowski map}\label{subsubsec: The Farey--Ostrowski map}

For each $(\varepsilon,\delta)\in\{0,1\}^2$, set
\begin{equation}\label{eqn: M_eps,delt}
M_{\varepsilon,\delta}\coloneqq \begin{pmatrix}1-\varepsilon & 0 & \varepsilon\\ (1-\varepsilon)\delta & 1 & \varepsilon\delta\\ 1 & 0 & 1\end{pmatrix}
=\begin{cases}
\left(\begin{smallmatrix}
1 & 0 & 0\\
0 & 1 & 0\\
1 & 0 & 1
\end{smallmatrix}\right), & (\varepsilon,\delta)=(0,0),\\
\\[-10pt]
\left(\begin{smallmatrix}
1 & 0 & 0\\
1 & 1 & 0\\
1 & 0 & 1
\end{smallmatrix}\right), & (\varepsilon,\delta)=(0,1),\\
\\[-10pt]
\left(\begin{smallmatrix}
0 & 0 & 1\\
0 & 1 & 0\\
1 & 0 & 1
\end{smallmatrix}\right), & (\varepsilon,\delta)=(1,0),\\
\\[-10pt]
\left(\begin{smallmatrix}
0 & 0 & 1\\
0 & 1 & 1\\
1 & 0 & 1
\end{smallmatrix}\right), & (\varepsilon,\delta)=(1,1).
\end{cases}
\end{equation}
Note that $\det(M_{\varepsilon,\delta})=1-2\varepsilon=(-1)^\varepsilon$, and 
\[M_{\varepsilon,\delta}^{-1}=(-1)^\varepsilon \begin{pmatrix}1 & 0 & -\varepsilon\\ (-1)^{\varepsilon+1}\delta & (-1)^\varepsilon & 0\\ -1 & 0 & 1-\varepsilon\end{pmatrix}
=\begin{cases}
\left(\begin{smallmatrix}
1 & 0 & 0\\
0 & 1 & 0\\
-1 & 0 & 1
\end{smallmatrix}\right), & (\varepsilon,\delta)=(0,0),\\
\\[-10pt]
\left(\begin{smallmatrix}
1 & 0 & 0\\
-1 & 1 & 0\\
-1 & 0 & 1
\end{smallmatrix}\right), & (\varepsilon,\delta)=(0,1),\\
\\[-10pt]
\left(\begin{smallmatrix}
-1 & 0 & 1\\
0 & 1 & 0\\
1 & 0 & 0
\end{smallmatrix}\right), & (\varepsilon,\delta)=(1,0),\\
\\[-10pt]
\left(\begin{smallmatrix}
-1 & 0 & 1\\
-1 & 1 & 0\\
1 & 0 & 0
\end{smallmatrix}\right), & (\varepsilon,\delta)=(1,1).
\end{cases}
\]

\begin{figure}[t]
\includestandalone[width=.3\textwidth]{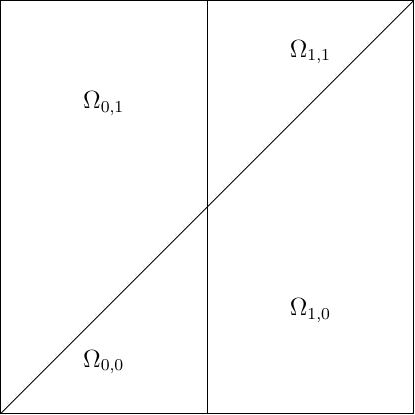}
\caption{The fundamental partition of $\Omega$ for the Farey--Ostrowski map $F_O$.}\label{fig: fund_partn}
\end{figure}

Set $\Omega\coloneqq \Delta=[0,1]^2$ and define $\varepsilon, \delta:\Omega\to \{0,1\}$, where for $z=(x,y)\in \Omega$,
\begin{equation}\label{eqn: varepsilon and delta}
\varepsilon(z)\coloneqq \begin{cases}
0, & x\le 1/2,\\
1, & x>1/2,
\end{cases} 
\qquad \text{and} \qquad 
\delta(z)\coloneqq \begin{cases}
0, & x\ge y,\\
1, & x<y,
\end{cases}
\end{equation}
and for each $(\varepsilon,\delta)\in\{0,1\}^2$, set
\begin{equation*}
\Omega_{\varepsilon,\delta}\coloneqq \{z\in\Omega \mid \varepsilon(z)=\varepsilon,\ \delta(z)=\delta\}.
\end{equation*}
Moreover, set
\begin{equation}\label{eqn: Omega_L, etc.}
  \begin{aligned}
  \Omega_L\coloneqq\Omega_{0,0}\cup\Omega_{0,1},\qquad  &\Omega_R\coloneqq\Omega_{1,0}\cup\Omega_{1,1},\\
  \Omega_D\coloneqq\Omega_{0,0}\cup\Omega_{1,0},\qquad  &\Omega_U\coloneqq\Omega_{0,1}\cup\Omega_{1,1}
  \end{aligned}
\end{equation}  
(here `L,' `R,' `D' and `U' stand for `left,' `right,' `down,' and `up,' respectively; see Figure \ref{fig: fund_partn}).
Define the \emph{Farey--Ostrowski map} $F_O:\Omega\to \Omega$, where for $z\in\Omega_{\varepsilon,\delta}$,
\begin{equation}\label{eqn: F_O}
F_O(z)\coloneqq M_{\varepsilon,\delta}^{-1}\cdot z=\left(\frac{x-\varepsilon}{1-\varepsilon-x},(-1)^{\varepsilon}\frac{y-\delta x}{1-\varepsilon-x}\right)=
\begin{cases}
\left(\frac{x}{1-x},\frac{y}{1-x}\right), & z\in \Omega_{0,0},\\
\left(\frac{x}{1-x},\frac{y-x}{1-x}\right), & z\in \Omega_{0,1},\\
\left(\frac{1-x}{x},\frac{y}{x}\right), & z\in \Omega_{1,0},\\
\left(\frac{1-x}{x},\frac{y-x}{x}\right), & z\in \Omega_{1,1}.
\end{cases}
\end{equation}
That $F_O(\Omega)\subset \Omega$ is a consequence of the following (recall $\Delta_{a,b}$ from \eqref{eqn: Delta_ab}):

\begin{lem}\label{lem: fund_partn_F_O_images}
The Farey--Ostrowski map $F_O$ sends the interiors of each of $\Omega_{0,1}$ and $\Omega_{1,0}$ diffeomorphically onto the interior of $\Omega$, and the interiors of each of $\Omega_{0,0}$ and $\Omega_{1,1}$ diffeomorphically onto the interior of $\Omega_D$.  Moreover, for each pair of integers $a,b$ with $a\ge 2$ and $0\le b\le a$, $F_O$ maps the interior of $\Delta_{a,b}$ diffeomorphically onto the interior of (i) $\Delta_{a-1,b-1}$ if $b>0$ or (ii) $\Delta_{a-1,0}$ if $b=0$.
\end{lem}
\begin{proof}
The map $F_O$ is certainly a diffeomorphism between $\Omega_{\varepsilon,\delta}$ (resp.~$\Delta_{a,b}$) and its image, and---as a homography---it maps lines to lines.  The result follows from computing $M_{\varepsilon,\delta}^{-1}\cdot z$ for each vertex $z$ of $\Omega_{\varepsilon,\delta}$ (resp.~$\Delta_{a,b}\subset \Omega_{\varepsilon,\delta}$).  
\end{proof}

\begin{remark}\label{rmk: F_O a skew product of F}
The Farey--Ostroski map $F_O$ is a skew product of the Farey map $F$.  In particular, $F$ is obtained as a factor of $F_O$ via the projection $(x,y)\mapsto x$.
\end{remark}

\subsubsection{$T$ is a jump transformation of $F_O$}\label{subsubsec: T is a jump transformation of F_O}

Here we show that the Ostrowski map $T$ is a jump transformation\footnote{See, e.g., \S11.4 of \cite{DK2021} for details.} of the Farey--Ostrowski map $F_O$.  Consider the measure space $(\Omega,\mathcal{B},\lambda)$ with $\lambda$ Lebesgue measure, and recall the subregion $\Omega_R\subset\Omega$ from \eqref{eqn: Omega_L, etc.}.  Since---by Lemma \ref{lem: fund_partn_F_O_images}---$F_O((1/(n+1),1/n]\times [0,1])=(1/n,1/(n-1)]\times [0,1]$ for all integers $n\ge 2$, $\lambda(\Omega\setminus \cup_{n\ge 0} F_O^{-n}(\Omega_R))=0$, i.e., $\Omega_R$ is a \emph{sweep-out set} in the language of \cite{DK2021}.  Moreover, by Lemma \ref{lem: fund_partn_F_O_images}, $F_O(\Omega_R)\in\mathcal{B}$ and $\lambda(\Omega\setminus F_O(\Omega_R))=0$.  Define $p:\Omega\to\mathbb{N}_+\cup\{\infty\}$ by
\[p(z)=1+\inf\{n\ge 0 \mid F_O^n(z)\in \Omega_R\}.\]

\begin{prop}\label{prop: T_is_jump_trans}
For $\lambda$-a.e.~$z\in \Omega$, $T(z)=F_O^{p(z)}(z)$, i.e., the Ostrowski map $T$ is the jump transformation of $F_O$ associated to the set $\Omega_R$.  
\end{prop}
\begin{proof}
Suppose $z\in \Delta_{a,b}$.  If $a>1$, then by Lemma \ref{lem: fund_partn_F_O_images}, one has (up to sets of measure $0$) that
\[F_O(\Delta_{a,b})=\begin{cases}
\Delta_{{a-1},{b-1}}, & b>0,\\
\Delta_{{a-1},0}, & b=0.
\end{cases}\]
It follows that $p(z)=a$ for all $a\ge 1$, and
\[
F_O^a(z)=\begin{cases}
(M_{0,1}^b M_{0,0}^{a-b-1} M_{1,0})^{-1}\cdot z, & 0\le b<a,\\
(M_{0,1}^{a-1} M_{1,1})^{-1}\cdot z, & b=a.
\end{cases}
\]
But for $0\le b<a$,
\[M_{0,1}^b M_{0,0}^{a-b-1} M_{1,0}=\begin{pmatrix}1 & 0 & 0\\ b & 1 & 0\\ b & 0 & 1 \end{pmatrix}\begin{pmatrix}1 & 0 & 0\\ 0 & 1 & 0\\ a-b-1 & 0 & 1 \end{pmatrix}\begin{pmatrix}0 & 0 & 1\\ 0 & 1 & 0\\ 1 & 0 & 1 \end{pmatrix}=\begin{pmatrix}0 & 0 & 1\\ 0 & 1 & b\\ 1 & 0 & a \end{pmatrix}=B_{a,b},\]
and for $b=a$,
\[M_{0,1}^{a-1} M_{1,1}=\begin{pmatrix}1 & 0 & 0\\ a-1 & 1 & 0\\ a-1 & 0 & 1 \end{pmatrix}\begin{pmatrix}0 & 0 & 1\\ 0 & 1 & 1\\ 1 & 0 & 1 \end{pmatrix}=\begin{pmatrix}0 & 0 & 1\\ 0 & 1 & a\\ 1 & 0 & a \end{pmatrix}=B_{a,b}.\]
Hence $F_O^{p(z)}(z)=F_O^a(z)=B_{a,b}^{-1}\cdot z=T(z)$.
\end{proof}

\begin{remark}\label{rmk: Gauss is jump trans. of Farey}
Via the projection $(x,y)\mapsto x$, one can obtain Proposition \ref{prop: Gauss is jump trans. of Farey} as a corollary of Proposition \ref{prop: T_is_jump_trans}.
\end{remark}

\subsubsection{Existence and uniqueness of $F_O$-invariant measure}\label{subsubsec: Existence and uniqueness of F_O-invariant measure}

Using Proposition \ref{prop: T_is_jump_trans}, we obtain the existence of an a.c.i.m.~$\nu$ for $F_O$.

\begin{thm}\label{thm: existence_of_aci_measure}
The Farey--Ostrowski map $F_O$ admits a $\sigma$-finite, a.c.i.m.~$\nu$ which is unique up to a positive scalar.  Moreover, $\nu$ is equivalent to Lebesgue and ergodic.
\end{thm}
\begin{proof}
By Theorem \ref{thm: Ostrowski invariant measure}, the Ostrowski map $T(z)=F_O^{p(z)}(z)$ has an invariant, ergodic probability measure $\mu$ which is equivalent to $\lambda$.  By Proposition \ref{prop: T_is_jump_trans} and Proposition 11.4.1 of \cite{DK2021}, it follows that $F_O$ has a $\sigma$-finite, a.c.i.m.~$\nu$ which is equivalent to Lebesgue and ergodic. 

It remains to show uniqueness of $\nu$.  Again by Proposition 11.4.1 of \cite{DK2021}, $\nu(\Omega_R)<\infty$, so $\Omega_R$ is a also a sweep-out set with respect to $\nu$.  Moreover, since $\nu$ is $F_O$-invariant, Maharam's recurrence theorem implies $F_O$ is conservative with respect to $\nu$ (see Theorem 11.2.1 of \cite{DK2021}).  By equivalence of $\nu$ and $\lambda$, Theorem 2.4.34 of \cite{KMS2016} implies $\nu$ is the unique (up to a positive scalar) $\sigma$-finite, a.c.i.m.~for $F_O$. 
\end{proof}

\subsection{Farey and Farey--Ostrowski expansions}\label{subsec: Farey and Farey--Ostrowski expansions}

In this subsection, we show how the Farey--Ostrowski map $F_O$ simultaneously produces the Farey and Farey--Ostrowski expansions from \eqref{eqn: Farey expansion} and \eqref{eqn: Farey--Ostrowski expn} (\S\ref{subsubsec: Farey expansions} and \S\ref{subsubsec: Farey--Ostrowski expansions}, respectively).  We begin in \S\ref{subsubsec: Notation on $F_O$-itineraries and Farey convergents} by setting notation regarding $F_O$-itineraries and the sequence $(u_n/s_n)_{n\ge 0}$ of {\sc rcf}-convergents and mediants (called \emph{Farey convergents} in \S\ref{subsubsec: The Farey map and mediant convergents}).  Moreover, in \S\ref{subsubsec: Generalised continued fractions}, we set notation for the abstract notion of \emph{generalised continued fractions}, of which Farey expansions are examples; see \cite{DKS2026} for more details.  

\subsubsection{Notation on $F_O$-itineraries and Farey convergents}\label{subsubsec: Notation on $F_O$-itineraries and Farey convergents}

For $z=(x,y)\in \Omega$ with $x$ irrational and $n\in\mathbb{N}$, let 
\begin{equation}\label{eqn: zn_epsn_deltn}
(x_n,y_n)\coloneqq F_O^n(z), \quad \varepsilon_{n+1}(z)\coloneqq \varepsilon(F_O^n(z)) \quad \text{and} \quad \delta_{n+1}(z)=\delta(F_O^n(z)).
\end{equation}
When $z$ is understood, write $\varepsilon_{n+1}\coloneqq \varepsilon_{n+1}(z)$ and $\delta_{n+1}=\delta_{n+1}(z)$.  Note that by \eqref{eqn: F_O} and \eqref{eqn: M_eps,delt}, we have
\begin{equation}\label{eqn: (x_n,y_n)}
(x_n,y_n)=M_{\varepsilon_{n+1},\delta_{n+1}}\cdot (x_{n+1},y_{n+1})=\left(\frac{(1-\varepsilon_{n+1})x_{n+1}+\varepsilon_{n+1}}{x_{n+1}+1},\frac{((1-\varepsilon_{n+1})x_{n+1}+\varepsilon_{n+1})\delta_{n+1}+y_{n+1}}{x_{n+1}+1}\right).
\end{equation} 

Let $x=[0;a_1,a_2,\dots]$ and $y=\sum_{n\ge 0} b_{n+1}|\theta_n|$ denote, respectively, the {\sc rcf}-expansion of $x$ and the Ostrowski expansion of $y$.  From Lemma \ref{lem: fund_partn_F_O_images} and Proposition \ref{prop: T_is_jump_trans}, it follows that
\begin{equation}\label{eqn: varepsilon_n, delta_n sequence}
\begin{pmatrix}
\varepsilon_1\varepsilon_2\cdots\\
\delta_1\delta_2\cdots 
\end{pmatrix}=\begin{pmatrix}
\overbrace{0\hspace{11pt}\cdots\hspace{11pt} 01}^{a_1} \hspace{6pt} \overbrace{0\hspace{11pt}\cdots\hspace{11pt} 01}^{a_2} \hspace{6pt} \cdots \\
\underbrace{1\cdots1}_{b_1}\underbrace{0\cdots 0}_{a_1-b_1}\hspace{5pt} \underbrace{1\cdots1}_{b_2}\underbrace{0\cdots 0}_{a_2-b_2}\hspace{5pt} \cdots
\end{pmatrix}.
\end{equation}
Moreover, by Lemma \ref{lem: fund_partn_F_O_images}, the sequences $(\varepsilon_n)_n$ and $(\delta_n)_n$ satisfy 
\[\varepsilon_n=\delta_n \quad \implies \quad \delta_{n+1}=0.\]
For $n\in\mathbb{N}_+$, set
\begin{equation}\label{eqn: FO admissible words}
\mathcal{A}_{F_O}(n)\coloneqq \left\{(\varepsilon_1(z)\cdots\varepsilon_n(z),\delta_1(z)\cdots \delta_n(z))\ \middle| \ z\in\Omega\right\}\subset\{0,1\}^n\times\{0,1\}^n,
\end{equation}
and let $\mathcal{A}_{F_O}\coloneqq \cup_{n\ge 1}\mathcal{A}_{F_O}(n)$ denote the set of all \emph{$F_O$-admissible words}.  Moreover, let 
\begin{equation}\label{eqn: FO cylinders}
\mathcal{C}_{F_O}(\varepsilon_1\cdots \varepsilon_n,\delta_1\cdots \delta_n)\coloneqq \{z\in\Omega \mid (\varepsilon_k(z),\delta_k(z))=(\varepsilon_k,\delta_k),\ 1\le k\le n\}
\end{equation}
denote the \emph{cylinder set} corresponding to $(\varepsilon_1\cdots \varepsilon_n,\delta_1\cdots \delta_n)\in \mathcal{A}_{F_O}$.

For each $n\in\mathbb{N}$, let $j_n=j_n(z)$ and $\lambda_n=\lambda_n(z)$ be the unique integers satisfying
\begin{equation}\label{eqn: j_n, lambda_n}
n=a_1+a_2+\dots+a_{j_n}+\lambda_n, \qquad 0\le \lambda_n<a_{j_n+1}
\end{equation}
(where $j_n=\lambda_n=0$ for $n=0$). From the top line of \eqref{eqn: varepsilon_n, delta_n sequence}, the integer $j_n$ may equivalently be written 
\begin{equation}\label{eqn: j_n}
j_n=\#\{1\le k\le n \mid \varepsilon_k=1\}=\sum_{k=1}^n \varepsilon_k;
\end{equation}
see also (3.5) and (3.6) of \cite{DKS2025}.  

For $n\ge 0$, define 
\begin{equation}\label{eqn: un, tn, sn, rn}
\begin{pmatrix}
u_n & t_n\\
s_n & r_n
\end{pmatrix}\coloneqq \begin{pmatrix}
\lambda_np_{j_n}+p_{j_n-1} & p_{j_n}\\
\lambda_nq_{j_n}+q_{j_n-1} & q_{j_n}
\end{pmatrix},
\end{equation}
where $p_j/q_j$ is the $j^\text{th}$ {\sc rcf}-convergent of $x$ and $(p_{-1},q_{-1})=(1,0)$.  As a sequence,
\begin{align*}
\left(\begin{pmatrix}
u_n & t_n\\
s_n & r_n
\end{pmatrix}\right)_{n\ge 0}=\bigg(
&
\begin{pmatrix}
p_{-1} & p_{0}\\
q_{-1} & q_{0}
\end{pmatrix},
\begin{pmatrix}
p_{0}+p_{-1} & p_{0}\\
q_{0}+q_{-1} & q_{0}
\end{pmatrix},
\dots,
\begin{pmatrix}
(a_1-1)p_{0}+p_{-1} & p_{0}\\
(a_1-1)q_{0}+q_{-1} & q_{0}
\end{pmatrix},\\
&\begin{pmatrix}
p_{0} & p_{1}\\
q_{0} & q_{1}
\end{pmatrix},
\begin{pmatrix}
p_{1}+p_{0} & p_{1}\\
q_{1}+q_{0} & q_{1}
\end{pmatrix},
\dots,
\begin{pmatrix}
(a_2-1)p_{1}+p_{0} & p_{1}\\
(a_2-1)q_{1}+q_{0} & q_{1}
\end{pmatrix}
,\dots\\
&\begin{pmatrix}
p_{j-1} & p_{j}\\
q_{j-1} & q_{j}
\end{pmatrix},
\begin{pmatrix}
p_{j}+p_{j-1} & p_{j}\\
q_{j}+q_{j-1} & q_{j}
\end{pmatrix},
\dots,
\begin{pmatrix}
(a_{j+1}-1)p_{j}+p_{j-1} & p_{j}\\
(a_{j+1}-1)q_{j}+q_{j-1} & q_{j}
\end{pmatrix},\dots\bigg),
\end{align*}
and the sequence $(u_n/s_n)_{n\ge 1}$ of \emph{Farey convergents} (see Proposition \ref{prop: Farey convergents} below) enumerates all {\sc rcf}-convergents and mediants of $x$.  Notice, however, that the denominators are not increasing in general.

\subsubsection{Generalised continued fractions}\label{subsubsec: Generalised continued fractions}

A \textit{generalised continued fraction} ({\sc gcf}) is a formal (infinite or finite) expression
\begin{equation}\label{eqn: gcf}
[d_0/e_0;e_1/d_1,e_2/d_2,\dots]=\cfrac{e_{-1}}{d_{-1}+\cfrac{e_0}{d_0+\cfrac{e_1}{d_1+\cfrac{e_2}{d_2+\ddots}}}}\,
\end{equation}
where $(e_{-1},d_{-1})\coloneqq(1,0)$ and for $n\ge 0$, $e_n,d_n\in \mathbb{Z}$ with $e_n\neq 0$.  

\begin{remark}
Notice that for any $x\in\mathbb{R}$,
\[\cfrac{1}{0+\cfrac{e_0}{d_0+x}}=\frac1{e_0}(d_0+x),\]
with the convention that $c/0=\infty$ and $c/\infty=0$ for $c\in\mathbb{R}\setminus\{0\}$.  Thus---although at this point it is a strictly formal expression---a {\sc gcf} should be thought of as $1/e_0$ `multiplied' with the expression 
\[d_0+\cfrac{e_1}{d_1+\cfrac{e_2}{d_2+\ddots}}\] 
(hence the choice of notation $[d_0/e_0;e_1/d_1,\dots]$ rather than $[e_0/d_0;e_1/d_1,\dots]$).  The inclusion of $e_{-1}$ and $d_{-1}$ in \eqref{eqn: gcf} also prevents one from needing to treat the index $0$ as a special case in the matrix notation below.  
\end{remark}

The digits $e_n$ and $d_n$ are called \emph{partial numerators} and \emph{partial denominators}, respectively.  When a {\sc gcf} has only finitely many partial numerators and partial denominators, the right-hand side of \eqref{eqn: gcf} may be evaluated to give a point in $\mathbb{Q}\cup\{\infty\}$.  For each integer $n\ge -1$, set
\[B_n=B_n([d_0/e_0;e_1/d_1,\dots])\coloneqq \begin{pmatrix}0 & e_n\\ 1 & d_n\end{pmatrix},\] 
and let
\[\begin{pmatrix}E_n & C_n\\ F_n & D_n\end{pmatrix}\coloneqq B_{-1}B_{0}\cdots B_n.\]
Notice that $\det \left(\begin{smallmatrix}E_n & C_n\\ F_n & D_n\end{smallmatrix}\right)=(-1)^{n}e_0e_1\dots e_n\neq 0$.  For a matrix $A=\left(\begin{smallmatrix}a & b\\ c & d\end{smallmatrix}\right)\in\mathrm{GL}_2 \mathbb{Z}$, denote by $A\cdot z\coloneqq\frac{az+b}{cz+d},\ z\in\mathbb{R}\cup\{\infty\},$ the action of $A$ as a M\"obius transformation.  Call 
\[\frac{C_n}{D_n}=\begin{pmatrix}E_n & C_n\\ F_n & D_n\end{pmatrix}\cdot 0=\cfrac{e_{-1}}{d_{-1}+\cfrac{e_0}{\ddots+\cfrac{e_n}{d_n}}}=[d_0/e_0;e_1/d_1,\dots,e_n/d_n]\in\mathbb{Q}\cup\{\infty\}\]
the \textit{$n^\text{th}$ convergent}\footnote{In general, $\gcd(C_n,D_n)\neq 1$; however, the term \emph{convergent} shall refer to the point $C_n/D_n\in\mathbb{Q}\cup\{\infty\}$.} of \eqref{eqn: gcf}.  If a {\sc gcf} is finite and evaluates to $x\in\mathbb{Q}$, or if it is infinite and $x=\lim_{n\to\infty}C_n/D_n\in\mathbb{R}$ exists, we call \eqref{eqn: gcf} a \textit{{\sc gcf}-expansion} of $x$, write $x=[d_0/e_0;e_1/d_1,e_2/d_2,\dots]$ and---when the expansion is understood---refer to the convergents $C_n/D_n$ as convergents of $x$.  

Notice that for any $n\ge-1$,
\[
\begin{pmatrix}E_{n+1} & C_{n+1}\\ F_{n+1} & D_{n+1}\end{pmatrix}
=\begin{pmatrix}E_n & C_n\\ F_n & D_n\end{pmatrix}\begin{pmatrix}0 & e_{n+1}\\ 1 & d_{n+1}\end{pmatrix}\\
=\begin{pmatrix}C_n & d_{n+1}C_n+e_{n+1}E_n\\ D_n & d_{n+1}D_n+e_{n+1}F_n\end{pmatrix}.
\]
In particular, $E_{n+1}=C_n$ and $F_{n+1}=D_n$.  Setting $(C_{-2},D_{-2})\coloneqq(0,1)$, this gives the following recurrence relations for all $n\ge -1$:
\begin{alignat*}{3}
C_{n+1}&=d_{n+1}C_n+e_{n+1}C_{n-1}, &\qquad C_{-2}&=0,\ C_{-1}=1,\\
D_{n+1}&=d_{n+1}D_n+e_{n+1}D_{n-1}, &\qquad D_{-2}&=1,\ D_{-1}=0\notag.
\end{alignat*}

\subsubsection{Farey expansions}\label{subsubsec: Farey expansions}

From \eqref{eqn: (x_n,y_n)}, we find that for $x$ irrational,
\[x_n+1=\frac{(2-\varepsilon_{n+1})x_{n+1}+\varepsilon_{n+1}+1}{x_{n+1}+1}=\frac{(2-\varepsilon_{n+1})(x_{n+1}+1)+2\varepsilon_{n+1}-1}{x_{n+1}+1}=(2-\varepsilon_{n+1})-\frac{(-1)^{\varepsilon_{n+1}}}{x_{n+1}+1},\]
which yields
 \[x=1-\varepsilon_1-\cfrac{(-1)^{\varepsilon_1}}{2-\varepsilon_2-\ddots-\cfrac{(-1)^{\varepsilon_{n}}}{(2-\varepsilon_{n+1})-\cfrac{(-1)^{\varepsilon_{n+1}}}{x_{n+1}+1}}}.\]

Let $C_n$ and $D_n$ be defined as in \S\ref{subsubsec: Generalised continued fractions}, where \eqref{eqn: gcf} is replaced by the {\sc gcf} on the right-hand side of \eqref{eqn: Farey expansion}.  For a proof of the following, see Proposition 3.1 of \cite{DKS2025} (see also the proof of Proposition \ref{prop: dual FO expn convergents} below, which is similar).

\begin{prop}\label{prop: Farey convergents}
For each $n\ge 0$,
\[\begin{pmatrix}
u_n\\
s_n
\end{pmatrix}=
\begin{pmatrix}
C_{n-1}\\
D_{n-1}
\end{pmatrix}.\]
In particular, the right-hand side of \eqref{eqn: Farey expansion} has $n^\text{th}$ convergent $u_{n+1}/s_{n+1}$, $n\ge 0$, and is a {\sc gcf}-expansion of $x$.
\end{prop}

As noted in \S\ref{subsubsec: The Farey map and mediant convergents}, we call \eqref{eqn: Farey expansion} the \emph{Farey expansion} of $x$; in the notation introduced above, this may be rewritten
\[x=[(1-\varepsilon_1)/1;(-1)^{\varepsilon_1+1}/(2-\varepsilon_2),(-1)^{\varepsilon_2+1}/(2-\varepsilon_3),(-1)^{\varepsilon_3+1}/(2-\varepsilon_4),\dots].\]
With this terminology, Proposition \ref{prop: Farey convergents} justifies the name `Farey convergents' for the rationals $u_n/s_n$.  

\subsubsection{Farey--Ostrowski expansions}\label{subsubsec: Farey--Ostrowski expansions}

To obtain the Farey--Ostrowski expansion in \eqref{eqn: Farey--Ostrowski expn}, we first need a preliminary result.  Recall that $\theta_j=q_jx-p_j$ with $p_j/q_j$ the $j^\text{th}$ {\sc rcf}-convergent of $x$ and that $G$ denotes the Gauss map.  The following identity is well-known (see, e.g., (10) of \cite{IN1988}):
\begin{equation}\label{eqn: G-orbit product and theta}
xG(x)\cdots G^j(x)=|\theta_j|, \qquad j\ge 0.
\end{equation}
\begin{lem}\label{lem: theta_jn}
For any $n\ge 0$,
\[|\theta_{j_n}|=\begin{cases}
x_0, & n=0,\\
\frac{x_n}{(x_1+1)\cdots (x_n+1)}, & n>0,
\end{cases}\]
where $x_n$ and $j_n$ are defined as in \eqref{eqn: zn_epsn_deltn} and \eqref{eqn: j_n}, respectively.
\end{lem}
\begin{proof}
Let $c_n$ denote the right-hand side of the desired equality.  Notice that 
\[|\theta_{j_0}|=|q_0x_0-p_0|=x_0=c_0,\]
and for $n\ge 1$, we find by \eqref{eqn: (x_n,y_n)} that
\[c_{n}=\frac{x_{n}}{x_{n-1}(x_{n}+1)}c_{n-1}=\frac{x_{n}}{(1-\varepsilon_{n})x_{n}+\varepsilon_{n}}c_{n-1}=\left\{\begin{array}{lr}
c_{n-1}, & \varepsilon_{n}=0\\
x_{n}c_{n-1}, & \varepsilon_{n}=1
\end{array}\right\}=
x_0\prod_{\substack{j=1\\
\varepsilon_{j}=1}}^n x_{j}.\] 

Now $\varepsilon_{j}=1$ if and only if $x_{j-1}\in (1/2,1]$; since, by Proposition \ref{prop: Gauss is jump trans. of Farey}, the Gauss map $G$ is the jump transformation of the Farey map $F$ with respect to $(1/2,1]$, the subsequence of $x_{j}$ for which $\varepsilon_{j}=1$ is precisely the $G$-orbit $(G^k(x))_{k>0}$ of $x=x_0$.  From \eqref{eqn: j_n} and \eqref{eqn: G-orbit product and theta}, $c_n=xG(x)\cdots G^{j_n}(x)=|\theta_{j_n}|$.
\end{proof}

From \eqref{eqn: (x_n,y_n)}, we have
\[y_n=x_n\delta_{n+1}+\frac{y_{n+1}}{x_{n+1}+1},\]
which---together with Lemma \ref{lem: theta_jn}---yields
\begin{equation}\label{eqn: F_O-expn_derivation}
y=x_0\delta_1+\sum_{k=1}^{n-1}\frac{x_k}{(x_1+1)\cdots (x_k+1)}\delta_{k+1}+\frac{y_{n}}{(x_1+1)\cdots (x_{n-1}+1)(x_{n}+1)}
=\sum_{k=0}^{n-1}\delta_{k+1}|\theta_{j_k}|+\frac{|\theta_{j_{n}}|y_{n}}{x_{n}}.
\end{equation}
Lemma \ref{lem: fund_partn_F_O_images} implies that for $x$ irrational, $x_n>1/2$ infinitely often.  Since $|y_n|\le 1$, we have $\frac{|\theta_{j_{n}}|y_{n}}{x_{n}}=\frac{y_{n}}{(x_1+1)\cdots (x_n+1)}\to 0$.  This proves the following:

\begin{prop}\label{prop: F_O-expn}
Let $z=(x,y)\in \Omega$ with $x$ irrational.  Then the right-hand side of \eqref{eqn: Farey--Ostrowski expn} equals $y$.  
\end{prop}

As noted in \S\ref{subsec: Farey--Ostrowski expansions}, we call the expression in \eqref{eqn: Farey--Ostrowski expn} the \emph{Farey--Ostrowski expansion} of $y$ with respect to $x$.  Recall the integers $S_n$ and $U_n$ from \eqref{eqn: Sn and Un}.  Using \eqref{eqn: j_n, lambda_n} and \eqref{eqn: varepsilon_n, delta_n sequence}, respectively, we have
\begin{align*}
S_n=&\delta_1q_0+\cdots +\delta_{a_1}q_0-\delta_{a_1+1}q_1-\cdots -\delta_{a_1+a_2}q_1+\dots\\
  &+(-1)^{j_n-1}\delta_{a_1+\cdots+a_{j_n-1}+1}q_{j_n-1}+\cdots +(-1)^{j_n-1}\delta_{a_1+\cdots+a_{j_n}}q_{j_n-1}\\
  &+(-1)^{j_n}\delta_{a_1+\cdots+a_{j_n}+1}q_{j_n}+\cdots +(-1)^{j_n}\delta_{a_1+\cdots+a_{j_n}+\lambda_n}q_{j_n}\\
  =&b_1q_0-b_2q_1+\cdots+(-1)^{j_n-1}b_{j_n}q_{j_n-1}+(-1)^{j_n}\min\{\lambda_n,b_{j_n+1}\}q_{j_n},
\end{align*}
and a similar expression holds for $U_n$, replacing each $q$ by $p$.  Setting  $\ell_n\coloneqq \min\{\lambda_n,b_{j_n+1}\}$ and using \eqref{eqn: Qn and Pn}, we may thus write $S_n$ and $U_n$ in terms of the Ostrowski integers $Q_j$ and $P_j$, respectively:
\begin{equation}\label{eqn: U_n, S_n in terms of P_j, Q_j}
S_n=Q_{j_n}+(-1)^{j_n}\ell_nq_{j_n}
\quad \text{and} \quad
U_n=P_{j_n}+(-1)^{j_n}\ell_np_{j_n}.
\end{equation}

\section{The dual Farey--Ostrowski map}\label{sec: The dual Farey--Ostrowski map}

We introduce in this section a dual map $F_O^*$ to the Farey--Ostrowski map $F_O$ which is analogous to the dual Ostrowski map $T^*$ with respect to the Ostrowski map $T$ from \cite{I1986}.  The map $F_O^*$---defined in \S\ref{subsec: The dual Farey--Ostrowski map and its dynamics}---simultaneously generates (i) a {\sc gcf}-expansion (called the \emph{dual Farey expansion}) of each positive irrational $x^*$ and (ii) the dual Farey--Ostrowski expansion \eqref{eqn: dual Farey--Ostrowski expn} of each $-x^*\le y^*\le 1$ (\S\ref{subsec: Dual Farey and dual Farey--Ostrowski expansions}).  In \S\ref{sec: The natural extension of the (dual) Farey--Ostrowski map}, $F_O^*$ will be used to construct the natural extension of $F_O$ (and vice versa).

\subsection{The dual Farey--Ostrowski map and its dynamics}\label{subsec: The dual Farey--Ostrowski map and its dynamics}

\subsubsection{The dual Farey--Ostrowski map}\label{subsubsec: The dual Farey--Ostrowski map}

For each $(\varepsilon,\delta)\in\{0,1\}^2$, set
\begin{equation}\label{eqn: M_eps,delt^*}
M_{\varepsilon,\delta}^*\coloneqq \begin{pmatrix}1-\varepsilon & 0 & 1\\ 0 & (-1)^\varepsilon & (-1)^{\varepsilon+1}\delta\\ \varepsilon & 0 & 1\end{pmatrix}
=\begin{cases}
\left(\begin{smallmatrix}
1 & 0 & 1\\
0 & 1 & 0\\
0 & 0 & 1
\end{smallmatrix}\right), & (\varepsilon,\delta)=(0,0),\\
\\[-10pt]
\left(\begin{smallmatrix}
1 & 0 & 1\\
0 & 1 & -1\\
0 & 0 & 1
\end{smallmatrix}\right), & (\varepsilon,\delta)=(0,1),\\
\\[-10pt]
\left(\begin{smallmatrix}
0 & 0 & 1\\
0 & -1 & 0\\
1 & 0 & 1
\end{smallmatrix}\right), & (\varepsilon,\delta)=(1,0),\\
\\[-10pt]
\left(\begin{smallmatrix}
0 & 0 & 1\\
0 & -1 & 1\\
1 & 0 & 1
\end{smallmatrix}\right), & (\varepsilon,\delta)=(1,1).
\end{cases}
\end{equation}
Note that $\det(M_{\varepsilon,\delta}^*)=1$, and 
\[\left(M_{\varepsilon,\delta}^*\right)^{-1}=\begin{pmatrix}(-1)^\varepsilon & 0 & (-1)^{\varepsilon+1}\\ \varepsilon\delta & (-1)^\varepsilon & (1-\varepsilon)\delta\\ \varepsilon & 0 & 1-\varepsilon\end{pmatrix}
=\begin{cases}
\left(\begin{smallmatrix}
1 & 0 & -1\\
0 & 1 & 0\\
0 & 0 & 1
\end{smallmatrix}\right), & (\varepsilon,\delta)=(0,0),\\
\\[-10pt]
\left(\begin{smallmatrix}
1 & 0 & -1\\
0 & 1 & 1\\
0 & 0 & 1
\end{smallmatrix}\right), & (\varepsilon,\delta)=(0,1),\\
\\[-10pt]
\left(\begin{smallmatrix}
-1 & 0 & 1\\
0 & -1 & 0\\
1 & 0 & 0
\end{smallmatrix}\right), & (\varepsilon,\delta)=(1,0),\\
\\[-10pt]
\left(\begin{smallmatrix}
-1 & 0 & 1\\
1 & -1 & 0\\
1 & 0 & 0
\end{smallmatrix}\right), & (\varepsilon,\delta)=(1,1).
\end{cases}
\]

\begin{figure}[t]
\includestandalone[width=.3\textwidth]{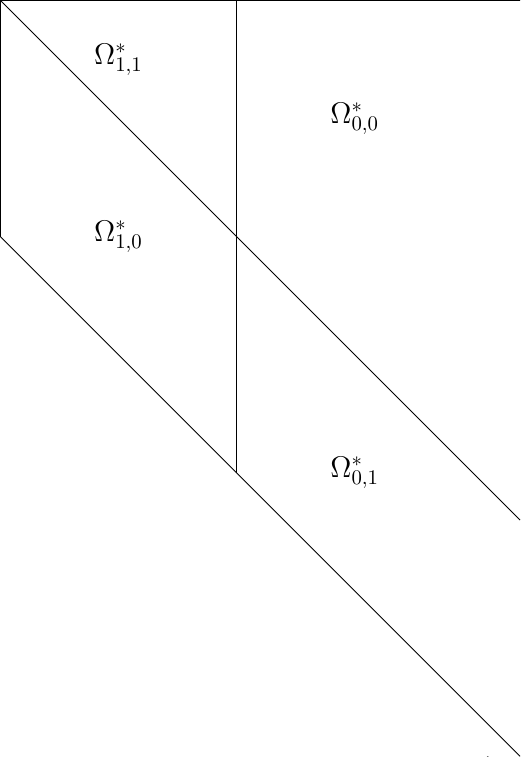}
\caption{The fundamental partition of $\Omega^*$ for the dual Farey--Ostrowski map $F_O^*$.}
\label{fig: Omega^*}
\end{figure}

Set $\Omega^*\coloneqq\Gamma^*=\{(x^*,y^*)\in \mathbb{R}^2 \mid x^*\ge 0,\ -x^*\le y^*\le 1\}$ and define $\varepsilon^*, \delta^*:\Omega^*\to \{0,1\}$, where for $z^*=(x^*,y^*)\in \Omega^*$,
\[
\varepsilon^*(z^*)\coloneqq \begin{cases}
0, & x^*\ge 1,\\
1, & x^*<1,
\end{cases} 
\qquad \text{and} \qquad 
\delta^*(z^*)\coloneqq \begin{cases}
\varepsilon^*(z^*), & y^*>1-x^*,\\
1-\varepsilon^*(z^*), & y^*\le 1- x^*,\\
\end{cases}
\] 
and for each $(\varepsilon,\delta)\in\{0,1\}^2$, set
\begin{equation}\label{eqn: Omega^*_eps,delta}
\Omega_{\varepsilon,\delta}^*\coloneqq \{z^*\in\Omega^* \mid \varepsilon^*(z^*)=\varepsilon,\ \delta^*(z^*)=\delta\}.
\end{equation}
Moreover, set
\begin{equation}\label{eqn: Omega_L^*, etc.}
  \begin{aligned}
  \Omega_L^*\coloneqq\Omega_{1,0}^*\cup\Omega_{1,1}^*,\qquad  &\Omega_R^*\coloneqq\Omega_{0,0}^*\cup\Omega_{0,1}^*,\\
  \Omega_D^*\coloneqq\Omega_{1,0}^*\cup\Omega_{0,1}^*,\qquad  &\Omega_U^*\coloneqq\Omega_{1,1}^*\cup\Omega_{0,0}^*
  \end{aligned}
\end{equation}
(here, again, `L,' `R,' `D' and `U' stand for `left,' `right,' `down,' and `up,' respectively; see Figure \ref{fig: Omega^*}).  Define the \emph{dual Farey--Ostrowski map} $F_O^*:\Omega^*\to \Omega^*$ by $F_O^*(0,y^*)\coloneqq (0,y^*)$ and, for $z^*=(x^*,y^*)$ with $x^*>0$,
\begin{equation}\label{eqn: F_O^*}
F_O^*(z^*)\coloneqq \left(M_{\varepsilon,\delta}^*\right)^{-1}\cdot z^*, \qquad z^*\in\Omega_{\varepsilon,\delta}^*
\end{equation}
(that $F_O^*(\Omega^*)\subset \Omega^*$ follows from Lemma \ref{lem: fund_partn_F_O^*_images} below).  Explicitly, \eqref{eqn: F_O^*} gives
\begin{equation}\label{eqn: F_O^* explicit}
F_O^*(z^*)=\left((-1)^{\varepsilon}\frac{x^*-1}{\varepsilon x^*+1-\varepsilon},\frac{\varepsilon\delta x^*+(-1)^{\varepsilon}y^*+(1-\varepsilon)\delta}{\varepsilon x^*+1-\varepsilon}\right)=
\begin{cases}
\left(x^*-1,y^*\right), & z^*\in \Omega_{0,0}^*,\\
\left(x^*-1,y^*+1\right), & z^*\in \Omega_{0,1}^*,\\
\left(\frac{1-x^*}{x^*},-\frac{y^*}{x^*}\right), & z^*\in \Omega_{1,0}^*,\\
\left(\frac{1-x^*}{x^*},\frac{x^*-y^*}{x^*}\right), & z^*\in \Omega_{1,1}^*.
\end{cases}
\end{equation}

The following---like Lemma \ref{lem: fund_partn_F_O_images}---is straightforward to verify (recall $\Delta_{a,b}^*$ and $\Gamma_{a,b}^*$ from \eqref{eqn: Delta^a_b^*} and \eqref{eqn: Gamma_ab^*}, respectively):
\begin{lem}\label{lem: fund_partn_F_O^*_images}
The dual Farey--Ostrowski map $F_O^*$ sends the interiors of each of $\Omega_{0,0}^*$ and $\Omega_{1,0}^*$ diffeomorphically onto the interior of $\Omega^*$, and the interiors of each of $\Omega_{0,1}^*$ and $\Omega_{1,1}^*$ diffeomorphically onto the interior of $\Omega_D^*$.  Moreover, $F_O^*$ sends the interior of each $\Delta_{a,b}^*$ diffeomorphically onto the interior of: $\Gamma_{a-1,b}^*$ if $b<a$; $\Gamma_{a-1,b-1}^*$ if $b=a>1$; and $\Delta_D^*$ if $b=a=1$. Furthermore, for $a>0$, $F_O^*$ sends the interior of $\Gamma_{a,b}^*$ diffeomorphically onto the interior of $\Gamma_{a-1,b}^*$ for $b<a$ and $\Gamma_{a-1,b-1}^*$ for $b=a$.
\end{lem}

\subsubsection{$T^*$ is an induced transformation of $F_O^*$}\label{subsubsec: $T^*$ is an induced transformation of $F_O^*$}

Recall from Proposition \ref{prop: T_is_jump_trans} that the Ostrowski map $T$ is a jump transformation of the Farey--Ostrowski map $F_O$, so $F_O$ is a `slow version' of $T$.  We likewise find that the dual Farey--Ostrowski map $F_O^*$ is a slow version of the dual Ostrowski map $T^*$, but this time $T^*$ is an induced\footnote{See, e.g., \S11.3 of \cite{DK2021} for details.}---rather than jump---transformation of $F_O^*$.  Indeed, define $r:\Omega_L^*\to\mathbb{N}_+\cup\{\infty\}$ by 
\[r(z^*)\coloneqq \inf\{n\ge 1\ |\ (F_O^*)^n(z^*)\in \Omega_L^*\}.\]
It is clear that $r(z^*)<\infty$ for all $z^*\in \Omega^*$.

\begin{prop}\label{prop: T^*_is_induced_trans}
For $\lambda$-a.e.~$z^*\in \Omega_L^*$, $T^*(z^*)=(F_O^*)^{r(z^*)}(z^*)$, i.e., the dual Ostrowski map $T^*$ is the induced transformation of $F_O^*$ associated to the set $\Omega_L^*$.  
\end{prop}
\begin{proof}
Suppose $z^*$ belongs to the interior of $\Delta^*_{a,b}$.  By Lemma \ref{lem: fund_partn_F_O^*_images}, $r(z^*)=a$ and
\[(F_O^*)^a(z^*)=\begin{cases}
(M_{1,0}^*(M_{0,0}^*)^{a-b-1}(M_{0,1}^*)^{b})^{-1}\cdot z^*, & 0\le b<a,\\
(M_{1,1}^*(M_{0,1}^*)^{a-1})^{-1}\cdot z^*, & b=a.
\end{cases}\]
But for $0\le b<a$,
\[M_{1,0}^*(M_{0,0}^*)^{a-b-1}(M_{0,1}^*)^{b}
=\begin{pmatrix}
0 & 0 & 1\\
0 & -1 & 0\\
1 & 0 & 1\\
\end{pmatrix}
\begin{pmatrix}
1 & 0 & a-b-1\\
0 & 1 & 0\\
0 & 0 & 1\\
\end{pmatrix}
\begin{pmatrix}
1 & 0 & b\\
0 & 1 & -b\\
0 & 0 & 1\\
\end{pmatrix}
=\begin{pmatrix}
0 & 0 & 1\\
0 & -1 & b\\
1 & 0 & a\\
\end{pmatrix}
=B_{a,b}^*,\]
and for $b=a$,
\[M_{1,1}^*(M_{0,1}^*)^{a-1}
=\begin{pmatrix}
0 & 0 & 1\\
0 & -1 & 1\\
1 & 0 & 1\\
\end{pmatrix}
\begin{pmatrix}
1 & 0 & a-1\\
0 & 1 & -(a-1)\\
0 & 0 & 1\\
\end{pmatrix}
=\begin{pmatrix}
0 & 0 & 1\\
0 & -1 & a\\
1 & 0 & a\\
\end{pmatrix}
=B_{a,b}^*.\]
Hence $(F_O^*)^{r(z^*)}(z^*)=(F_O^*)^{a}(z^*)=(B_{a,b}^*)^{-1}\cdot z^*=T^*(z^*)$.
\end{proof}

Let $\pi^*:\Omega^*\to[0,\infty)$ be the projection $\pi^*(x^*,y^*)\coloneqq x^*$, and define the \emph{dual Farey map} $F^*:[0,\infty)\to[0,\infty)$ by $F^*(x^*)\coloneqq \pi^*\circ F_O^* (x^*,y^*)$, where $(x^*,y^*)$ is any point in the fiber above $x^*$ (note that $F^*$ is well-defined by \eqref{eqn: F_O^* explicit}).  Analogous to Remark \ref{rmk: Gauss is jump trans. of Farey} and Proposition \ref{prop: Gauss is jump trans. of Farey}, one can use $\pi^*$ to obtain the following:

\begin{cor}\label{cor: Gauss an induced trans. of dual Farey}
For $x^*\in (0,1)$, $G(x^*)=(F^*)^{a^*(x^*)}(x^*)$ where $a^*(x^*)=\lfloor1/x^*\rfloor$.  In particular, the Gauss map $G$ is the induced transformation of $F^*$ associated to $[0,1)$.
\end{cor}

\subsection{Dual Farey and dual Farey--Ostrowski expansions}\label{subsec: Dual Farey and dual Farey--Ostrowski expansions}

As in \S\ref{subsec: Farey and Farey--Ostrowski expansions} above, this subsection demonstrates how the dual Farey--Ostrowski map $F_O^*$ simultaneously produces dual Farey and dual Farey--Ostrowski expansions (\S\ref{subsubsec: Dual Farey expansions} and \S\ref{subsubsec: Dual Farey--Ostrowski expansions}).  Section \ref{subsubsec: Notation on $F_O^*$-itineraries and dual Farey convergents} begins by setting notation for $F_O^*$-itineraries and a reordering $(u_n^*/s_n^*)_{n\ge 0}$ of the Farey convergents $(u_n/s_n)_{n\ge 0}$ which---due to results of \S\ref{subsubsec: Dual Farey expansions} below---shall be called \emph{dual Farey convergents}.  

\subsubsection{Notation on $F_O^*$-itineraries and dual Farey convergents}\label{subsubsec: Notation on $F_O^*$-itineraries and dual Farey convergents}

For $z^*=(x^*,y^*)\in\Omega^*$ with $x^*$ irrational and $n\in\mathbb{N}$, let
\begin{equation}\label{eqn: zn_epsn_deltn_dual}
(x_n^*,y_n^*)\coloneqq (F_O^*)^n(z^*), \quad \varepsilon_{n+1}^*(z^*)\coloneqq \varepsilon^*((F_O^*)^n(z^*)) \quad \text{and} \quad \delta_{n+1}^*(z^*)=\delta^*((F_O^*)^n(z^*)).
\end{equation}
When $z^*$ is understood, write $\varepsilon_{n+1}^*\coloneqq \varepsilon_{n+1}^*(z^*)$ and $\delta_{n+1}^*=\delta_{n+1}^*(z^*)$.  
Using this, \eqref{eqn: F_O^*}, and \eqref{eqn: M_eps,delt^*}, we have
\begin{equation}\label{eqn: (x_n^*,y_n^*)}
(x_n^*,y_n^*)=M_{\varepsilon_{n+1}^*,\delta_{n+1}^*}^*\cdot (x_{n+1}^*,y_{n+1}^*)=\left(\frac{(1-\varepsilon_{n+1}^*)x_{n+1}^*+1}{\varepsilon_{n+1}^* x_{n+1}^*+1},(-1)^{\varepsilon_{n+1}^*}\frac{y_{n+1}^*-\delta_{n+1}^*}{\varepsilon_{n+1}^* x_{n+1}^*+1}\right).
\end{equation} 

Let $x^*=[a_0^*;a_1^*,a_2^*,\dots]$ and $y^*=\sum_{n\ge 0}b_{n}^*\theta_{n-1}^*$ denote, respectively, the {\sc rcf}-expansion of $x^*$ and the dual Ostrowski expansion of $y^*$ from \eqref{eqn: dual Ost. exp'n}.  Using Lemma \ref{lem: fund_partn_F_O^*_images} and Proposition \ref{prop: T^*_is_induced_trans}, we have
\begin{equation}\label{eqn: varepslon_n^*, delta_n^* sequence}
\begin{pmatrix}
\varepsilon_1^*\varepsilon_2^*\cdots\\
\delta_1^*\delta_2^*\cdots
\end{pmatrix}
=\begin{pmatrix}
\overbrace{0\hspace{13pt}\cdots\hspace{12pt} 0}^{a_0^*}\hspace{6pt} \overbrace{10\hspace{11pt}\cdots\hspace{11pt} 0}^{a_1^*}\hspace{6pt} \overbrace{10\hspace{11pt}\cdots\hspace{11pt} 0}^{a_2^*}\hspace{6pt}\cdots \\
\underbrace{0\cdots0}_{a_0^*-b_0^*}\underbrace{1\cdots 1}_{b_0^*}\hspace{5pt} \underbrace{0\cdots0}_{a_1^*-b_1^*}\underbrace{1\cdots 1}_{b_1^*}\hspace{5pt} \underbrace{0\cdots0}_{a_2^*-b_2^*}\underbrace{1\cdots 1}_{b_2^*}\hspace{5pt}\cdots
\end{pmatrix}.
\end{equation}
Note that by Lemma \ref{lem: fund_partn_F_O^*_images}, the sequences $(\varepsilon_n^*)_{n>0}$ and $(\delta_n^*)_{n>0}$ satisfy 
\[\delta_n^*=1 \quad \implies \quad \varepsilon_{n+1}^*\neq\delta_{n+1}^*.\]
For $n\in\mathbb{N}_+$, set
\begin{equation}\label{eqn: FO^* admissible words}
\mathcal{A}_{F_O}^*(n)\coloneqq \left\{(\varepsilon_1^*(z^*)\cdots\varepsilon_n^*(z^*),\delta_1^*(z^*)\cdots \delta_n^*(z^*))\ \middle| \ z^*\in\Omega^*\right\}\subset\{0,1\}^n\times\{0,1\}^n,
\end{equation}
and let $\mathcal{A}_{F_O}^*\coloneqq \cup_{n\ge 1}\mathcal{A}_{F_O}^*(n)$ denote the set of all \emph{$F_O^*$-admissible words}.  Moreover, let 
\begin{equation}\label{eqn: FO^* cylinders}
\mathcal{C}_{F_O}^*(\varepsilon_1^*\cdots \varepsilon_n^*,\delta_1^*\cdots \delta_n^*)\coloneqq \{z^*\in\Omega^* \mid (\varepsilon_k^*(z^*),\delta_k^*(z^*))=(\varepsilon_k^*,\delta_k^*),\ 1\le k\le n\}
\end{equation}
denote the \emph{cylinder set} corresponding to $(\varepsilon_1^*\cdots \varepsilon_n^*,\delta_1^*\cdots \delta_n^*)\in \mathcal{A}_{F_O}^*$.

Now, for each $n\in\mathbb{N}$, let $j_n^*=j_n^*(z^*)$ and $\lambda_n^*=\lambda_n^*(z^*)$ be the unique integers for which
\begin{equation}\label{eqn: j_n^*, lambda_n^*}
n=a_0^*+a_1^*+\cdots a_{j_n^*}^*+\lambda_n^*, \qquad 0<\lambda_n^*\le a_{j_n^*+1}^*,
\end{equation}
where for $0\le n\le a_0^*$, we set $j_n^*\coloneqq -1$ and $\lambda_n^*\coloneqq n$; cf.~\eqref{eqn: j_n, lambda_n}.  From the top line of \eqref{eqn: varepslon_n^*, delta_n^* sequence}, the integer $j_n^*$ may equivalently be written
\begin{equation}\label{eqn: j_n^*}
j_n^*=\#\{1\le k\le n \mid \varepsilon_k^*=1\}-1=\sum_{k=1}^n\varepsilon_k^*-1.
\end{equation}
With this notation, one finds from \eqref{eqn: F_O^* explicit} and Proposition \ref{prop: T^*_is_induced_trans} that
\begin{equation}\label{eqn: x_n^* as RCF}
x_n^*=[a_{j_n^*+1}^*-\lambda_n^*;a_{j_n^*+2}^*,a_{j_n^*+3}^*,\dots].
\end{equation}

For $n\ge 0$, define 
\begin{equation}\label{eqn: tn^*, un^*, rn^*, sn^*}
\begin{pmatrix}
t_n^* & u_n^*\\
r_n^* & s_n^*
\end{pmatrix}\coloneqq \begin{pmatrix}
p_{j_n^*}^* & \lambda_n^*p_{j_n^*}^*+p_{j_n^*-1}^*\\
q_{j_n^*}^* & \lambda_n^*q_{j_n^*}^*+q_{j_n^*-1}^*
\end{pmatrix},
\end{equation}
where $p_{-2}^*=q_{-1}^*=0,$ $p_{-1}^*=q_{-2}^*=1$.  As a sequence,\footnote{Note that the sequence begins with $\left(\begin{smallmatrix}
p_0^* & p_{0}^*+p_{-1}^*\\
q_0^* & q_{0}^*+q_{-1}^*
\end{smallmatrix}\right)$ when $a_0^*=0$.}
\begin{align*}
\left(\begin{pmatrix}
t_n^* & u_n^*\\
r_n^* & s_n^*
\end{pmatrix}\right)_{n\ge 1}=\bigg(&
\begin{pmatrix}
p_{-1}^* & p_{-1}^*+p_{-2}^*\\
q_{-1}^* & q_{-1}^*+q_{-2}^*
\end{pmatrix},
\dots,
\begin{pmatrix}
p_{-1}^* & (a_0^*-1)p_{-1}^*+p_{-2}^*\\
q_{-1}^* & (a_0^*-1)q_{-1}^*+q_{-2}^*
\end{pmatrix},
\begin{pmatrix}
p_{-1}^* & p_0^*\\
q_{-1}^* & q_0^*
\end{pmatrix},\\
&\begin{pmatrix}
p_0^* & p_{0}^*+p_{-1}^*\\
q_0^* & q_{0}^*+q_{-1}^*
\end{pmatrix},
\dots,
\begin{pmatrix}
p_0^* & (a_1^*-1)p_{0}^*+p_{-1}^*\\
q_0^* & (a_1^*-1)q_{0}^*+q_{-1}^*
\end{pmatrix},
\begin{pmatrix}
p_0^* & p_1^*\\
q_0^* & q_1^*
\end{pmatrix},\dots\\
&\begin{pmatrix}
p_j^* & p_j^*+p_{j-1}^*\\
q_j^* & q_j^*+q_{j-1}^*
\end{pmatrix},
\dots,
\begin{pmatrix}
p_j^* & (a_{j+1}^*-1)p_j^*+p_{j-1}^*\\
q_j^* & (a_{j+1}^*-1)q_j^*+q_{j-1}^*
\end{pmatrix},
\begin{pmatrix}
p_j^* & p_{j+1}^*\\
q_j^* & q_{j+1}^*
\end{pmatrix},\dots\bigg),
\end{align*}
and $(u_n^*/s_n^*)_{n\ge 1}$ enumerates all {\sc rcf}-convergents and mediants of $x^*$, ordered with increasing denominators (cf.~the comment at the end of \S\ref{subsubsec: Notation on $F_O$-itineraries and Farey convergents} regarding the order of Farey convergents $u_n/s_n$).  Due to \S\ref{subsubsec: Dual Farey expansions} below, we call the rationals $u_n^*/s_n^*$ the \emph{dual Farey convergents} of $x^*$.  

\subsubsection{Dual Farey expansions}\label{subsubsec: Dual Farey expansions}

Note that for $\varepsilon\in\{0,1\}$, $\varepsilon=1-\varepsilon+(-1)^{\varepsilon+1}$, so from the first entries of \eqref{eqn: (x_n^*,y_n^*)},
\[x^*=x_0^*=\frac{(1-\varepsilon_1^*)x_1^*+1}{\varepsilon_1^*x_1^*+1}=\frac{(1-\varepsilon_1^*)x_1^*+1}{(1-\varepsilon_1^*+(-1)^{\varepsilon_1^*+1})x_1^*+1}
=\cfrac{1}{1+\cfrac{(-1)^{\varepsilon_1^*+1}x_1^*}{(1-\varepsilon_1^*)x_1^*+1}}
=\cfrac{1}{1+\cfrac{(-1)^{\varepsilon_1^*+1}}{2-\varepsilon_1^*+\frac{1}{x_1^*}-1}}.\]
Again from the first entries of \eqref{eqn: (x_n^*,y_n^*)}, 
\[\frac{1}{x_n^*}-1=\frac{\varepsilon_{n+1}^* x_{n+1}^*+1-((1-\varepsilon_{n+1}^*)x_{n+1}^*+1)}{(1-\varepsilon_{n+1}^*)x_{n+1}^*+1}=\frac{(-1)^{\varepsilon_{n+1}^*+1}}{2-\varepsilon_{n+1}^*+\frac{1}{x_{n+1}^*}-1}, \quad n\in\mathbb{N}_+.\]
Combining these two observations, we have
\[x^*=\cfrac{1}{1-\cfrac{(-1)^{\varepsilon_1^*}}{2-\varepsilon_1^*-\cfrac{(-1)^{\varepsilon_2^*}}{2-\varepsilon_2^*-\ddots - \cfrac{(-1)^{\varepsilon_{n+1}^*}}{2-\varepsilon_{n+1}^*+\frac{1}{x_{n+1}^*-1}}}}}.\]

Let $C_n^*$ and $D_n^*$ denote the integers $C_n$ and $D_n$, respectively, defined in \S\ref{subsubsec: Generalised continued fractions}, where \eqref{eqn: gcf} is replaced by the {\sc gcf} 
\begin{equation}\label{eqn: dual Farey expn}
[0/1;1/1,(-1)^{\varepsilon_1^*+1}/(2-\varepsilon_1^*),(-1)^{\varepsilon_2^*+1}/(2-\varepsilon_2^*),(-1)^{\varepsilon_3^*+1}/(2-\varepsilon_3^*),\dots].
\end{equation}
Due to the following proposition and the fact that the digits $\varepsilon_n^*$ may be determined by the dual Farey map $F^*$, we call \eqref{eqn: dual Farey expn} the \emph{dual Farey expansion} of $x^*$.

\begin{prop}\label{prop: dual FO expn convergents}
For each $n\ge 0$,
\[\begin{pmatrix}
u_n^*\\
s_n^*
\end{pmatrix}=
\begin{pmatrix}
C_{n}^*\\
D_{n}^*
\end{pmatrix}.\]
In particular, the {\sc gcf} from \eqref{eqn: dual Farey expn} has $n^\text{th}$ convergent $u_{n}^*/s_{n}^*$, $n\ge 0$, and is a {\sc gcf}-expansion of $x^*$.
\end{prop}
\begin{proof}
The proof of the first statement is by induction on $n$; the second then follows from the first and the fact that $x^*=\lim_{n\to\infty}u_n^*/s_n^*$.  Now $(u_0^*,s_0^*)=(0,1)$ and
\[\begin{pmatrix}
u_1^*\\
s_1^*
\end{pmatrix}=\begin{pmatrix}
\lambda_1^*p_{j_1^*}^*+p_{j_1^*-1}^*\\
\lambda_1^*q_{j_1^*}^*+q_{j_1^*-1}^*
\end{pmatrix}=\left\{\begin{array}{lr}
\begin{pmatrix}
1\cdot p_{-1}^*+p_{-2}^*\\
1\cdot q_{-1}^*+q_{-2}^*
\end{pmatrix}, & \varepsilon_1^*=0\\
\begin{pmatrix}
1\cdot p_{0}^*+p_{-1}^*\\
1\cdot q_{0}^*+q_{-1}^*
\end{pmatrix}, & \varepsilon_1^*=1
\end{array}\right\}
=\left\{\begin{array}{lr}
\begin{pmatrix}
1\cdot 1+0\\
1\cdot 0+1
\end{pmatrix}, & \varepsilon_1^*=0\\
\begin{pmatrix}
1\cdot 0+1\\
1\cdot 1+0
\end{pmatrix}, & \varepsilon_1^*=1
\end{array}\right\}
=\begin{pmatrix}
1\\
1
\end{pmatrix},\]
while
\[\begin{pmatrix}
C_{0}^* & C_1^*\\
D_{0}^* & D_1^*
\end{pmatrix}
=\begin{pmatrix}
0 & 1\\
1 & 1
\end{pmatrix},\]
so the claim holds for $n=0$ and $n=1$.  Now assume for some $n\ge 1$ that the result holds for all $k\le n$.  Then
\begin{multline*}\begin{pmatrix}
C_{n}^* & C_{n+1}^*\\
D_{n}^* & D_{n+1}^*
\end{pmatrix}
=\begin{pmatrix}
C_{n-1}^* & C_{n}^*\\
D_{n-1}^* & D_{n}^*
\end{pmatrix}\begin{pmatrix}
0 & (-1)^{\varepsilon_n^*+1}\\
1 & 2-\varepsilon_n^*
\end{pmatrix}
=\begin{pmatrix}
C_{n}^* & (2-\varepsilon_n^*)C_{n}^*+(-1)^{\varepsilon_n^*+1}C_{n-1}^*\\
D_{n}^* & (2-\varepsilon_n^*)D_{n}^*+(-1)^{\varepsilon_n^*+1}D_{n-1}^*
\end{pmatrix}\\
=\begin{pmatrix}
u_n^* & (2-\varepsilon_n^*)u_n^*+(-1)^{\varepsilon_n^*+1}u_{n-1}^*\\
s_n^* & (2-\varepsilon_n^*)s_n^*+(-1)^{\varepsilon_n^*+1}s_{n-1}^*
\end{pmatrix}.
\end{multline*}
By Lemma \ref{lem: product of M_eps,delta's and M_eps,delta^*'s} below,\footnote{Lemma \ref{lem: product of M_eps,delta's and M_eps,delta^*'s} also makes claims regarding the integers $S_n^*$ and $U_n^*$ from \eqref{eqn: Sn^* and Un^*}, but---given the structure of the matrices $M_{\varepsilon,\delta}^*$---the proof also goes through when restricted to just the corner entries of the relevant matrices.} 
\[\begin{pmatrix}
t_{n+1}^* & u_{n+1}^*\\
r_{n+1}^* & s_{n+1}^*
\end{pmatrix}
=\begin{pmatrix}
t_{n}^* & u_{n}^*\\
r_{n}^* & s_{n}^*
\end{pmatrix}
\begin{pmatrix}
1-\varepsilon_{n+1}^* & 1\\
\varepsilon_{n+1}^* & 1
\end{pmatrix}
=\begin{pmatrix}
(1-\varepsilon_{n+1}^*)t_n^*+\varepsilon_{n+1}^*u_n^* & t_n^*+u_n^*\\
(1-\varepsilon_{n+1}^*)r_n^*+\varepsilon_{n+1}^*s_n^* & r_n^*+s_n^*
\end{pmatrix},\quad n\ge 0,\]
and hence for $n\ge 1$,
\begin{multline*}
u_{n+1}^*=t_n^*+u_n^*=(1-\varepsilon_n^*)t_{n-1}^*+\varepsilon_n^*u_{n-1}^*+u_n^*=(1-\varepsilon_n^*)(u_n^*-u_{n-1}^*)+\varepsilon_n^*u_{n-1}^*+u_n^*\\
=(2-\varepsilon_n^*)u_n^*+(2\varepsilon_n^*-1)u_{n-1}^*=C_{n+1}^*,
\end{multline*}
and, similarly, $s_{n+1}^*=D_{n+1}^*$.
\end{proof}

Proposition \ref{prop: dual FO expn convergents}---together with the fact that \eqref{eqn: dual Farey expn} is called the `dual Farey expansion' of $x^*$---justifies the name `dual Farey convergents' for the rationals $u_n^*/s_n^*$.

\subsubsection{Dual Farey--Ostrowski expansions}\label{subsubsec: Dual Farey--Ostrowski expansions}

To obtain the dual Farey--Ostrowski expansion from \eqref{eqn: dual Farey--Ostrowski expn}, we again need a preliminary result.  Recall that $\theta_j^*=q_j^*x^*-p_j^*$ with $p_j^*/q_j^*$ the $j^\text{th}$ {\sc rcf}-convergent of $x^*$.

\begin{lem}\label{lem: theta_jn^*^*}
For any $n\ge 1$,
\[\theta_{j_n^*}^*=\frac{(-1)^{\varepsilon_1^*+\cdots +\varepsilon_n^*+1}}{(\varepsilon_1^*x_1^*+1)\cdots(\varepsilon_n^*x_n^*+1)}.\]
\end{lem}
\begin{proof}
Let $c_n$ denote the right-hand side of the desired equality.  We first show by induction that 
\[c_{n}=-\prod_{\substack{j=0\\ \varepsilon_{j+1}^*=1}}^{n-1}(-x_j^*).\]
For $n=1$, \eqref{eqn: (x_n^*,y_n^*)} gives
\[c_1=\frac{(-1)^{\varepsilon_1^*+1}}{\varepsilon_1^*x_1^*+1}
=\left\{
\begin{array}{lr}  
-1, & \varepsilon_{1}^*=0\\
\frac{1}{x_1^*+1}, & \varepsilon_1^*=1
\end{array}\right\}
=\begin{cases} 
-1, & \varepsilon_{1}^*=0,\\
x_0^*, & \varepsilon_1^*=1,
\end{cases}\]
and the claim holds.  Now suppose the claim is true for some $n\ge 1$.  Then, again by \eqref{eqn: (x_n^*,y_n^*)},
\[c_{n+1}=\frac{(-1)^{\varepsilon_{n+1}^*}}{\varepsilon_{n+1}^*x_{n+1}^*+1}c_n=\left\{\begin{array}{lr}
c_n, & \varepsilon_{n+1}^*=0\\
\frac{-1}{x_{n+1}^*+1}c_n, & \varepsilon_{n+1}^*=1
\end{array}\right\}
=\left\{\begin{array}{lr}
c_n, & \varepsilon_{n+1}^*=0\\
-x_n^*c_n, & \varepsilon_{n+1}^*=1
\end{array}\right\}=-\prod_{\substack{j=0\\ \varepsilon_{j+1}^*=1}}^{n}(-x_j^*)\]
as desired.  

Now, notice that $\inf\{j\ge 0 \mid x_j^*\in[0,1)\}=a_0^*$, and $\varepsilon_{n+1}^*=1$ if and only if $x_n^*\in[0,1)$.  Since by Corollary \ref{cor: Gauss an induced trans. of dual Farey} the Gauss map $G$ is the induced transformation of the dual Farey map $F^*$ with respect to $[0,1)$, the sequence of $x_j^*$ for which $\varepsilon_{j+1}^*=1$ is precisely the $G$-orbit of $x_{a_0^*}^*\in [0,1)$.  Using \eqref{eqn: j_n^*}, \eqref{eqn: G-orbit product and theta} and Remark \ref{rmk: theta_n^* depends on fractional part}, we find
\[c_n=-(-x_{a_0^*}^*)(-G(x_{a_0^*}^*))\cdots (-G^{j_n^*}(x_{a_0^*}^*))=(-1)^{j_n^*}x_{a_0^*}^*G(x_{a_0^*}^*)\cdots G^{j_n^*}(x_{a_0^*}^*)=\theta_{j_n}(x_{a_0^*}^*)=\theta_{j_n}(x^*)=\theta_{j_n^*}^*. \qedhere\]
\end{proof}

The second entries of \eqref{eqn: (x_n^*,y_n^*)} together with Lemma \ref{lem: theta_jn^*^*} give, by induction,
\begin{equation}\label{eqn: finite F_O^*-expn with remainder}
y^*=\sum_{k=1}^n\frac{(-1)^{\varepsilon_1^*+\cdots \varepsilon_{k}^*+1}}{(\varepsilon_1^*x_1^*+1)\cdots (\varepsilon_{k}^*x_{k}^*+1)}\delta_{k}^*-\frac{(-1)^{\varepsilon_1^*+\cdots \varepsilon_{n}^*+1}y_{n}^*}{(\varepsilon_1^*x_1^*+1)\cdots (\varepsilon_{n}^*x_{n}^*+1)}
=\sum_{k=1}^n\delta_{k}^*\theta_{j_k^*}^*-\theta_{j_n^*}^*y_n^*.
\end{equation}
Now $y_n^*\in[-x_n^*,1]$, so by \eqref{eqn: x_n^* as RCF}, $|y_n^*|<a_{j_n^*+1}^*+1$.  Using elementary properties of {\sc rcf}s, we have $|\theta_j^*|<1/q_{j+1}^*$ for any $j\ge 0$, so
\[|\theta_{j_n^*}^*y_n^*|<\frac{a_{j_n^*+1}^*+1}{q_{j_n^*+1}^*}=\frac{a_{j_n^*+1}^*+1}{a_{j_n^*+1}^*q_{j_n^*}^*+q_{j_n^*-1}^*}=\frac{1+1/a_{j_n^*+1}^*}{q_{j_n^*}^*+q_{j_n^*-1}^*/a_{j_n^*+1}^*}\le\frac{2}{q_{j_n^*}^*},\]
and the right-hand side tends to $0$ as $n$ grows.  This proves the following:

\begin{prop}\label{prop: F_O^*-expn}
Let $z^*=(x^*,y^*)\in\Omega^*$ with $x^*$ irrational.  Then the right-hand side of \eqref{eqn: dual Farey--Ostrowski expn} equals $y^*$.
\end{prop}

As mentioned in \S\ref{subsec: Farey--Ostrowski expansions}, we call the expression in \eqref{eqn: dual Farey--Ostrowski expn} the \emph{dual Farey--Ostrowski expansion} of $y^*$ with respect to $x^*$.  Let $\ell_n^*\coloneqq \text{max}\{\lambda_n^*-(a_{j_n^*+1}^*-b_{j_n^*+1}^*),0\}$.  With reasoning similar to that used to derive \eqref{eqn: U_n, S_n in terms of P_j, Q_j}, one finds that the integers $S_n^*$ and $U_n^*$ from \eqref{eqn: Sn^* and Un^*} may be written in terms of the dual Ostrowski integers $Q_j^*$ and $P_j^*$, respectively:
\begin{equation}\label{eqn: S_n^*, U_n^* in terms of Q_j^*, P_j^*}
 S_n^*=Q_{j_n^*}^*+\ell_n^*q_{j_n^*}^*
\quad \text{and} \quad
U_n^*=P_{j_n^*}^*+\ell_n^*p_{j_n^*}^*,
\end{equation}
where $Q_{-1}^*=P_{-1}^*\coloneqq 0$.

\section{The natural extension of the (dual) Farey--Ostrowski map}\label{sec: The natural extension of the (dual) Farey--Ostrowski map}

In this section, we use the dual Farey--Ostrowski map $F_O^*$ to construct the natural extension\footnote{See, e.g., \S5.3 of \cite{DK2021} for details on natural extensions.} of the Farey--Ostrowksi map $F_O$ and vice versa.  In particular, we introduce in \S\ref{subsubsec: The (dual) natural extension map} two maps $\bm F_O$ and $\bm F_O^*$ defined on a common domain $\bm \Omega\subset\Omega\times\Omega^*$ and prove some basic properties---including the fact (analogous to Remark \ref{rmk: bm T^*=bm T^{-1}}) that $\bm F_O^*=\bm F_O^{-1}$---and technical lemmas about them.  The remainder of \S\ref{subsec: The natural extension} is devoted to showing that $(\bm \Omega,\mathcal{B},\bm\nu,\bm F_O)$ is the natural extension of $(\Omega,\mathcal{B},\nu, F_O)$ (where $\bm \nu$ is an explicit, infinite, $\sigma$-finite, a.c.i.m.~for $\bm F_O$ and $\nu$ is the measure from Theorem \ref{thm: existence_of_aci_measure}) and that the inverse system $(\bm \Omega,\mathcal{B},\bm \nu, \bm F_O^*)$ is the natural extension of $(\Omega^*,\mathcal{B},\nu^*, F_O^*)$ (where $\nu^*$ is the unique---up to a positive scalar---$\sigma$-finite, a.c.i.m.~for $F_O^*$).  Explicit densities of both $\nu$ and $\nu^*$ are obtained in \S\ref{subsubsec: The natural extension}.  In \S\ref{subsec: (Inhomogeneous) Perron formulas}, we establish `Perron-like' formulas relating orbits under $\bm F_O$ and $\bm F_O^*$ to several quantities of interest in (inhomogeneous) Diophantine approximation.

\subsection{The natural extension}\label{subsec: The natural extension}

\subsubsection{The (dual) natural extension map}\label{subsubsec: The (dual) natural extension map}

\begin{figure}[t]
\includestandalone[width=1\textwidth]{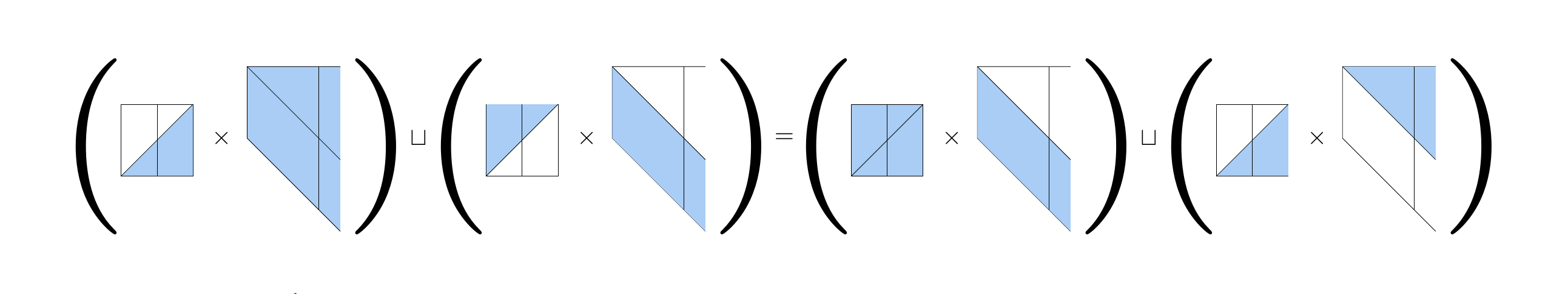}
\caption{Schematic representation of the natural extension domain $\bm\Omega$ as defined in \eqref{eqn: bm Omega}.}\label{fig: natl_extn_FO_schematic}
\end{figure}

Recall from \eqref{eqn: FO admissible words} and \eqref{eqn: FO^* admissible words} the sets $\mathcal{A}_{F_O}$ and $\mathcal{A}_{F_O}^*$ of $F_O$- and $F_O^*$-admissible words, respectively.  As with $T^*$ and $T$, the map $F_O^*$ is dual to $F_O$ in the sense that
\begin{equation}\label{eqn: dual sequences}
(\varepsilon_1\cdots\varepsilon_n,\delta_1\cdots \delta_n)\in\mathcal{A}_{F_O} \qquad \iff \qquad (\varepsilon_n\cdots\varepsilon_1,\delta_n\cdots \delta_1)\in\mathcal{A}_{F_O}^*.
\end{equation}
Recall the subregions of $\Omega$ and $\Omega^*$ defined in \eqref{eqn: Omega_L, etc.} and \eqref{eqn: Omega_L^*, etc.}, respectively, and let
\begin{equation}\label{eqn: bm Omega}
\bm \Omega\coloneqq (\Omega_D\times \Omega^*)\sqcup (\Omega_U\times \Omega_D^*)
=(\Omega\times \Omega_D^*)\sqcup (\Omega_D\times \Omega_U^*);
\end{equation}
see the schematic representation in Figure \ref{fig: natl_extn_FO_schematic}.
Define $\bm{F}_O, \bm{F}_O^*:\bm{\Omega}\to\bm{\Omega}$, where for $\bm{z}\coloneqq(z,z^*)=(x,y,x^*,y^*)\in\bm{\Omega}$, 
\begin{equation}\label{eqn: Farey--Ost_NE_map}
\bm{F}_O(\bm z)\coloneqq (M_{\varepsilon,\delta}^{-1}\cdot z,M_{\varepsilon,\delta}^*\cdot z^*)=\left(\frac{x-\varepsilon}{1-\varepsilon-x},(-1)^\varepsilon\frac{y-\delta x}{1-\varepsilon-x},\frac{(1-\varepsilon)x^*+1}{\varepsilon x^*+1},(-1)^\varepsilon\frac{y^*-\delta}{\varepsilon x^*+1}\right), \quad z\in\Omega_{\varepsilon,\delta},
\end{equation}
and $\bm F_O^*(\bm z)\coloneqq \bm z$ if $x^*=0$, and otherwise
\begin{equation}\label{eqn: dual_Farey--Ost_NE_map}
\begin{split}
\bm{F}_O^*(\bm z)\coloneqq &(M_{\varepsilon,\delta}\cdot z,(M_{\varepsilon,\delta}^*)^{-1}\cdot z^*)\\
=&\left(\frac{(1-\varepsilon)x+\varepsilon}{x+1},\frac{(1-\varepsilon)\delta x+y-\varepsilon\delta}{x+1},(-1)^{\varepsilon}\frac{x^*-1}{\varepsilon x^*+1-\varepsilon},\frac{\varepsilon\delta x^*+(-1)^{\varepsilon}y^*+(1-\varepsilon)\delta}{\varepsilon x^*+1-\varepsilon}\right), \quad z^*\in\Omega_{\varepsilon,\delta}^*;
\end{split}
\end{equation}
that $\bm{F}_O(\bm{\Omega}),\bm{F}_O^*(\bm{\Omega})\subset\bm{\Omega}$ follows from Lemma \ref{lem: F_O_NE_map_bijective} below.

\begin{remark}\label{rmk: Farey NE a factor of F_O NE}
The natural extension map $\F$ of the Farey map from \eqref{eqn: Ito's NE of Farey} is obtained as a factor of $\bm F_O$ via the projection $(x,y,x^*,y^*)\mapsto (x,x^*)$.
\end{remark}

We shall see below that $\bm F_O$ and $\bm F_O^*$ are the natural extension maps of $F_O$ and $F_O^*$, respectively.  The next result is analogous to Remark \ref{rmk: bm T^*=bm T^{-1}}, which states that the natural extension $\bm T^*$ of the dual Ostrowksi map $T^*$ is the inverse of the natural extension $\bm T$ of the Ostrowski map $T$. 

\begin{lem}\label{lem: F_O_NE_map_bijective}
The map $\bm{F}_O:\bm{\Omega}\to\bm{\Omega}$ is (up to null-sets) a bijection, and $\bm F_O^*=\bm F_O^{-1}$ is the inverse of $\bm F_O$.
\end{lem}
\begin{proof}
Consider the partition of $\bm{\Omega}$ into the four sets $\Omega_{0,0}\times\Omega^*$, $\Omega_{1,0}\times\Omega^*$, $\Omega_{0,1}\times\Omega_{D}^*$ and $\Omega_{1,1}\times\Omega_D^*$.  By Lemmas \ref{lem: fund_partn_F_O_images} and \ref{lem: fund_partn_F_O^*_images}, $\bm{F}_O$ maps these (up to null-sets) bijectively onto $\Omega_D\times\Omega_{0,0}^*$, $\Omega\times\Omega_{1,0}^*$, $\Omega\times\Omega_{0,1}^*$ and $\Omega_D\times\Omega_{1,1}^*$, respectively, and these latter four sets also form a partition of $\bm{\Omega}$, proving the first statement.  For the second statement, let $\bm z_0=(z_0,z_0^*)\in \bm\Omega$, and let $\bm z_1=(z_1,z_1^*)\coloneqq \bm F_O(\bm z_0)$.  From the observations above, it is evident that $\varepsilon\coloneqq\varepsilon(z_0)=\varepsilon^*(z_1^*)$ and $\delta\coloneqq \delta(z_0)=\delta^*(z_1^*)$, and thus
\[\bm F_O^*(\bm z_1)=(M_{\varepsilon,\delta}\cdot z_1,(M_{\varepsilon,\delta}^*)^{-1}\cdot z_1^*)=\bm F_O^{-1}(\bm z_1). \qedhere\]
\end{proof}

Suppose $(z,z^*)=(x,y,x^*,y^*)\in\bm \Omega$ and that $x$ and $y$ have itineraries under $F_O$ given by $(\varepsilon_n)_{n\ge 1}$ and $(\delta_n)_{n\ge 1}$, respectively, and that $x^*$ and $y^*$ have itineraries under $F_O^*$ given by $(\varepsilon_n^*)_{n\ge 1}$ and $(\delta_n^*)_{n\ge 1}$, respectively.  Iterating \eqref{eqn: Farey--Ost_NE_map}, we have
\begin{equation}\label{eqn: iterates of bm F_O}
\bm F_O^n(z,z^*)=\left(\left(M_{\varepsilon_1,\delta_1}\cdots M_{\varepsilon_n,\delta_n}\right)^{-1}\cdot z, (M_{\varepsilon_n,\delta_n}^*\cdots M_{\varepsilon_1,\delta_1}^*)\cdot z^*\right).
\end{equation}
Letting $(z_n,z_n^*)\coloneqq \bm F_O^n(\bm z)$, $n\in\mathbb{N}$, we have by construction of the map $\bm F_O$ that the itineraries of $z_n=(x_n,y_n)$ and of\footnote{The notation $(x_n^*,y_n^*)$ is recycled here and should not be confused with the forward $F_O^*$-orbit of $z^*$ from \eqref{eqn: zn_epsn_deltn_dual}.  Similar recycling of $(x_n,y_n)$ will follow, but we trust that the meaning shall be clear by context.} $z_n^*=(x_n^*,y_n^*)$ under $F_O$ and $F_O^*$, respectively, are
\begin{equation}\label{eqn: itineraries after bm F_O^n}
\begin{pmatrix}
\varepsilon_{n+1}\varepsilon_{n+2}\cdots\\
\delta_{n+1}\delta_{n+2}\cdots 
\end{pmatrix}
\qquad \text{and} \qquad 
\begin{pmatrix}
\varepsilon_{n}\cdots\varepsilon_{1}\varepsilon_{1}^*\varepsilon_{2}^*\cdots\\
\delta_{n}\cdots\delta_{1}\delta_{1}^*\delta_{2}^*\cdots 
\end{pmatrix}.
\end{equation}
Similarly, iterating \eqref{eqn: dual_Farey--Ost_NE_map} gives
\begin{equation}\label{eqn: iterates of bm F_O^*} 
(\bm F_O^*)^n(z,z^*)=\left(\left(M_{\varepsilon_n^*,\delta_n^*}\cdots M_{\varepsilon_1^*,\delta_1^*}\right)\cdot z,\left(M_{\varepsilon_1^*,\delta_1^*}^*\cdots M_{\varepsilon_n^*,\delta_n^*}^*\right)^{-1}\cdot z^*\right).
\end{equation}
Recycling notation and now letting $(z_n,z_n^*)=(\bm F_O^*)^n(\bm z)$, $n\in\mathbb{N}$, we similarly have that the itineraries of $z_n=(x_n,y_n)$ and of $z_n^*=(x_n^*,y_n^*)$ under $F_O$ and $F_O^*$, respectively, are
\begin{equation}\label{eqn: itineraries after bm (F_O^*)^n}
\begin{pmatrix}
\varepsilon_{n}^*\cdots\varepsilon_{1}^*\varepsilon_{1}\varepsilon_{2}\cdots\\
\delta_{n}^*\cdots\delta_{1}^*\delta_{1}\delta_{2}\cdots 
\end{pmatrix}
\qquad \text{and} \qquad 
\begin{pmatrix}
\varepsilon_{n+1}^*\varepsilon_{n+2}^*\cdots\\
\delta_{n+1}^*\delta_{n+2}^*\cdots 
\end{pmatrix}.
\end{equation}

Recall from Lemma \ref{lem: product of B_ab's and B_ab^*'s} the notation $\alpha_n=p_nQ_n-q_nP_n$ and\footnote{This notation is also extended to the case that $a_0^*$ and $b_0^*$ are not necessarily $0$; see the discussion prior to Lemma \ref{lem: product of B_ab^*'s}.} $\alpha_n^*=p_n^*Q_n^*-q_n^*P_n^*$, $n\ge 0$, and set $\alpha_n=\alpha_{n}^*\coloneqq 0$ for $n<0$.  Analogous to this lemma, the entries of the matrix products in \eqref{eqn: iterates of bm F_O} and \eqref{eqn: iterates of bm F_O^*} above may be determined explicitly; a proof of the following is found in the appendix (Lemmas \ref{lem: appendix: product of M_eps,delta's} and \ref{lem: appendix: product of M_eps,delta^*'s}).

\begin{lem}\label{lem: product of M_eps,delta's and M_eps,delta^*'s}
With notation as above, the entries of the matrices appearing in \eqref{eqn: iterates of bm F_O} are
\[
M_{\varepsilon_1,\delta_1}\cdots M_{\varepsilon_n,\delta_n}=\begin{pmatrix}
u_n & 0 & t_n\\
w_n & 1 & v_n\\
s_n & 0 & r_n
\end{pmatrix}
\quad \text{and} \quad 
M_{\varepsilon_n,\delta_n}^*\cdots M_{\varepsilon_1,\delta_1}^*=\begin{pmatrix}
u_n & 0 & s_n\\
(-1)^{j_n+1}U_n & (-1)^{j_n} & (-1)^{j_n+1}S_n\\
t_n & 0 & r_n\\
\end{pmatrix},\]
where $u_n$, $t_n$, $s_n$, $r_n$, $U_n$ and $S_n$ are defined as in \eqref{eqn: un, tn, sn, rn} and \eqref{eqn: Sn and Un}, and where
\begin{equation}\label{eqn: wn and vn}
w_n\coloneqq \lambda_n\alpha_{j_n}+\alpha_{j_n-1}+\ell_n \quad \text{and} \quad v_n\coloneqq \alpha_{j_n},
\end{equation}
with $j_n$ and $\lambda_n$ the integers from \eqref{eqn: j_n, lambda_n} and $\ell_n=\min\{\lambda_n,b_{j_{n}+1}\}$.

Similarly, the entries of the matrices appearing in \eqref{eqn: iterates of bm F_O^*} are
\[
M_{\varepsilon_1^*,\delta_1^*}^*\cdots M_{\varepsilon_n^*,\delta_n^*}^*=\begin{pmatrix}
t_n^* & 0 & u_n^*\\
v_n^* & (-1)^{j_n^*+1} & w_n^*\\
r_n^* & 0 & s_n^*
\end{pmatrix}
\quad \text{and} \quad 
M_{\varepsilon_n^*,\delta_n^*}\cdots M_{\varepsilon_1^*,\delta_1^*}=\begin{pmatrix}
t_n^* & 0 & r_n^*\\
U_n^* & 1 & S_n^*\\
u_n^* & 0 & s_n^*\\
\end{pmatrix},
\]
where $u_n^*$, $t_n^*$, $s_n^*$, $r_n^*$, $U_n^*$ and $S_n^*$ are defined as in \eqref{eqn: tn^*, un^*, rn^*, sn^*} and \eqref{eqn: Sn^* and Un^*}, and where
 \[w_n^*\coloneqq \lambda_n^*\alpha_{j_n^*}^*+\alpha_{j_n^*-1}^*+(-1)^{j_n^*}\ell_n^*
\quad \text{and} \quad 
v_n^*\coloneqq \alpha_{j_n^*}^*,
\]
with $j_n^*$ and $\lambda_n^*$ the integers from \eqref{eqn: j_n^*, lambda_n^*} and $\ell_n^*=\max\{\lambda_n^*-(a_{j_n^*+1}^*-b_{j_n^*+1}^*),0\}$.
\end{lem}

We collect here two more lemmas which will be needed in \S\ref{subsubsec: Cylinders generate the Borel sigma-algebra} and Theorem \ref{thm: NE rel. equid.} below.

\begin{lem}\label{lem: r_nw_n-s_nv_n=(-1)^j_n S_n}
With notation as above, 
\[r_nw_n-s_nv_n=(-1)^{j_n}S_n \qquad \text{and} \qquad r_n^*w_n^*-s_n^*v_n^*=(-1)^{j_n^*}S_n^*\]
for all $n\ge 1$.
\end{lem}
\begin{proof}
For the first equality,
\begin{align*}
r_nw_n-s_nv_n&=q_{j_n}(\lambda_n\alpha_{j_n}+\alpha_{j_n-1}+\ell_n)-(\lambda_nq_{j_n}+q_{j_n-1})\alpha_{j_n} && \text{(by \eqref{eqn: un, tn, sn, rn} and \eqref{eqn: wn and vn})}\\
&=q_{j_n}\alpha_{j_n-1}-q_{j_n-1}\alpha_{j_n}+\ell_nq_{j_n} && \\
&=q_{j_n}(p_{j_n-1}Q_{j_n-1}-q_{j_n-1}P_{j_n-1})-q_{j_n-1}(p_{j_n}Q_{j_n}-q_{j_n}P_{j_n})+\ell_nq_{j_n} && \\
&=p_{j_n-1}q_{j_n}Q_{j_n-1}-q_{j_n-1}p_{j_n}Q_{j_n}+q_{j_n-1}q_{j_n}(P_{j_n}-P_{j_n-1})+\ell_nq_{j_n} && \\
&=p_{j_n-1}q_{j_n}Q_{j_n-1}-q_{j_n-1}p_{j_n}(Q_{j_n-1}+(-1)^{j_n-1}b_{j_n}q_{j_n-1})\\
&\qquad +q_{j_n-1}q_{j_n}((-1)^{j_n-1}b_{j_n}p_{j_n-1})+\ell_nq_{j_n} && \text{(by \eqref{eqn: Qn and Pn})}\\
&=(-1)^{j_n}Q_{j_n-1}-b_{j_n}q_{j_n-1}+\ell_nq_{j_n} && \\
&=(-1)^{j_n}(Q_{j_n-1}+(-1)^{j_n-1}b_{j_n}q_{j_n-1}+(-1)^{j_n}\ell_nq_{j_n}) && \\
&=(-1)^{j_n}(Q_{j_n}+(-1)^{j_n}\ell_nq_{j_n}) && \text{(by \eqref{eqn: Qn and Pn})}\\
&=(-1)^{j_n}S_n && \text{(by \eqref{eqn: U_n, S_n in terms of P_j, Q_j})}.
\end{align*}
The proof of the second equality is nearly identical.  
\end{proof}

Let $||\cdot||_1$ denote the $1$-norm on $\bm \Omega$. 
\begin{lem}\label{lem: uniform convergence bm F_O and bm F_O^*}
For any fixed $z=(x,y)\in\Omega$ with $x$ irrational, $||\bm F_O^n(x,y,x^*,y^*)-\bm F_O^n(x,y,0,0)||_1\to 0$ uniformly as $n\to\infty$, where $(x^*,y^*)\in\Omega^*$.  Similarly, for any fixed $z^*=(x^*,y^*)\in\Omega^*$ with $x^*$ irrational, $||(\bm F_O^*)^n(x,y,x^*,y^*)-(\bm F_O^*)^n(0,0,x^*,y^*)||_1\to 0$ uniformly as $n\to\infty$, where $(x,y)\in\Omega$.
\end{lem}
\begin{proof}
We begin with the first statement.  Let $\bm z=(x,y,x^*,y^*)\in\bm\Omega$ with $x$ irrational, and set $(x_n,y_n,x_n^*,y_n^*)=\bm F_O^n(\bm z)$.  By \eqref{eqn: iterates of bm F_O} and Lemma \ref{lem: product of M_eps,delta's and M_eps,delta^*'s},
\begin{align*}
&||\bm F_O^n(x,y,x^*,y^*)-\bm F_O^n(x,y,0,0)||_1\\
&=\left|\left|\left(x_n,y_n,\frac{u_nx^*+s_n}{t_nx^*+r_n},(-1)^{j_n}\frac{y^*-(U_nx^*+S_n)}{t_nx^*+r_n}\right)-\left(x_n,y_n,\frac{s_n}{r_n},(-1)^{j_n+1}\frac{S_n}{r_n}\right)\right|\right|_1\\
&=\left|\frac{u_nx^*+s_n}{t_nx^*+r_n}-\frac{s_n}{r_n}\right|+\left|\frac{y^*-(U_nx^*+S_n)}{t_nx^*+r_n}+\frac{S_n}{r_n}\right|\\
&=\frac{|u_nr_n-s_nt_n|x^*}{r_n(t_nx^*+r_n)}+\frac{|r_ny^*-(r_nU_n-t_nS_n)x^*|}{r_n(t_nx^*+r_n)}
\le \frac{x^*}{r_n(t_nx^*+r_n)}+\frac{|y^*|}{t_nx^*+r_n}+\frac{|r_nU_n-t_nS_n|x^*}{r_n(t_nx^*+r_n)},
\end{align*}
where the final inequality uses $|u_nr_n-s_nt_n|=1$ and the triangle inequality.  We claim that each of these three final terms tends to $0$ uniformly as $n$ tends to infinity.  The first term is no greater than $1/r_nt_n$, so the claim holds.  For the second term, note that by definition of $\Omega^*$, $|y^*|\le 1$ if $x^*\le 1$ and $|y^*|\le x^*$ otherwise, whence
\[\frac{|y^*|}{t_nx^*+r_n}\le\begin{cases}
\frac{1}{r_n}, & x^*\le 1,\\
\frac{1}{t_n}, & x^*>1.
\end{cases}\]
Since by \eqref{eqn: un, tn, sn, rn}, $t_n/r_n$ is a {\sc rcf}-convergent of $x\in(0,1)$, the right-hand side is no greater than $1/t_n$, so the claim also holds here.  
Lastly,
\[\frac{|r_nU_n-t_nS_n|x^*}{r_n(t_nx^*+r_n)}\le \frac{|r_nU_n-t_nS_n|}{r_nt_n}=\frac1{t_n}\left|U_n-\frac{t_n}{r_n}S_n\right|.\]
Again using the fact that $t_n/r_n$ is a {\sc rcf}-convergent of $x\in(0,1)$ and the elementary property $|x-t_n/r_n|<1/r_n^2$ of {\sc rcf}s, the right-hand side is no greater than
\begin{equation}\label{eqn: final expression to check}
\frac{1}{t_n}\left(|U_n-xS_n|+\frac{|S_n|}{r_n^2}\right).
\end{equation}
From the comments following \eqref{eqn: Sn and Un}, $|U_n-xS_n|\to y\in [0,1]$.  Moreover, using the final two coordinates of $\bm F_O^n(x,y,0,0)$ from the beginning of the proof and the definition of $\Omega^*$, $|S_n|/r_n\le s_n/r_n+1$.  These observations---together with the definitions of $s_n$, $r_n$ and $t_n$ from \eqref{eqn: un, tn, sn, rn}---imply that \eqref{eqn: final expression to check} tends to $0$ uniformly, proving the first statement.

For the second statement---recycling notation---let $\bm z=(x,y,x^*,y^*)\in\bm\Omega$ with $x^*$ irrational, and set $(x_n,y_n,x_n^*,y_n^*)=(\bm F_O^*)^n(x,y,x^*,y^*)$.  Using \eqref{eqn: iterates of bm F_O^*}, Lemma \ref{lem: product of M_eps,delta's and M_eps,delta^*'s}, $|u_n^*r_n^*-s_n^*t_n^*|=1$ and the fact that $x,y\in[0,1]$, 
\begin{align*}
||(\bm F_O^*)^n(x,y,x^*,y^*)-(\bm F_O^*)^n(0,0,x^*,y^*)||_1=&\left|\left|\left(\frac{t_n^*x+r_n^*}{u_n^*x+s_n^*},\frac{y+U_n^*x+S_n^*}{u_n^*x+s_n^*},x_n^*,y_n^*\right)-\left(\frac{r_n^*}{s_n^*},\frac{S_n^*}{s_n^*},x_n^*,y_n^*\right)\right|\right|_1\\
=&\left|\frac{t_n^*x+r_n^*}{u_n^*x+s_n^*}-\frac{r_n^*}{s_n^*}\right|+\left|\frac{y+U_n^*x+S_n^*}{u_n^*x+s_n^*}-\frac{S_n^*}{s_n^*}\right|\\
=&\left|\frac{(u_n^*r_n^*-s_n^*t_n^*)x}{s_n^*(u_n^*x+s_n^*)}\right|+\left|\frac{s_n^*y+(s_n^*U_n^*-u_n^*S_n^*)x}{s_n^*(u_n^*x+s_n^*)}\right|\\
\le &\left|\frac{x}{s_n^*(u_n^*x+s_n^*)}\right|+\left|\frac{y}{u_n^*x+s_n^*}\right|+\left|\frac{(s_n^*U_n^*-u_n^*S_n^*)x}{s_n^*(u_n^*x+s_n^*)}\right|\\
\le &\frac{1}{(s_n^*)^2}+\frac{1}{s_n^*}+\frac{1}{s_n^*}\left|U_n^*-\frac{u_n^*}{s_n^*}S_n^*\right|.
\end{align*}
The first two terms tend to zero uniformly, so only the third remains.  Note---again using \eqref{eqn: iterates of bm F_O^*} and Lemma \ref{lem: product of M_eps,delta's and M_eps,delta^*'s}---that
\[\left|x^*-\frac{u_n^*}{s_n^*}\right|=\left|\frac{t_n^*x_n^*+u_n^*}{r_n^*x_n^*+s_n^*}-\frac{u_n^*}{s_n^*}\right|=\frac{x_n^*}{s_n^*(r_n^*x_n^*+s_n^*)},\]
so
\[
\frac{1}{s_n^*}\left|U_n^*-\frac{u_n^*}{s_n^*}S_n^*\right|\le \frac{1}{s_n^*}\left(\left|U_n^*-x^*S_n^*\right|+\frac{x_n^*S_n^*}{s_n^*(r_n^*x_n^*+s_n^*)}\right)
\le \frac{1}{s_n^*}\left(\left|U_n^*-x^*S_n^*\right|+\frac{S_n^*}{s_n^*r_n^*}\right).\]
But $\left|U_n^*-x^*S_n^*\right|\to |y^*|$, and $S_n^*/s_n^*\le 1$ (since this equals $y_n$ when $x=y=0$).  It follows that the previous line tends to zero uniformly, completing the proof.
\end{proof}

\subsubsection{Cylinders generate the Borel \texorpdfstring{$\sigma$}{sigma}-algebra}\label{subsubsec: Cylinders generate the Borel sigma-algebra}

Throughout the remainder of \S\ref{subsec: The natural extension}, we restrict to the full-measure, $F_O$- and $F_O^*$-invariant subsets of $\Omega$ and $\Omega^*$ for which $x$ and $x^*$ are irrational, and denote these again by $\Omega$ and $\Omega^*$, respectively.  Similarly, we restrict to the full-measure, $\bm F_O$-invariant subset of $\bm \Omega$ for which $x$ and $x^*$ are irrational and denote this again by $\bm \Omega$.  Recall from \eqref{eqn: FO cylinders} and \eqref{eqn: FO^* cylinders} the definitions of cylinder sets corresponding to $F_O$- and $F_O^*$-admissible words.

\begin{lem}\label{lem: Borel sigma algebras on Omega and Omega^*}
The Borel $\sigma$-algebras on $\Omega$ and on $\Omega^*$ are generated, respectively, by
\[\{\mathcal{C}_{F_O}(\varepsilon_1\cdots \varepsilon_n,\delta_1\cdots \delta_n) \mid (\varepsilon_1\cdots \varepsilon_n,\delta_1\cdots \delta_n)\in\mathcal{A}_{F_O}\}\]
and 
\[\{\mathcal{C}_{F_O}^*(\varepsilon_1^*\cdots \varepsilon_n^*,\delta_1^*\cdots \delta_n^*) \mid (\varepsilon_1^*\cdots \varepsilon_n^*,\delta_1^*\cdots \delta_n^*)\in\mathcal{A}_{F_O}^*\}.\]
\end{lem}
\begin{proof}
Let $\mathcal{B}$ denote the Borel $\sigma$-algebra on $\Omega$ and $\mathcal{C}$ the $\sigma$-algebra generated by 
\[\{\mathcal{C}_{F_O}(\varepsilon_1\cdots \varepsilon_n,\delta_1\cdots \delta_n) \mid (\varepsilon_1\cdots \varepsilon_n,\delta_1\cdots \delta_n)\in\mathcal{A}_{F_O}\}.\]
It is clear that $\mathcal{C}\subset\mathcal{B}$, so we must show $\mathcal{B}\subset\mathcal{C}$.  For this, it suffices to show that any open set $U\subset\Omega$ belongs to $\mathcal{C}$.  To do so, we will prove that for any $z\in\Omega$, the diameter of $\mathcal{C}_{F_O}(\varepsilon_1\cdots \varepsilon_n,\delta_1\cdots \delta_n)$ tends to $0$ as $n\to\infty$, where $\varepsilon_k=\varepsilon_k(z)$ and $\delta_k=\delta_k(z)$.  Now
\[\mathcal{C}_{F_O}(\varepsilon_1\cdots \varepsilon_n,\delta_1\cdots \delta_n)\subset M\cdot \Omega,\]
where $M=M_{\varepsilon_1,\delta_1}\cdots M_{\varepsilon_n,\delta_n}$.  By Lemma \ref{lem: product of M_eps,delta's and M_eps,delta^*'s}, the right-hand side is a quadrilateral with vertices
\[v_{0,1}\coloneqq M\cdot(0,1)=\left(\frac{t_n}{r_n},\frac{v_n+1}{r_n}\right), \quad v_{1,1}\coloneqq M\cdot(1,1)=\left(\frac{u_n+t_n}{s_n+r_n},\frac{w_n+v_n+1}{s_n+r_n}\right),\]
\[v_{0,0}\coloneqq M\cdot(0,0)=\left(\frac{t_n}{r_n},\frac{v_n}{r_n}\right), \quad v_{1,0}\coloneqq M\cdot(1,0)=\left(\frac{u_n+t_n}{s_n+r_n},\frac{w_n+v_n}{s_n+r_n}\right),\]
and it suffices to show that the side-lengths of this quadrilateral tend to $0$.  First, notice that
\[|v_{0,1}-v_{0,0}|^2=\frac1{r_n^2} \quad \text{and} \quad |v_{1,1}-v_{1,0}|^2=\frac{1}{(s_n+r_n)^2},\]
and both tend to $0$.  Using the fact that $|u_nr_n-t_ns_n|=|\det M|=1$ and Lemma \ref{lem: r_nw_n-s_nv_n=(-1)^j_n S_n}, one finds
\[|v_{1,1}-v_{0,1}|^2=\left(\frac1{r_n(s_n+r_n)}\right)^2+\left(\frac{r_nw_n-s_nv_n-s_n}{r_n(s_n+r_n)}\right)^2=\left(\frac1{r_n(s_n+r_n)}\right)^2+\left(\frac{(-1)^{j_n}S_n-s_n}{r_n(s_n+r_n)}\right)^2.\]
The first term tends to $0$, so it suffices to consider the second term.  Set $(x_n,y_n,x_n^*,y_n^*)\coloneqq \bm F_O^n(z,z^*)$ with $z^*=(0,0)$.  
By \eqref{eqn: iterates of bm F_O} and Lemma \ref{lem: product of M_eps,delta's and M_eps,delta^*'s}, 
\[\left(\frac{(-1)^{j_n}S_n-s_n}{r_n(s_n+r_n)}\right)^2=\left(\frac{y_n^*+x_n^*}{s_n+r_n}\right)^2.\]
By \eqref{eqn: un, tn, sn, rn}, $x_n^*=s_n/r_n\le \lambda_n+1$ and---by definition of the domain $\Omega^*$---we also have $-\lambda_n-1\le y_n^*\le 1$.  It follows that
\[\left(\frac{y_n^*+x_n^*}{s_n+r_n}\right)^2\le \left(\frac{\lambda_n+2}{(\lambda_n+1)q_{j_n}+q_{j_n-1}}\right)^2,\]
and this tends to $0$.  A similar arguments shows that 
\[|v_{1,0}-v_{0,0}|^2=\left(\frac1{r_n(s_n+r_n)}\right)^2+\left(\frac{r_nw_n-s_nv_n}{r_n(s_n+r_n)}\right)^2\]
tends to $0$, proving $\mathcal{C}=\mathcal{B}$.

For the second statement, it similarly suffices to show that for any $z^*\in\Omega^*$, the diameter of the cylinder $\mathcal{C}_{F_O}^*(\varepsilon_1^*\cdots \varepsilon_n^*,\delta_1^*\cdots \delta_n^*)$ tends to $0$ as $n\to\infty$, where $\varepsilon_k^*=\varepsilon_k^*(z^*)$ and $\delta_k^*=\delta_k^*(z^*)$.  Now
\[\mathcal{C}_{F_O}^*(\varepsilon_1^*\cdots \varepsilon_n^*,\delta_1^*\cdots \delta_n^*)\subset M^*\cdot \Omega^*,\]
where $M^*=M_{\varepsilon_1^*,\delta_1^*}^*\cdots M_{\varepsilon_n^*,\delta_n^*}^*$.  By Lemma \ref{lem: product of M_eps,delta's and M_eps,delta^*'s}, the right-hand side is a quadrilateral with vertices
\[v_{0,1}^*\coloneqq M^*\cdot(0,1)=\left(\frac{u_n^*}{s_n^*},\frac{w_n^*+(-1)^{j_n^*+1}}{s_n^*}\right), \quad v_{\infty,1}^*\coloneqq \lim_{t\to\infty} M\cdot(t,1)=\left(\frac{t_n^*}{r_n^*},\frac{v_n^*}{r_n^*}\right),\]
\[v_{0,0}^*\coloneqq M\cdot(0,0)=\left(\frac{u_n^*}{s_n^*},\frac{w_n^*}{s_n^*}\right), \quad v_{\infty,\infty}^*\coloneqq \lim_{t\to\infty}M\cdot(t,-t)=\left(\frac{t_n^*}{r_n^*},\frac{v_n^*+(-1)^{j_n^*}}{r_n^*}\right),\]
and it suffices to show that the side-lengths of this quadrilateral tend to $0$.  First, notice that
\[|v_{0,1}^*-v_{0,0}^*|^2=\frac1{(s_n^*)^2} \quad \text{and} \quad |v_{\infty,1}^*-v_{\infty,\infty}^*|^2=\frac{1}{(r_n^*)^2},\]
and both tend to $0$.  Using the fact that $|u_n^*r_n^*-t_n^*s_n^*|=|\det M^*|=1$ and Lemma \ref{lem: r_nw_n-s_nv_n=(-1)^j_n S_n}, one finds
\[|v_{\infty,1}^*-v_{0,1}^*|^2=\left(\frac1{r_n^*s_n^*}\right)^2+\left(\frac{s_n^*v_n^*-r_n^*w_n^*+(-1)^{j_n^*}r_n^*}{r_n^*s_n^*}\right)^2=\left(\frac1{r_n^*s_n^*}\right)^2+\left(\frac{S_n^*-r_n^*}{r_n^*s_n^*}\right)^2.\]
The first term tends to $0$, so it suffices to consider the second term.  Set $(x_n,y_n,x_n^*,y_n^*)\coloneqq \bm (F_O^*)^n(z,z^*)$ with $z=(0,0)$.  
By \eqref{eqn: iterates of bm F_O^*} and Lemma \ref{lem: product of M_eps,delta's and M_eps,delta^*'s},
\[\left(\frac{S_n^*-r_n^*}{r_n^*s_n^*}\right)^2=\left(\frac{y_n-x_n}{r_n^*}\right)^2.\]
Since $(x_n,y_n)\in\Omega=[0,1]^2$, the previous expression tends to $0$.  Similarly, one finds
\begin{multline*}
|v_{\infty,\infty}^*-v_{0,0}^*|^2=\left(\frac{1}{r_n^*s_n^*}\right)^2+\left(\frac{s_n^*v_n^*-r_n^*w_n^*+(-1)^{j_n^*}s_n^*}{r_n^*s_n^*}\right)^2\\
=\left(\frac{1}{r_n^*s_n^*}\right)^2+\left(\frac{S_n^*-s_n^*}{r_n^*s_n^*}\right)^2=\left(\frac{1}{r_n^*s_n^*}\right)^2+\left(\frac{y_n-1}{r_n^*}\right)^2,
\end{multline*}
which tends to $0$.  This completes the proof.
\end{proof}

\begin{cor}\label{cor: Borel sigma algebra on bm Omega}
The Borel $\sigma$-algebra $\mathcal{B}$ on $\bm \Omega$ is generated by the Cartesian products 
\[\mathcal{C}_{F_O}(\varepsilon_1\cdots \varepsilon_m,\delta_1\cdots \delta_m)\times \mathcal{C}_{F_O}^*(\varepsilon_1^*\cdots \varepsilon_n^*,\delta_1^*\cdots \delta_n^*)\] 
of cylinder sets, where 
\[(\varepsilon_1\cdots \varepsilon_m,\delta_1\cdots \delta_m)\in \mathcal{A}_{F_O},\quad (\varepsilon_1^*\cdots \varepsilon_n^*,\delta_1^*\cdots \delta_n^*)\in\mathcal{A}_{F_O}^*\quad \text{and} \quad \varepsilon_1^*=\delta_1^* \implies \delta_1=0.\]
\end{cor}
\begin{proof}
Let $\bm z=(z,z^*)\in \bm \Omega$, and let $(\varepsilon_k,\delta_k,\varepsilon_k^*,\delta_k^*)\coloneqq (\varepsilon_k(z),\delta_k(z),\varepsilon_k^*(z^*),\delta_k^*(z^*))$, $k\in\mathbb{N}_+$.  By definition of $\bm \Omega$, we have $\varepsilon_1^*=\delta_1^* \implies \delta_1=0$.  Moreover, from the proof Lemma \ref{lem: Borel sigma algebras on Omega and Omega^*}, it is clear that the diameter of 
\[\mathcal{C}_{F_O}(\varepsilon_1\cdots \varepsilon_n,\delta_1\cdots \delta_n)\times \mathcal{C}_{F_O}^*(\varepsilon_1^*\cdots \varepsilon_n^*,\delta_1^*\cdots \delta_n^*)\]
tends to $0$ as $n\to\infty$, and from this the statement follows.
\end{proof}

\subsubsection{Invariant measure}\label{subsubsec: Invariant measure}

Define an infinite, $\sigma$-finite, absolutely continuous measure $\bm{\nu}$ on $\bm{\Omega}$ with density $d\bm{\nu}/d\lambda=K$, where 
\begin{equation}\label{eqn: bm nu density}
K(\bm z)\coloneqq\frac{1}{(1+xx^*)^3}.
\end{equation}

\begin{lem}\label{lem: Ost_NE measure is invariant}
The measure $\bm\nu$ is $\bm{F}_O$- and $\bm F_O^*$-invariant. 
\end{lem}
\begin{proof}
Let $\bm z=(z,z^*)=(x,y,x^*,y^*)\in\bm{\Omega}$ and set $\varepsilon=\varepsilon(z)$.  Using \eqref{eqn: Farey--Ost_NE_map}, one finds that the Jacobian of $\bm{F}_O$ at $\bm z$, denoted $D\bm{F}_O(\bm z)$, is lower-triangular with entries $(-1)^\varepsilon/(1-\varepsilon-x)^2$, $(-1)^\varepsilon/(1-\varepsilon-x)$, $(-1)^\varepsilon/(\varepsilon x^*+1)^2$ and $(-1)^\varepsilon/(\varepsilon x^*+1)$ along the main diagonal, and hence $|\det D\bm{F}_O(\bm z)|=1/|(1-\varepsilon-x)(\varepsilon x^*+1)|^3$.  Using this and \eqref{eqn: Farey--Ost_NE_map}, one computes 
\[K(\bm{F}_O(\bm z))|\det D\bm{F}_O(\bm z)|=K(\bm z).\]
Thus, via a change of coordinates, we have that for any $A\in\mathcal{B}$,
\[\bm\nu(\bm{F}_O^{-1}(A))=\int_{\bm{F}_O^{-1}(A)}K(\bm z)d\lambda(\bm z)=\int_A K(\bm{F}_O(\bm z))|\det D\bm{F}_O(\bm z)|d\lambda(\bm z)=\int_A K(\bm z)d\lambda(\bm z)=\bm\nu(A).\]
Since $\bm F_O^*=\bm F_O^{-1}$ by Lemma \ref{lem: F_O_NE_map_bijective}, the measure $\bm \nu$ is also $\bm F_O^*$-invariant.
\end{proof}

\subsubsection{The natural extension}\label{subsubsec: The natural extension}

\begin{thm}\label{thm: NE_of_FO}
The dynamical system $(\bm \Omega, \mathcal{B},\bm \nu,\bm F_O)$ is the natural extension of $(\Omega,\mathcal{B},\nu,F_O)$.
\end{thm}
\begin{proof}
Let $\bm\pi:\bm \Omega\to \Omega$ be the projection $\bm\pi(z,z^*)\coloneqq z$.  Since the pushforward measure $\bm \nu\circ\bm\pi^{-1}$ is a $\sigma$-finite, a.c.i.m.~for $F_O$, Theorem \ref{thm: existence_of_aci_measure} implies that $\bm \nu\circ\bm\pi^{-1}$ is the unique (up to a positive scalar) such measure $\nu$.  Moreover, since $\bm\pi$ is measurable, measure-preserving, surjective and satisfies $\bm\pi\circ\bm F_O=F_O\circ \bm\pi$, we have that $(\Omega,\mathcal{B},\nu,F_O)$ is a factor of $(\bm \Omega, \mathcal{B},\bm \nu,\bm F_O)$.  Since $\bm F_O$ is invertible and $F_O$ is not, it remains to show that 
\[\bigvee_{n=0}^\infty \bm F_O^n\bm\pi^{-1}(\mathcal{C})=\mathcal{D},\]
where---for the remainder of the proof---$\mathcal{C}$ denotes the Borel $\sigma$-algebra on $\Omega$, $\mathcal{D}$ denotes the Borel $\sigma$-algebra on $\bm\Omega$, and $\bigvee_{n=0}^\infty \bm{F}_O^n\bm\pi^{-1}(\mathcal{C})$ denotes the smallest $\sigma$-algebra on $\bm{\Omega}$ containing the $\sigma$-algebras $\bm{F}_O^n\bm\pi^{-1}(\mathcal{C})$ for all $n\ge 0$.  

It is clear that $\bigvee_{n=0}^\infty \bm F_O^n\bm\pi^{-1}(\mathcal{C})\subset\mathcal{D}$; we must prove the reverse inclusion.  By Corollary \ref{cor: Borel sigma algebra on bm Omega}, it suffices to show that $\bm D\in \bigvee_{n=0}^\infty \bm F_O^n\bm\pi^{-1}(\mathcal{C})$, where $\bm D$ is any Cartesian product
\[\mathcal{C}_{F_O}(\varepsilon_1\cdots \varepsilon_m,\delta_1\cdots \delta_m)\times \mathcal{C}_{F_O}^*(\varepsilon_1^*\cdots \varepsilon_n^*,\delta_1^*\cdots \delta_n^*)\] 
of cylinder sets with
\[(\varepsilon_1\cdots \varepsilon_m,\delta_1\cdots \delta_m)\in \mathcal{A}_{F_O},\quad (\varepsilon_1^*\cdots \varepsilon_n^*,\delta_1^*\cdots \delta_n^*)\in\mathcal{A}_{F_O}^*\quad \text{and} \quad \varepsilon_1^*=\delta_1^* \implies \delta_1=0.\]
By \eqref{eqn: dual sequences} and the fact that $\varepsilon_1^*=\delta_1^* \implies \delta_1=0$, we have $(\varepsilon_n^*\cdots \varepsilon_1^*\varepsilon_1\cdots \varepsilon_m,\delta_n^*\cdots \delta_1^*\delta_1\cdots \delta_m)\in\mathcal{A}_{F_O}$.  Setting
\[C\coloneqq\mathcal{C}_{F_O}(\varepsilon_n^*\cdots \varepsilon_1^*\varepsilon_1\cdots \varepsilon_m,\delta_n^*\cdots \delta_1^*\delta_1\cdots \delta_m),\]
the proof of Lemma \ref{lem: F_O_NE_map_bijective} implies $\bm F_O^n\bm\pi^{-1}(C)=\bm D.$
\end{proof}

Computing the marginal density $\iint_{\Omega^*}K(\bm z)dx^*dy^*$ (and normalizing by a factor of $2$), we obtain Theorem \ref{thm: density_of_acim_of_F_O} as a corollary.  We also find that the dual map $F_O^*$ has a unique (up to positive scalar) a.c.i.m., and its density can be determined explicitly:

\begin{thm}\label{thm: invariant measure and NE of dual FO}
The dual Farey--Ostrowski map $F_O^*$ admits a $\sigma$-finite, a.c.i.m.~$\nu^*$ which is unique up to a positive scalar.  The measure $\nu^*$ is equivalent to Lebesgue, ergodic, and has density $d\nu^*/d\lambda=h^*$, where for $z^*=(x^*,y^*)\in\Omega^*$,
\[h^*(z^*)=\begin{cases}
\frac1{1+x^*}+\frac1{(1+x^*)^2}, & z^*\in \Omega_D^*,\\
\frac1{(1+x^*)^2}, & z^*\in \Omega_U^*.
\end{cases}\]
Moreover, $(\bm \Omega,\mathcal{B},\bm \nu, \bm F_O^*)$ is the natural extension of $(\Omega^*,\mathcal{B},\nu^*,F_O^*)$ (up to normalizing $\nu^*$ by a positive scalar).
\end{thm}
\begin{proof}
Let $\bm\pi^*:\bm\Omega\to\Omega^*$ be the projection $\bm\pi^*(z,z^*)\coloneqq z^*$ so that $\bm\pi^*\circ \bm F_O^*=F_O^*\circ \bm\pi^*$, and let $\nu^*\coloneqq \bm\nu\circ (\bm\pi^*)^{-1}$ be the pushforward\footnote{Recall that the asterisks in our notation connote `duals' and are \emph{not} meant to indicate `pullback' measures.} of $\bm\nu$ under $\bm\pi^*$, which is $\sigma$-finite, $F_O^*$-invariant, ergodic and equivalent to Lebesgue.  By Lemma \ref{lem: fund_partn_F_O^*_images}, it is clear that $\nu^*(\Omega^*\setminus \cup_{n\ge 0} (F_O^*)^{-n}(\Omega_L^*))=0$, so by Maharam's recurrence theorem (Theorem 11.2.1 of \cite{DK2021}), $F_O^*$ is conservative with respect to $\nu^*$.  By equivalence of $\nu^*$ and $\lambda$, $(\Omega^*,\mathcal{B},\lambda,F_O^*)$ is conservative, ergodic, and non-singular, so by Theorem 2.4.34 of \cite{KMS2016}, $\nu^*$ is the unique---up to a positive scalar---$\sigma$-finite a.c.i.m.~for $F_O^*$.  The density $h^*$ is obtained from $\bm \nu$ as the marginal density $\iint_{\Omega}K(\bm z)dxdy$ (after normalizing by a factor of 2).  It is clear that (up to our normalization) $(\Omega^*,\mathcal{B},\nu^*,F_O^*)$ is a factor of $(\bm \Omega,\mathcal{B},\bm \nu, \bm F_O^*)$; the fact that $\bigvee_{n=0}^\infty  (\bm F_O^*)^n(\bm\pi^*)^{-1}(\mathcal{C^*})=\mathcal{D}$ (where $\mathcal{C^*}$ and $\mathcal{D}$ denote the Borel $\sigma$-algebras on $\Omega^*$ and $\bm\Omega$, respectively) may be proven with an argument nearly identical to that in the proof of Theorem \ref{thm: NE_of_FO}.  Thus (up to our normalization) $(\bm \Omega,\mathcal{B},\bm \nu, \bm F_O^*)$ is the natural extension of $(\Omega^*,\mathcal{B},\nu^*,F_O^*)$.
\end{proof}

\begin{remark}\label{rmk: conservative}
Since $\bm F_O$ is invertible and ergodic (as the natural extension of the ergodic $F_O$) and $\bm \nu$ is non-atomic, $\bm F_O$ is necessarily conservative.  It follows that for any measurable $\bm R\subset\bm \Omega$ with $\bm \nu(\bm R)>0$, the forward orbit of $\bm \nu$-a.e.~$\bm z\in\bm \Omega$ under $\bm F_O$ enters $\bm R$ infinitely often (see Proposition 2.2.3 of \cite{DK2021}).  Similarly, $\bm F_O^*$ is conservative, and the the forward orbit of $\bm \nu$-a.e.~$\bm z\in\bm \Omega$ under $\bm F_O^*$ enters $\bm R$ infinitely often.
\end{remark}

\subsection{(Inhomogeneous) Perron formulas}\label{subsec: (Inhomogeneous) Perron formulas}

One of our main interests in the natural extension map $\bm F_O$ is its relation to quantities of number-theoretic importance.  In particular (for sufficiently large $n$), each of the quantities $s_n||s_nx||$, $s_n^*||s_n^*x^*||$, $|S_n|\cdot ||S_nx-y||$, $S_n^*||S_n^*x^*-y^*||$ and more can be expressed in terms of observables on $\bm \Omega$ evaluated along certain $\bm F_O$- (or $\bm F_O^*$-) orbits, analogous to the classical Perron formula expressing {\sc rcf}-approximation coefficients $q_n||q_nx||$ in terms of orbits under the natural extension $\G$ of the Gauss map; see \eqref{eqn: perron} and \eqref{eqn: approx. coeffs in terms of Gauss NE orbit}.  Indeed, for $\bm z=(x,y,x^*,y^*)\in\bm \Omega$, define

\begin{equation}\label{eqn: observables}
\begin{aligned}[c]
f_{\mathrm{hom}}(\bm z)=f_{\mathrm{hom}}^*(\bm z)\coloneqq &\frac{x^*}{1+xx^*},\\
f_{\mathrm{inhom},s}(\bm z)\coloneqq &\frac{yx^*}{1+xx^*},\\
f_{\mathrm{inhom},r}(\bm z)\coloneqq &\frac{y}{1+xx^*},
\end{aligned}
\qquad
\begin{aligned}[c]
f_{\mathrm{inhom},S}(\bm z)=f_{\mathrm{inhom},S}^*(\bm z)\coloneqq &\frac{y|y^*|}{1+xx^*},\\
f_{\mathrm{inhom},s}^*(\bm z)\coloneqq &\frac{|y^*|}{1+xx^*},\\
\text{and} \qquad f_{\mathrm{inhom},r}^*(\bm z)\coloneqq &\frac{x|y^*|}{1+xx^*}.
\end{aligned}
\end{equation}

\begin{thm}\label{thm: approx. of (dual) Farey--Ostrowski expns in terms of orbit}
Let $(x,y)\in\Omega$ and $(x^*,y^*)\in\Omega^*$ with $x$ and $x^*$ irrational, and set $\bm z=(x,y,0,0)\in \bm\Omega$ and $\bm z^*=(0,0,x^*,y^*)\in \bm\Omega$.  Then for any $n>0$,

\begin{equation*}
\begin{aligned}[c]
f_{\mathrm{hom}}(\bm F_O^n(\bm z))=&s_n|s_nx-u_n|,\\
f_{\mathrm{inhom},S}(\bm F_O^n(\bm z))=&|S_n|\cdot |S_nx-y-U_n|,\\
f_{\mathrm{inhom},s}(\bm F_O^n(\bm z))=&s_n|S_nx-y-U_n|,\\
f_{\mathrm{inhom},r}(\bm F_O^n(\bm z))=&r_n|S_nx-y-U_n|,\\
\end{aligned}
\qquad
\begin{aligned}[c]
f_{\mathrm{hom}}^*((\bm F_O^*)^n(\bm z^*))=&s_n^*|s_n^*x^*-u_n^*|,\\
f_{\mathrm{inhom},S}^*((\bm F_O^*)^n(\bm z^*))=&S_n^*|S_n^*x^*-y^*-U_n^*|,\\
f_{\mathrm{inhom},s}^*((\bm F_O^*)^n(\bm z^*))=&s_n^*|S_n^*x^*-y^*-U_n^*|,\\
\text{and} \qquad f_{\mathrm{inhom},r}^*((\bm F_O^*)^n(\bm z^*))=&r_n^*|S_n^*x^*-y^*-U_n^*|.
\end{aligned}
\end{equation*} 
\end{thm}
\begin{proof}
Set $(x_n,y_n,x_n^*,y_n^*)\coloneqq \bm F_O^n(\bm z)$, and first observe that by \eqref{eqn: iterates of bm F_O} and Lemma \ref{lem: product of M_eps,delta's and M_eps,delta^*'s}, 
\[x=\frac{u_nx_n+t_n}{s_nx_n+r_n}, \quad x_n^*=\frac{s_n}{r_n} \quad \text{and} \quad |y_n^*|=\frac{|S_n|}{r_n}.\]
The first of these equalities, together with the fact that $|u_nr_n-s_nt_n|=|\det (M_{\varepsilon_1,\delta_1}\cdots M_{\varepsilon_n,\delta_n})|=1$, gives
\[|s_nx-u_n|=\frac{1}{s_nx_n+r_n} 
\qquad \text{and} \qquad 
|r_nx-t_n|=\frac{x_n}{s_nx_n+r_n},\]
and this first expression together with $x_n^*=s_n/r_n$ leads to 
\[s_n|s_nx-u_n|=\frac{s_n}{s_nx_n+r_n}=\frac{x_n^*}{x_n^*x_n+1}=f_{\mathrm{hom}}(\bm F_O^n(\bm z)).\]
Next, using $|\theta_j|=(-1)^j(q_jx-p_j)$ and \eqref{eqn: Sn and Un}, equation \eqref{eqn: F_O-expn_derivation} may be rewritten $y=S_nx-U_n+|\theta_{j_n}|y_n/x_n$.  Since $r_n=q_{j_n}$ and $t_n=p_{j_n}$ by \eqref{eqn: un, tn, sn, rn}, we have
\[|S_nx-y-U_n|=\frac{|\theta_{j_n}|y_n}{x_n}=\frac{|r_nx-t_n|y_n}{x_n}=\frac{y_n}{s_nx_n+r_n}.\]
It follows from $x_n^*=s_n/r_n$ and $|y_n^*|=|S_n|/r_n$ that 
\[|S_n|\cdot|S_nx-y-U_n|=\frac{|S_n|y_n}{s_nx_n+r_n}=\frac{|y_n^*|y_n}{x_n^*x_n+1}=f_{\mathrm{inhom},S}(\bm F_O^n(\bm z)),\]
\[s_n|S_nx-y-U_n|=\frac{s_ny_n}{s_nx_n+r_n}=\frac{x_n^*y_n}{x_n^*x_n+1}=f_{\mathrm{inhom},s}(\bm F_O^n(\bm z)),\]
and
\[r_n|S_nx-y-U_n|=\frac{r_ny_n}{s_nx_n+r_n}=\frac{y_n}{x_n^*x_n+1}=f_{\mathrm{inhom},r}(\bm F_O^n(\bm z)).\]

Recycling notation, let now $(x_n,y_n,x_n^*,y_n^*)\coloneqq (\bm F_O^*)^n(\bm z^*)$.  By \eqref{eqn: iterates of bm F_O^*} and Lemma \ref{lem: product of M_eps,delta's and M_eps,delta^*'s},
\[x^*=\frac{t_n^*x_n^*+u_n^*}{r_n^*x_n^*+s_n^*}, \quad x_n=\frac{r_n^*}{s_n^*} \quad \text{and} \quad y_n=\frac{S_n^*}{s_n^*}.\]
The first equality and $|u_n^*r_n^*-s_n^*t_n^*|=|\det (M_{\varepsilon_1^*,\delta_1^*}^*\cdots M_{\varepsilon_n^*,\delta_n^*}^*)|=1$ give
\[|s_n^*x^*-u_n^*|=\frac{x_n^*}{r_n^*x_n^*+s_n^*}
\qquad \text{and} \qquad
|r_n^*x^*-t_n^*|=\frac{1}{r_n^*x_n^*+s_n^*},
\]
and the first expression with $x_n=r_n^*/s_n^*$ gives
\[s_n^*|s_n^*x-u_n^*|=\frac{s_n^*x_n^*}{r_n^*x_n^*+s_n^*}=\frac{x_n^*}{x_nx_n^*+1}=f_{\mathrm{hom}}^*((\bm F_O^*)^n(\bm z^*)).\]
Using \eqref{eqn: Sn^* and Un^*}, equation \eqref{eqn: finite F_O^*-expn with remainder} may be rewritten $y^*=S_n^*x-U_n^*-\theta_{j_n^*}^*y_n^*$.  Since $r_n^*=q_{j_n^*}^*$ and $t_n^*=p_{j_n^*}^*$ by \eqref{eqn: tn^*, un^*, rn^*, sn^*}, 
\[|S_n^*x^*-y^*-U_n^*|=|\theta_{j_n^*}^*|\cdot|y_n^*|=|r_n^*x^*-t_n^*|\cdot |y_n^*|=\frac{|y_n^*|}{r_n^*x_n^*+s_n^*}.\]
From $x_n=r_n^*/s_n^*$ and $y_n=S_n^*/s_n^*$, we have
\[S_n^*|S_n^*x^*-y^*-U_n^*|=\frac{S_n^*|y_n^*|}{r_n^*x_n^*+s_n^*}=\frac{y_n|y_n^*|}{x_nx_n^*+1}=f_{\mathrm{inhom},S}^*((\bm F_O^*)^n(\bm z^*)),\]
\[s_n^*|S_n^*x^*-y^*-U_n^*|=\frac{s_n^*|y_n^*|}{r_n^*x_n^*+s_n^*}=\frac{|y_n^*|}{x_nx_n^*+1}=f_{\mathrm{inhom},s}^*((\bm F_O^*)^n(\bm z^*)),\]
and
\[r_n^*|S_n^*x^*-y^*-U_n^*|=\frac{r_n^*|y_n^*|}{r_n^*x_n^*+s_n^*}=\frac{x_n|y_n^*|}{x_nx_n^*+1}=f_{\mathrm{inhom},r}^*((\bm F_O^*)^n(\bm z^*)). \qedhere\]
\end{proof}

\begin{remark}\label{rmk: distance to nearest integer for large n}
From the above proof, $|s_nx-u_n|<1/r_n$ and $|S_nx-y-U_n|<1/r_n$, so for sufficiently large $n$ (i.e., such that $r_n=q_{j_n}\ge 2$), $|s_nx-u_n|=||s_nx||$ and $|S_nx-y-U_n|=||S_nx-y||$.  Similarly, for sufficiently large $n$, $|s_n^*x^*-u_n^*|=||s_n^*x^*||$ and $|S_n^*x^*-y^*-U_n^*|=||S_n^*x^*-y^*||$.  
\end{remark}

\begin{remark}\label{rmk: orbits and convergents}
The location in $\bm \Omega$ of the $n^\text{th}$ point in $\bm F_O$-orbit (or $\bm F_O^*$-orbit) of $\bm z=(x,y,0,0)$ (resp.,~$\bm z^*=(0,0,x^*,y^*)$) yields information about the `type' of the corresponding (dual) Farey convergent $u_n/s_n$ (resp., $u_n^*/s_n^*$) or (dual) Farey--Ostrowski approximation integers $U_n$ and $S_n$ (resp., $U_n^*$ and $S_n^*$).  For instance, 
\begin{align*}
\bm F_O^n(\bm z)\in\bm \Delta=\{(z,z^*)\in\bm\Omega \mid \varepsilon^*(z^*)=1\} \quad &\iff \quad \varepsilon_n=1 && \text{(by \eqref{eqn: itineraries after bm F_O^n})}\\
 &\iff \quad \lambda_n=0 && \text{(by \eqref{eqn: j_n, lambda_n}, \eqref{eqn: j_n})}\\
 &\implies \begin{pmatrix}u_n\\ s_n\end{pmatrix}=\begin{pmatrix}p_{j_n-1}\\ q_{j_n-1}\end{pmatrix} \quad \text{and} \quad \begin{pmatrix} U_n\\ S_n\end{pmatrix}=\begin{pmatrix}P_{j_n} \\ Q_{j_n}\end{pmatrix} && \text{(by \eqref{eqn: un, tn, sn, rn}, \eqref{eqn: U_n, S_n in terms of P_j, Q_j})}
\end{align*}
and
\begin{align*}
(\bm F_O^*)^n(\bm z^*)\in\bm \Delta \quad &\iff \quad \varepsilon_{n+1}^*=1 && \text{(by \eqref{eqn: itineraries after bm (F_O^*)^n})}\\
 &\iff \quad \lambda_{n+1}^*=1 && \text{(by \eqref{eqn: j_n^*, lambda_n^*}, \eqref{eqn: j_n^*})}\\
 &\iff \quad \lambda_n^*=a_{j_n^*+1}^* && \text{(by \eqref{eqn: j_n^*, lambda_n^*})}\\
 &\implies \begin{pmatrix}u_n^*\\ s_n^*\end{pmatrix}=\begin{pmatrix}p_{j_n^*+1}^*\\ q_{j_n^*+1}^*\end{pmatrix} \quad \text{and} \quad \begin{pmatrix}U_n^*\\ S_n^*\end{pmatrix}=\begin{pmatrix}P_{j_n^*+1}^*\\ Q_{j_n^*+1}^*\end{pmatrix} && \text{(by \eqref{eqn: tn^*, un^*, rn^*, sn^*}, \eqref{eqn: S_n^*, U_n^* in terms of Q_j^*, P_j^*})}.
\end{align*}
Hence, loosely speaking, the region $\bm \Delta$ `corresponds to' {\sc rcf}-convergents and the (dual) Ostrowski integers from \eqref{eqn: Qn and Pn} (resp., \eqref{eqn: Qn^* and Pn^*}).
\end{remark}

As a corollary of Theorem \ref{thm: approx. of (dual) Farey--Ostrowski expns in terms of orbit} and the previous remarks, we can easily compare the quality of homogeneous and inhomogeneous approximations for $n$ sufficiently large. 

\begin{cor}
Let $(x,y)\in\Omega$ with $x$ irrational.  Then for any $n$ sufficiently large, 
\[||S_nx-y||\le ||s_nx||\]
and---for $s_n\notin\{q_j\}_{j\ge 0}$---
\[|S_n|\cdot||S_nx-y||\le s_n||s_nx|| \qquad \text{and} \qquad r_n||S_nx-y||\le s_n||s_nx||.\]
Similarly let $(x^*,y^*)\in\Omega^*$ with $x^*$ irrational.  Then for any $n$ sufficiently large such and such that $s_n^*\notin\{q_j^*\}_{j\ge 0}$, 
\[||S_n^*x^*-y^*||\le ||s_n^*x^*||, \qquad r_n^*||S_n^*x^*-y^*||\le s_n^*||s_n^*x^*|| \qquad \text{and} \qquad S_n^*||S_n^*x^*-y^*||\le s_n^*||s_n^*x^*||\]
\end{cor}
\begin{proof}
The first statement follows immediately from Theorem \ref{thm: approx. of (dual) Farey--Ostrowski expns in terms of orbit}, Remark \ref{rmk: distance to nearest integer for large n}, and the fact that $f_{\mathrm{inhom},s}(\bm z)\le f_{\mathrm{hom}}(\bm z)$.  Next, notice that on $\bm \Omega\setminus \bm \Delta$ (i.e., the set of points whose $x^*$-coordinate is greater than $1$),
\[f_{\mathrm{inhom},S}(\bm z)=\frac{y|y^*|}{1+xx^*}\le \frac{x^*}{1+xx^*}=f_{\mathrm{hom}}(\bm z)
\qquad \text{and} \qquad
f_{\mathrm{inhom},r}(\bm z)=\frac{y}{1+xx^*}\le\frac{x^*}{1+xx^*}=f_{\mathrm{hom}}(\bm z).\]
Remark \ref{rmk: orbits and convergents} implies that if $s_n\notin\{q_j\}_{j\ge 0}$, then $\bm F_O^n(x,y,0,0)\in\bm \Omega\setminus\bm \Delta$, so the next two statements follow from Theorem \ref{thm: approx. of (dual) Farey--Ostrowski expns in terms of orbit}, Remark \ref{rmk: distance to nearest integer for large n} and the inequalities above.  Proofs of the final three statements are similar.
\end{proof}

We can also use our inhomogeneous Perron forumlas to show that (dual) Ostrowski expansions do not satisfy a `Legendre-type' theorem and that the (dual) Farey--Ostrowski integers $S_n$ and $S_n^*$ provide counterexamples; see Remark \ref{rmk: Farey--Ost. Diophantine motivation}.  For this, we first need a lemma.  

\begin{lem}\label{lem: entering bm R i.o.}
Let $\bm R\subset\bm\Omega$ have non-empty interior.  Then for a.e.~$(x,y)\in\Omega$ and a.e.~$(x^*,y^*)\in\Omega^*$, $\bm F_O^n(x,y,0,0)\in \bm R$ and $(\bm F_O^*)^m(0,0,x^*,y^*)\in \bm R$ for infinitely many $n\in\mathbb{N}$ and infinitely many $m\in\mathbb{N}$.   
\end{lem}
\begin{proof}
Let $E$ denote the set of points $(x,y)\in\Omega$ for which $\bm F_O^n(x,y,0,0)\in \bm R$ at most finitely often, and suppose for the sake of contradiction that $E$ has positive Lebesgue measure in $\Omega$. Then $\bm E\coloneqq \bm \pi^{-1}(E)\subset\bm R$ has positive Lebesgue measure in $\bm \Omega$, where $\bm \pi(z,z^*)=z$.  Let $\bm B\subset \bm R$ be an open ball of Euclidean radius $r>0$ centered at some $\bm z_0\in\bm R$, and let $\bm B'\subset\bm R$ be the open ball of radius $r/2$ centered at $\bm z_0$.  From Remark \ref{rmk: conservative}, the forward $\bm F_O$-orbit of a.e.~$\bm z=(x,y,x^*,y^*)\in\bm E$ enters $\bm B'$ infinitely often.  By Lemma \ref{lem: uniform convergence bm F_O and bm F_O^*}, for any such $\bm z$, the forward $\bm F_O$-orbit of $(x,y,0,0)\in\bm E$ enters $\bm B\subset\bm R$ infinitely often, contradicting the definition of $E$.  The proof for $\bm F_O^*$ is similar. 
\end{proof}

\begin{prop}\label{prop: negative Legendre thm. for Ostrowski}
Let $0<\varepsilon<1$ be arbitrarily small and $M>1$ arbitrarily large.  Then for a.e.~$(x,y)\in\Omega$, there exist infinitely many $n\in\mathbb{N}_+$ such that $|S_n|\cdot||S_nx-y||<\varepsilon$ but $S_n\notin\{Q_j\}_{j\ge 1}$ and infinitely $m\in\mathbb{N}_+$ such that $|S_m|\cdot||S_mx-y||>M$.  Similarly, for a.e.~$(x^*,y^*)\in\Omega^*$, there exist infinitely many $n\in\mathbb{N}_+$ such that $S_n^* ||S_n^*x^*-y^*||<\varepsilon$ but $S_n^*\notin\{Q_j^*\}_{j\ge 1}$ and infinitely $m\in\mathbb{N}_+$ such that $S_m^* ||S_m^*x^*-y^*||>M$.
\end{prop}
\begin{proof}
Recall $\Omega_U$ and $\Omega_{0,1}^*$ from \eqref{eqn: Omega_L, etc.} and \eqref{eqn: Omega^*_eps,delta}, respectively, and let 
\[\bm R\coloneqq \{(x,y,x^*,y^*)\in \Omega_U\times \Omega_{0,1}^* \mid |y^*|<\varepsilon\}.\] 
Note that for any $\bm z\in\bm R$, $f_{\mathrm{inhom},S}(\bm z)\le |y^*|<\varepsilon$.  With an analysis similar to that in Remark \ref{rmk: orbits and convergents}, one can show that $\bm F_O^n(\bm z)\in\bm R$ implies $S_n=Q_{j_n}+(-1)^{j_n}q_{j_n}$ and $b_{j_n+1}>1$ for $\bm z=(x,y,0,0)$; moreover, by Lemma \ref{lem: entering bm R i.o.}, the $\bm F_O$-orbit of $\bm z$ enters $\bm R$ infinitely often for a.e.~$(x,y)\in\Omega$.  Fix some such $(x,y)$.  We claim that for all sufficiently large $n$, $S_n\notin \{Q_j\}_{j\ge 1}$.  Since $S_n\notin\{Q_{j_n},Q_{j_n+1}\}$ and $\{Q_j\}\subset \{S_m\}$, it suffices to show that for sufficiently large $n$, $S_n=S_m$ implies $m=n$.  From Remark \ref{rmk: distance to nearest integer for large n}, there is some $n_0$ such that for all $n\ge n_0$, $||S_nx-y||=|S_nx-y-U_n|$.  This implies that if $S_n=S_m$ with $m,n\ge n_0$, then also $U_n=U_m$.  From this it follows that
\begin{equation}\label{eqn: S_nx-U_n=S_mx-U_m}
\sum_{k=0}^{n-1}\delta_{k+1}|\theta_{j_k}|=S_nx-U_n=S_mx-U_m=\sum_{k=0}^{m-1}\delta_{k+1}|\theta_{j_k}|.
\end{equation}
By \eqref{eqn: itineraries after bm F_O^n} and the fact that $\bm R\subset \Omega_U\times \Omega_{0,1}^*$, we have $\delta_{n}=\delta_{n+1}=1$.  If $n<m$, then $\delta_{n+1}=1$ contradicts \eqref{eqn: S_nx-U_n=S_mx-U_m} while if $m<n$, $\delta_n=1$ contradicts \eqref{eqn: S_nx-U_n=S_mx-U_m}.  It follows that $m=n$ if $S_n=S_m$ with $m,n\ge n_0$.  Moreover, since $\{||S_mx-y||\}_{m<n_0}$ is finite, $||S_nx-y||\to 0$ implies that for sufficiently large $n$, $S_n\neq S_m$ for $m<n_0$ as desired.  The first statement now follows from these observations together with Theorem \ref{thm: approx. of (dual) Farey--Ostrowski expns in terms of orbit} and Remark \ref{rmk: distance to nearest integer for large n}.

Now let $\bm R\coloneqq f_{\mathrm{inhom},S}^{-1}((M,\infty))$.  It is not difficult to see that the interior of $\bm R$ is non-empty, so again for a.e.~$(x,y)\in\Omega$, $\bm F_O^m(\bm z)\in\bm R$ for infinitely many $m$, where $\bm z=(x,y,0,0)$.  Again by Theorem \ref{thm: approx. of (dual) Farey--Ostrowski expns in terms of orbit} and Remark \ref{rmk: distance to nearest integer for large n}, this implies $|S_m|\cdot||S_mx-y||>M$ for infinitely many $m$.  

The arguments for the dual case are similar.
\end{proof}

\section{Inducing contractions}\label{sec: Inducing contractions}

In this section, we consider induced transformations of the natural extension $\bm F_O$.  Building on \cite{DKS2026,S2026}, each induced system is used to produce a {\sc gcf}-expansion of $x$ (a \emph{contracted Farey expansion}) and a series converging to $y$ (a \emph{contracted Farey--Ostrowski expansion}) which may be seen as accelerations of the Farey expansion and Farey--Ostrowski expansion, respectively.  Similar constructions hold in the dual case.

As an example, we recover the classical {\sc rcf}s and Ostrowski expansions when inducing on $\bm \Delta$.  Moreover, we obtain contracted Farey--Ostrowski expansions driven by the dynamics of each of the continued fraction algorithms mentioned in \S\ref{subsec: Contracted Farey--Ostrowski expansions}; this is illustrated with Nakada's $\alpha$-{\sc cf}s.  Using the Perron-like formulas of \S\ref{subsec: (Inhomogeneous) Perron formulas}, we also explain how one may obtain contracted Farey--Ostrowski expansions of any prescribed approximation quality.

\subsection{Inducing the natural extension of the (dual) Farey--Ostrowski map}\label{subsec: Inducing the natural extension of the (dual) Farey--Ostrowski map}

Call a $\bm\nu$-measurable set $\bm R\subset\bm\Omega$ \emph{inducible} if $0<\bm\nu(\bm R)<\infty$.  For $\bm R$ inducible, the \emph{hitting times of $\bm F_O$ and of $\bm F_O^*$ to $\bm R$} are $H_{\bm R},H_{\bm R}^*:\bm \Omega\to \mathbb{N}_+\cup\{\infty\}$, respectively, defined by 
\[H_{\bm R}(\bm z)\coloneqq\inf\{n\ge 1 \mid \bm F_O^n(\bm z)\in\bm R\} \quad \text{and} \quad H_{\bm R}^*(\bm z)\coloneqq\inf\{n\ge 1 \mid (\bm F_O^*)^n(\bm z)\in\bm R\}.\]
Unless otherwise stated, we assume throughout that the null set of points from any measurable $\bm S\subset\bm \Omega$ whose $\bm F_O$-orbits (or $\bm F_O^*$-orbits) enter $\bm R$ at most finitely many times are removed from $\bm S$ and denote this new set again by $\bm S$ (see Remark \ref{rmk: conservative}).  Define $\bm F_{O,\bm R}, \bm F_{O,\bm R}^*:\bm \Omega\to\bm R$ by
\[\bm F_{O,\bm R}(\bm z)\coloneqq \bm F_O^{H_{\bm R}(\bm z)}(\bm z) \quad \text{and} \quad \bm F_{O,\bm R}^*(\bm z)\coloneqq (\bm F_O^*)^{H_{\bm R}^*(\bm z)}(\bm z).\]
The \emph{induced map of $\bm F_O$} (resp., $\bm F_O^*$) \emph{on $\bm R$} is $\bm F_{O,\bm R}$ (resp., $\bm F_{O,\bm R}^*$) restricted to $\bm R$, and the \emph{induced measure} $\bm \nu_{\bm R}$ is the probability measure defined on measurable subsets $\bm S\subset\bm R$ by $\bm\nu_{\bm R}(\bm S)\coloneqq \bm\nu(\bm S)/\bm \nu(\bm R)$.  Ergodicity of the \emph{induced systems} $(\bm R, \mathcal{B},\bm\nu_{\bm R},\bm F_{O,\bm R})$ and $(\bm R, \mathcal{B},\bm\nu_{\bm R},\bm F_{O,\bm R}^*)$ follows from that of $(\bm \Omega,\mathcal{B},\bm \nu,\bm F_O)$ and $(\bm \Omega,\mathcal{B},\bm \nu,\bm F_O^*)$, respectively.  

For $\bm z=(z,z^*)\in\bm \Omega$, set
\[M_{\bm R}(\bm z)\coloneqq M_{\varepsilon_1,\delta_1}\cdots M_{\varepsilon_{H_{\bm R}(\bm z)},\delta_{H_{\bm R}(\bm z)}
},
\qquad 
N_{\bm R}(\bm z)\coloneqq M_{\varepsilon_{H_{\bm R}(\bm z)},\delta_{H_{\bm R}(\bm z)}}^*\cdots M_{\varepsilon_1,\delta_1}^*,\]
\[M_{\bm R}^*(\bm z)\coloneqq M_{\varepsilon_1^*,\delta_1^*}^*\cdots M_{\varepsilon_{H_{\bm R}^*(\bm z)}^*,\delta_{H_{\bm R}^*(\bm z)}^*
}^*
\quad \text{and} \quad
N_{\bm R}^*(\bm z)\coloneqq M_{\varepsilon_{H_{\bm R}^*(\bm z)}^*,\delta_{H_{\bm R}^*(\bm z)}^*}\cdots M_{\varepsilon_1^*,\delta_1^*},\]
where $(\varepsilon_{k}, \delta_k)=(\varepsilon_{k}(z), \delta_k(z))$ and $(\varepsilon_{k}^*, \delta_k^*)=(\varepsilon_{k}^*(z^*), \delta_k^*(z^*))$.  With this notation, \eqref{eqn: iterates of bm F_O} and \eqref{eqn: iterates of bm F_O^*} give
\[\bm F_{O,\bm R}(\bm z)=((M_{\bm R}(\bm z))^{-1}\cdot z, N_{\bm R}(\bm z)\cdot z^*) \quad \text{and} \quad \bm F_{O,\bm R}^*(\bm z)=(N_{\bm R}^*(\bm z)\cdot z, (M_{\bm R}^*(\bm z))^{-1}\cdot z^*).\]

\begin{remark}
For $\bm z_0\in\bm R$ and $\bm z_1=\bm F_{O,\bm R}(\bm z_0)$, it is easy to see that $H_{\bm R}(\bm z_0)=H_{\bm R}^*(\bm z_1)$ and hence, by Lemma \ref{lem: F_O_NE_map_bijective}, 
\[\bm F_{O,\bm R}^*\circ \bm F_{O,\bm R}(\bm z_0)=(\bm F_O^*)^{H_{\bm R}^*(\bm z_1)}\circ \bm F_O^{H_{\bm R}(\bm z_0)}(\bm z_0)=\bm z_0\]
and, similarly, $\bm F_{O,\bm R}\circ \bm F_{O,\bm R}^*(\bm z_1)=\bm z_1$.  That is, $\bm F_{O,\bm R}^*=\bm F_{O,\bm R}^{-1}$ is the inverse of $\bm F_{O,\bm R}$ on $\bm R$.
\end{remark}

Recall $j_n$ and $j_n^*$ from \eqref{eqn: j_n, lambda_n} and \eqref{eqn: j_n^*, lambda_n^*}.  For $\bm z=(z,z^*)\in\bm \Omega$, let 
\[j_{\bm R}(\bm z)\coloneqq j_{H_{\bm R}(\bm z)}(z) \quad \text{and} \quad j_{\bm R}^*(\bm z)\coloneqq j_{H_{\bm R}^*(\bm z)}^*(z^*).\]
Moreover, for $n\in\mathbb{N}$, set 
\begin{equation}\label{eqn: znR, HnR, jnR and duals}
\begin{aligned}
\bm z_n^{\bm R}\coloneqq &\bm F_{\bm R}^n(\bm z), & \quad H_n^{\bm R}=&H_n^{\bm R}(\bm z)\coloneqq \sum_{k=0}^{n-1} H_{\bm R}(\bm z_k^R), &
 \quad j_n^{\bm R}=&j_n^{\bm R}(\bm z)\coloneqq j_{H_n^{\bm R}}(z),\\
\bm z_n^{*,\bm R}\coloneqq &(\bm F_{\bm R}^*)^n(\bm z), & \quad H_n^{*,\bm R}=&H_n^{*,\bm R}(\bm z)\coloneqq \sum_{k=0}^{n-1} H_{\bm R}^*(\bm z_k^{*,R}) & \quad \text{and} \quad j_n^{*,\bm R}=&j_n^{*,\bm R}(\bm z)\coloneqq j_{H_n^{*,\bm R}}^*(z^*).
\end{aligned}
\end{equation}
Using \eqref{eqn: j_n} and \eqref{eqn: j_n^*}, one finds that
\begin{equation}\label{eqn: j_{n+1}^R=j_n^R+j(z_n^R)}
j_{n+1}^{\bm R}=j_n^{\bm R}+j_{\bm R}(\bm z_n^{\bm R})
\quad \text{and} \quad 
j_{n+1}^{*,\bm R}=j_n^{*,\bm R}+j_{\bm R}^*(\bm z_n^{*,\bm R})+1.
\end{equation}

Motivated by Lemma \ref{lem: product of M_eps,delta's and M_eps,delta^*'s}, denote the entries of $N_{\bm R}(\bm z)$ and $N_{\bm R}^*(\bm z)$ by 
\[
N_{\bm R}(\bm z)\eqqcolon 
\begin{pmatrix} 
u_{\bm R}(\bm z) & 0 & s_{\bm R}(\bm z)\\ 
(-1)^{j_{\bm R}(\bm z)+1}U_{\bm R}(\bm z) & (-1)^{j_{\bm R}(\bm z)} & (-1)^{j_{\bm R}(\bm z)+1}S_{\bm R}(\bm z)\\ 
t_{\bm R}(\bm z) & 0 & r_{\bm R}(\bm z)
\end{pmatrix}
\quad \text{and} \quad 
N_{\bm R}^*(\bm z)\eqqcolon 
\begin{pmatrix} 
t_{\bm R}^*(\bm z) & 0 & r_{\bm R}^*(\bm z)\\ 
U_{\bm R}^*(\bm z) & 1 & S_{\bm R}^*(\bm z)\\ 
u_{\bm R}^*(\bm z) & 0 & s_{\bm R}^*(\bm z)
\end{pmatrix}.
\]
Moreover, set 
$N_0^{\bm R}(\bm z)=N_0^{*,\bm R}(\bm z)=\text{Id}_3$,
\[
N_n^{\bm R}(\bm z)\coloneqq N_{\bm R}(\bm z_{n-1}^{\bm R}) \qquad N_n^{*,\bm R}(\bm z)\coloneqq N_{\bm R}^*(\bm z_{n-1}^{*,\bm R}), \quad n\ge 1,\]
\[
N_{[n,m]}^{\bm R}(\bm z)=N_n^{\bm R}(\bm z)\cdots N_m^{\bm R}(\bm z) 
\quad \text{and} \quad 
N_{[n,m]}^{*,\bm R}(\bm z)=N_n^{*,\bm R}(\bm z)\cdots N_m^{*,\bm R}(\bm z), \quad 0\le m\le n,\]
and denote the entries of $N_{[n,0]}^{\bm R}(\bm z)$ and $N_{[n,0]}^{*,\bm R}(\bm z)$ by
\[
N_{[n,0]}^{\bm R}(\bm z)\eqqcolon\begin{pmatrix}
u_n^{\bm R}(\bm z) & 0 & s_n^{\bm R}(\bm z)\\
(-1)^{j_n^{\bm R}(\bm z)+1}U_n^{\bm R}(\bm z) & (-1)^{j_n^{\bm R}(\bm z)} & (-1)^{j_n^{\bm R}(\bm z)+1}S_n^{\bm R}(\bm z)\\
t_n^{\bm R}(\bm z) & 0 & r_n^{\bm R}(\bm z)
\end{pmatrix}
\]
and
\[
N_{[n,0]}^{*,\bm R}(\bm z)\eqqcolon\begin{pmatrix}
t_n^{*,\bm R}(\bm z) & 0 & r_n^{*,\bm R}(\bm z)\\
U_n^{*,\bm R}(\bm z) & 1 & S_n^{*,\bm R}(\bm z)\\
u_n^{*,\bm R}(\bm z) & 0 & s_n^{*,\bm R}(\bm z)
\end{pmatrix}.\]
When $\bm z$ is understood, it is suppressed from the notation in the previous two lines.  

\begin{eg}\label{eg: R=Delta}
Setting $\bm R=\bm \Delta\subset\bm\Omega$, we have $\bm R=\{(z,z^*)\in\bm \Omega \mid \varepsilon^*(z^*)=1\}$.  If $\bm z=(z,z^*)\in \bm R$, then by \eqref{eqn: itineraries after bm F_O^n} and \eqref{eqn: varepsilon_n, delta_n sequence},
\[H_{\bm R}(\bm z)=\inf\{n\ge 1 \mid \varepsilon_n(z)=1\}=a(z).\] 
Since $j_{a(z)}=1$ and $\lambda_{a(z)}=0$ (see \eqref{eqn: j_n, lambda_n}), Lemma \ref{lem: product of M_eps,delta's and M_eps,delta^*'s} gives 
\[
M_{\bm R}(\bm z)
=
\begin{pmatrix}
0 & 0 & 1\\
0 & 1 & b(z)\\
1 & 0 & a(z)\\
\end{pmatrix},
\quad \text{and} \quad 
N_{\bm R}(\bm z)
=\begin{pmatrix}
0 & 0 & 1\\
U_{a(z)} & -1 & S_{a(z)}\\
1 & 0 & a(z)\\
\end{pmatrix}.
\]
By \eqref{eqn: U_n, S_n in terms of P_j, Q_j} and \eqref{eqn: Qn and Pn}, $U_{a(z)}=0$ and $S_{a(z)}=b(z)$, so $M_{\bm R}(\bm z)=B_{a(z),b(z)}$ and $N_{\bm R}(\bm z)=B_{a(z),b(z)}^*$.  Similarly, one can show that $M_{\bm R}^*(\bm z)=B_{a^*(z^*),b^*(z^*)}^*$ and $N_{\bm R}^*(\bm z)=B_{a^*(z^*),b^*(z^*)}$.  Since, moreover, $\bm \nu_{\bm R}=\bm \mu$, this proves the following analogue of Theorem \eqref{thm: Brown--Yin}, which---as noted in Remark \ref{rmk: Farey and Ostrowski results derived from F_O NE}---implies that any result derived from the (dual) Ostrowski map or its natural extension can be obtained from $\bm F_O$:
\begin{thm}\label{thm: Brown-Yin analogue}
Setting $\bm R=\bm \Delta\subset\bm\Omega$, $(\bm R,\mathcal{B},\bm\nu_{\bm R},\bm F_{O,\bm R})\cong (\bm \Delta,\mathcal{B},\bm \mu,\bm T)$ and $(\bm R,\mathcal{B},\bm\nu_{\bm R},\bm F_{O,\bm R}^*)\cong (\bm \Delta,\mathcal{B},\bm \mu,\bm T^*)$.
\end{thm}
\end{eg}

\subsection{Contracted (dual) Farey expansions}\label{subsec: Contracted (dual) Farey expansions}

Building on \cite{DKS2026}, we use the induced systems $(\bm R,\mathcal{B},\bm \nu_{\bm R},\bm F_{O,\bm R})$ (and $(\bm R,\mathcal{B},\bm \nu_{\bm R},\bm F_{O,\bm R}^*)$) to accelerate the (dual) Farey expansions from \eqref{eqn: Farey expansion} (and \eqref{eqn: dual Farey expn}).  We assume that $\bm R$ is inducible and has non-empty interior.  Fix $z=(x,y)\in\Omega$ and $z^*=(x^*,y^*)\in\Omega^*$ with $x$ and $x^*$ irrational.  Set $\bm z=(x,y,0,0)$ and $\bm z^*=(0,0,x^*,y^*)$, and consider 
\[
\bm z_n^{\bm R}\coloneqq \bm F_{O,\bm R}^n(\bm z) \quad \text{and} \quad 
\bm z_n^{*,\bm R}\coloneqq (\bm F_{O,\bm R}^*)^n(\bm z^*);\]
Lemma \ref{lem: entering bm R i.o.} implies that for a.e.~$(x,y)\in\Omega$, $\bm z_n^{\bm R}$ is defined for all $n\in\mathbb{N}$, and similarly for a.e.~$(x^*,y^*)\in\Omega^*$. 

With notation as above, we define two new {\sc gcf}s whose digits are given in terms of the $\bm F_{O,\bm R}$-orbit $\bm z_n^{\bm R}$ and $\bm F_{O,\bm R}^*$-orbit $\bm z_n^{*,\bm R}$.  

\begin{defn}\label{defn: contracted Farey expansion}
The \emph{contracted Farey expansion} of $x$ with respect to $\bm R$ and $y$ is the {\sc gcf}
\[[d_0^{\bm R}/e_0^{\bm R};e_1^{\bm R}/d_1^{\bm R},e_2^{\bm R}/d_2^{\bm R},\dots]=[d_0^{\bm R}(z)/e_0^{\bm R}(z);e_1^{\bm R}(z)/d_1^{\bm R}(z),e_2^{\bm R}(z)/d_2^{\bm R}(z),\dots],\]
where 
\[\begin{pmatrix}{}
e_0^{\bm R}\\
d_0^{\bm R}
\end{pmatrix}
=
\begin{pmatrix}
s_{\bm R}(\bm z)\\
u_{\bm R}(\bm z)
\end{pmatrix} 
\qquad
\text{and}
\qquad
\begin{pmatrix}
e_{n+1}^{\bm R}\\
d_{n+1}^{\bm R}
\end{pmatrix}
=
\begin{pmatrix}
-\det(M_R(\bm z_{n}^{\bm R})) s_{\bm R}(\bm z_{n-1}^{\bm R})s_{\bm R}(\bm z_{n+1}^{\bm R})\\
s_{\bm R}(\bm z_{n}^{\bm R})u_{\bm R}(\bm z_{n+1}^{\bm R})+r_{\bm R}(\bm z_{n}^{\bm R})s_{\bm R}(\bm z_{n+1}^{\bm R})
\end{pmatrix}, \qquad n\ge 0,\]
with $s_{\bm R}(z_{-1}^{\bm R})\coloneqq 1$.  
The \emph{contracted dual Farey expansion} of $x^*$ with respect to $\bm R$ and $y^*$ is the {\sc gcf} 
\[[0/1;e_1^{*,\bm R}/d_1^{*,\bm R},e_2^{*,\bm R}/d_2^{*,\bm R},\dots]=[0/1;e_1^{*,\bm R}(z^*)/d_1^{*,\bm R}(z^*),e_2^{*,\bm R}(z^*)/d_2^{*,\bm R}(z^*),\dots],\]
where 
\[\begin{pmatrix}{}
e_1^{*,\bm R}\\
d_1^{*,\bm R}
\end{pmatrix}
=
\begin{pmatrix}
u_{\bm R}^*(\bm z^*)\\
s_{\bm R}^*(\bm z^*)
\end{pmatrix}
\qquad \text{and} \qquad
\begin{pmatrix}
e_{n+1}^{*,\bm R}\\
d_{n+1}^{*,\bm R}
\end{pmatrix}
=
\begin{pmatrix}
-\det(N_R^*(\bm z_{n-1}^{*,\bm R}))u_{\bm R}^*(\bm z_{n-2}^{*,\bm R})u_{\bm R}^*(\bm z_{n}^{*,\bm R})\\
t_{\bm R}^*(\bm z_{n-1}^{*,\bm R})u_{\bm R}^*(\bm z_{n}^{*,\bm R})+u_{\bm R}^*(\bm z_{n-1}^{*,\bm R})s_{\bm R}^*(\bm z_{n}^{*,\bm R})
\end{pmatrix}, \qquad n\ge 1,\]
with $u_{\bm R}^*(z_{-1}^{*,\bm R})\coloneqq 1$.
\end{defn}

The following result states that the {\sc gcf}s defined above are `accelerations' of the Farey expansion of $x$ and dual Farey expansion of $x^*$, respectively.  Note that this result also justifies the terminology `expansion' in the previous definition, i.e., the {\sc gcf}s defined above actually converge to $x$ and $x^*$.

\begin{prop}\label{prop: contracted (dual) Farey expansion digits in terms of induced system}
The $n^\text{th}$ convergent of the contracted Farey expansion of $x$ with respect to $\bm R$ and $y$ is $u_{n+1}^{\bm R}/s_{n+1}^{\bm R}$.  The $n^\text{th}$ convergent of the contracted dual Farey expansion of $x^*$ with respect to $\bm R$ and $y^*$ is $u_{n}^{*,\bm R}/s_{n}^{*,\bm R}$.
\end{prop}

This proposition may be viewed as a dynamical version of an old, more general acceleration technique of Seidel called \emph{contraction} (\cite{S1855}).  As contraction seems to be little used in the literature, we prove the statement for contracted dual Farey expansions; the proof for contracted Farey expansions is similar (see also \cite{DKS2026}).

\begin{proof}[Proof of Proposition \ref{prop: contracted (dual) Farey expansion digits in terms of induced system}: dual case]
Set 
\[\begin{pmatrix}
C_{-1} & C_0\\
D_{-1} & D_0
\end{pmatrix}\coloneqq \begin{pmatrix}
1 & 0\\
0 & 1
\end{pmatrix}
\quad \text{and} \quad 
\begin{pmatrix}
C_{n+1}\\
D_{n+1}
\end{pmatrix}\coloneqq 
\begin{pmatrix}
C_{n-1} & C_{n}\\
D_{n-1} & D_{n}
\end{pmatrix}
\begin{pmatrix}
e_{n+1}^{*,\bm R}\\
d_{n+1}^{*,\bm R}
\end{pmatrix}
=\begin{pmatrix}
d_{n+1}^{*,\bm R}C_{n}+e_{n+1}^{*,\bm R}C_{n-1}\\
d_{n+1}^{*,\bm R}D_{n}+e_{n+1}^{*,\bm R}D_{n-1}
\end{pmatrix}, 
\quad n\ge 0,
\]
so that the $n^\text{th}$ convergent of the contracted dual Farey expansion is $C_n/D_n$; see \S\ref{subsubsec: Generalised continued fractions}.  We claim that $C_k=c_ku_{k}^{*,\bm R}$ and $D_k=c_ks_{k}^{*,\bm R}$, $k\ge 0$, where $u_{0}^{*,\bm R}\coloneqq 0$, $s_0^{*,\bm R}\coloneqq 1$,
\[c_{0}=c_1\coloneqq 1 \quad \text{and} \quad c_k=\prod_{j=0}^{k-2}u_{\bm R}^*(\bm z_j^{*,\bm R}), \quad k\ge 2.\]
Since, by Lemma \ref{lem: product of M_eps,delta's and M_eps,delta^*'s}, $c_n>0$ for all $n$, this will imply the $n^\text{th}$ convergent is $C_n/D_n=u_{n}^{*,\bm R}/s_{n}^{*,\bm R}$, as desired.  

The claim holds for $k=0$ and $k=1$ by definition.  Now suppose that for some $n\ge 1$, the claim holds for all $0\le k\le n$.  We prove the claim for $C_{n+1}$.  By definition and our inductive hypothesis, we have
\begin{multline*}
C_{n+1}=d_{n+1}^{*,\bm R}C_{n}+e_{n+1}^{*,\bm R}C_{n-1}\\
=\left(t_{\bm R}^*(\bm z_{n-1}^{*,\bm R})u_{\bm R}^*(\bm z_{n}^{*,\bm R})+u_{\bm R}^*(\bm z_{n-1}^{*,\bm R})s_{\bm R}^*(\bm z_{n}^{*,\bm R})\right)c_nu_{n}^{*,\bm R}-\left(\det(N_R^*(\bm z_{n-1}^{*,\bm R}))u_{\bm R}^*(\bm z_{n-2}^{*,\bm R})u_{\bm R}^*(\bm z_{n}^{*,\bm R})\right)c_{n-1}u_{n-1}^{*,\bm R}\\
=c_n\left[\left(t_{\bm R}^*(\bm z_{n-1}^{*,\bm R})u_{\bm R}^*(\bm z_{n}^{*,\bm R})+u_{\bm R}^*(\bm z_{n-1}^{*,\bm R})s_{\bm R}^*(\bm z_{n}^{*,\bm R})\right)u_{n}^{*,\bm R}-\left(\det(N_R^*(\bm z_{n-1}^{*,\bm R}))u_{\bm R}^*(\bm z_{n}^{*,\bm R})\right)u_{n-1}^{*,\bm R}\right]
\end{multline*}
where the final equality follows from $c_n=u_{\bm R}^*(z_{n-2}^{*,\bm R})c_{n-1}$.  We must show this final expression equals $c_{n+1}u_{n+1}^{*,\bm R}$.  Using $c_{n+1}=u_{\bm R}^*(z_{n-1}^{*,\bm R})c_{n}$ and Lemma \ref{lem: product of M_eps,delta's and M_eps,delta^*'s}, we can write 
\[c_{n+1}u_{n+1}^{*,\bm R}=u_{\bm R}^*(z_{n-1}^{*,\bm R})c_{n}\left(u_{\bm R}^*(\bm z_{n}^{*,\bm R})t_{n}^{*,\bm R} + s_{\bm R}^*(\bm z_{n}^{*,\bm R})u_{n}^{*,\bm R}\right).\]
Dividing both sides by $c_n$, the desired equality is thus 
\begin{multline*}
\left(t_{\bm R}^*(\bm z_{n-1}^{*,\bm R})u_{\bm R}^*(\bm z_{n}^{*,\bm R})+u_{\bm R}^*(\bm z_{n-1}^{*,\bm R})s_{\bm R}^*(\bm z_{n}^{*,\bm R})\right)u_{n}^{*,\bm R}-\left(\det(N_R^*(\bm z_{n-1}^{*,\bm R}))u_{\bm R}^*(\bm z_{n}^{*,\bm R})\right)u_{n-1}^{*,\bm R}\\
=u_{\bm R}^*(z_{n-1}^{*,\bm R})\left(u_{\bm R}^*(\bm z_{n}^{*,\bm R})t_{n}^{*,\bm R} + s_{\bm R}^*(\bm z_{n}^{*,\bm R})u_{n}^{*,\bm R}\right).
\end{multline*}
Subtracting $u_{\bm R}^*(\bm z_{n-1}^{*,\bm R})s_{\bm R}^*(\bm z_{n}^{*,\bm R})u_{n}^{*,\bm R}$ from both sides, dividing through by $u_{\bm R}^*(z_{n}^{*,\bm R})$, and rearranging terms, this is equivalent to 
\[\det(N_R^*(\bm z_{n-1}^{*,\bm R}))u_{n-1}^{*,\bm R}=t_{\bm R}^*(\bm z_{n-1}^{*,\bm R})u_{n}^{*,\bm R}-u_{\bm R}^*(\bm z_{n-1}^{*,\bm R})t_{n}^{*,\bm R}.\]
This latter equality follows from the matrix product $N_{[n-1,0]}^{*,\bm R}=(N_{n}^{*,\bm R})^{-1}N_{[n,0]}^{*,\bm R}$.  This shows $C_k=c_ku_{k}^{*,\bm R}$ for all $k\ge 0$, as desired.  The proof that $D_k=c_ks_{k}^{*,\bm R}$ is similar. 
\end{proof}

\subsection{Contracted (dual) Farey--Ostrowski expansions}\label{subsec: Contracted (dual) Farey--Ostrowski expansions}

Just as the contracted (dual) Farey expansion accelerates the (dual) Farey expansion of $x$ (resp., $x^*$) along the subsequence of convergents $u_n^{\bm R}/s_n^{\bm R}$ (resp., $u_n^{*,\bm R}/s_n^{*,\bm R}$), one can accelerate the Farey--Ostrowski expansion from \eqref{eqn: Farey--Ostrowski expn} and dual Farey--Ostrowski expansion from \eqref{eqn: dual Farey--Ostrowski expn} along the subsequences of partial sums
\begin{equation}\label{eqn: FO-expn along subseq. of partial sums}
y=\lim_{n\to\infty}\sum_{k=0}^{H_n^{\bm R}(\bm z)-1}\delta_{k+1}|\theta_{j_k}|=\lim_{n\to\infty} (S_n^{\bm R}(\bm z)x-U_n^{\bm R}(\bm z))
\end{equation}
and
\begin{equation}\label{eqn: dual FO-expn along subseq. of partial sums}
y^*=\lim_{n\to\infty}\sum_{k=1}^{H_n^{*,\bm R}(\bm z)}\delta_{k}^*\theta_{j_k^*}^*=\lim_{n\to\infty} (S_n^{*,\bm R}(\bm z^*)x^*-U_n^{*,\bm R}(\bm z^*)).
\end{equation}
The goal of this subsection is to introduce an `Ostrowski-like' expansion of $y$ and `dual Ostrowski-like' expansion of $y^*$ whose partial sums are precisely $S_n^{\bm R}(\bm z)x-U_n^{\bm R}(\bm z)$ and $S_n^{*,\bm R}(\bm z^*)x^*-U_n^{*,\bm R}(\bm z^*)$, respectively.  As with the contracted (dual) Farey expansions of Definition \ref{defn: contracted Farey expansion}, we will see in Definition \ref{defn: contracted (dual) Farey--Ostrowski expansion} below that the `digits' in our new, accelerated expansions are determined directly from the induced systems $(\bm R,\mathcal{B},\bm \nu_{\bm R}, \bm F_{O,\bm R})$ and $(\bm R,\mathcal{B},\bm \nu_{\bm R}, \bm F_{O,\bm R}^*)$.  

For any $x\in\mathbb{R}$ and $p/q\in\mathbb{Q}$ with $\text{gcd}(p,q)=1$, let $\theta(x,p/q)\coloneqq qx-p$; with this notation, the quantities $\theta_j$ and $\theta_j^*$ from before may be written $\theta_j=\theta(x,p_j/q_j)$ and $\theta_j^*=\theta(x^*,p_j^*/q_j^*)$.  Again letting $\bm z_n^{\bm R}=\bm F_{O,\bm R}^n(\bm z)$ with $\bm z=(x,y,0,0)$ and $\bm z_n^{*,\bm R}=(\bm F_{O,\bm R}^*)^n(\bm z^*)$ with $\bm z^*=(0,0,x^*,y^*)$, we have:

\begin{prop}\label{prop: contracted (dual) Farey--Ostrowski expansion digits in terms of induced system}
For each $n\ge 1$,
\[S_n^{\bm R}(\bm z)x-U_n^{\bm R}(\bm z)=\sum_{k=0}^{n-1}\left(S_{\bm R}(\bm z_k^{\bm R})|\theta(x,t_k^{\bm R}/r_k^{\bm R})|-U_{\bm R}(\bm z_k^{\bm R})|\theta(x,u_k^{\bm R}/s_k^{\bm R})|\right)\]
and
\[S_n^{*,\bm R}(\bm z^*)x^*-U_n^{*,\bm R}(\bm z^*)=\sum_{k=0}^{n-1}\left(U_{\bm R}^*(\bm z_k^{*,\bm R})\theta(x^*,t_k^{*,\bm R}/r_k^{*,\bm R})+S_{\bm R}^*(\bm z_k^{*,\bm R})\theta(x^*,u_k^{*,\bm R}/s_k^{*,\bm R})\right).\]
\end{prop}
\begin{proof}
We begin with a preliminary observation.  From the theory of {\sc rcf}s, we know that $\mathrm{sgn}(\theta_j)=(-1)^j$, $j\ge 0$, and the mediant convergents $(\lambda p_{j}+p_{j-1})/(\lambda q_{j}+q_{j-1})$, $1\le \lambda\le a_{j+1}$, lie between $p_{j-1}/q_{j-1}$ and $p_{j+1}/q_{j+1}$ (see, e.g., \cite{K97}).  With this and \eqref{eqn: un, tn, sn, rn} (replacing each $n$ there by $H_n^{\bm R}$), it follows that 
\begin{equation}\label{eqn: signs}
\mathrm{sgn}(\theta(x,t_n^{\bm R}/r_n^{\bm R}))=(-1)^{j_n^{\bm R}} \qquad \text{and} \qquad \mathrm{sgn}(\theta(x,u_n^{\bm R}/s_n^{\bm R}))=(-1)^{j_n^{\bm R}-1}.
\end{equation}

Now, to prove the first statement, note that from the matrix product $N_{[n,0]}^{\bm R}(\bm z)=N_{\bm R}(\bm z_{n-1}^{\bm R})N_{[n-1,0]}^{\bm R}(\bm z)$ and \eqref{eqn: j_{n+1}^R=j_n^R+j(z_n^R)},
\begin{multline*}
(-1)^{j_n^{\bm R}(\bm z)+1}S_n^{\bm R}(\bm z)=(-1)^{j_{\bm R}(\bm z_{n-1}^{\bm R})+1}U_{\bm R}(\bm z_{n-1}^{\bm R})s_{n-1}^{\bm R}(\bm z) + (-1)^{j_{\bm R}(\bm z_{n-1}^{\bm R})}(-1)^{j_{n-1}^{\bm R}(\bm z)+1}S_{n-1}^{\bm R}(\bm z)\\
 + (-1)^{j_{\bm R}(\bm z_{n-1}^{\bm R})+1}S_{\bm R}(\bm z_{n-1}^{\bm R})r_{n-1}^{\bm R}(\bm z)\\
 =(-1)^{j_{\bm R}(\bm z_{n-1}^{\bm R})+1}(U_{\bm R}(\bm z_{n-1}^{\bm R})s_{n-1}^{\bm R}(\bm z)+S_{\bm R}(\bm z_{n-1}^{\bm R})r_{n-1}^{\bm R}(\bm z)) + (-1)^{j_{n}^{\bm R}(\bm z)+1}S_{n-1}^{\bm R}(\bm z).
\end{multline*}
Dividing through by $(-1)^{j_n^{\bm R}(\bm z)+1}$ gives
\[S_n^{\bm R}(\bm z)=(-1)^{j_{n-1}^{\bm R}(\bm z)}(U_{\bm R}(\bm z_{n-1}^{\bm R})s_{n-1}^{\bm R}(\bm z)+S_{\bm R}(\bm z_{n-1}^{\bm R})r_{n-1}^{\bm R}(\bm z)) + S_{n-1}^{\bm R}(\bm z).\]
Iterating this identity and using the fact that $S_0^{\bm R}(\bm z)=0$ by definition, we find
\[S_n^{\bm R}(\bm z)=\sum_{k=0}^{n-1}(-1)^{j_k^{\bm R}}\left(U_{\bm R}(\bm z_k^{\bm R})s_k^{\bm R}+S_{\bm R}(\bm z_k^{\bm R})r_k^{\bm R}\right);\]
a similar computation yields
\[U_n^{\bm R}(\bm z)=\sum_{k=0}^{n-1}(-1)^{j_k^{\bm R}}\left(U_{\bm R}(\bm z_k^{\bm R})u_k^{\bm R}+S_{\bm R}(\bm z_k^{\bm R})t_k^{\bm R}\right).\]
It follows that 
\[S_n^{\bm R}(\bm z)x-U_n^{\bm R}(\bm z)=\sum_{k=0}^{n-1}(-1)^{j_k^{\bm R}}\left(S_{\bm R}(\bm z_k^{\bm R})\theta(x,t_k^{\bm R}/r_k^{\bm R})+U_{\bm R}(\bm z_k^{\bm R})\theta(x,u_k^{\bm R}/s_k^{\bm R})\right).\]
This, together with \eqref{eqn: signs}, proves the first statement. 

For the second statement, the matrix product $N_{[n,0]}^{*,\bm R}(\bm z^*)=N_{\bm R}^*(\bm z_{n-1}^{*,\bm R})N_{[n-1,0]}^{*,\bm R}(\bm z^*)$ similarly yields
\[S_{n}^{*,\bm R}(\bm z^*)=\sum_{k=0}^{n-1}\left(U_{\bm R}^*(\bm z_k^{*,\bm R})r_k^{*,\bm R}+S_{\bm R}^*(\bm z_k^{*,\bm R})s_k^{*,\bm R}\right)
\quad \text{and} \quad 
U_{n}^{*,\bm R}(\bm z^*)=\sum_{k=0}^{n-1}\left(U_{\bm R}^*(\bm z_k^{*,\bm R})t_k^{*,\bm R}+S_{\bm R}^*(\bm z_k^{*,\bm R})u_k^{*,\bm R}\right),\]
from which the claim follows.  
\end{proof}

Using \eqref{eqn: FO-expn along subseq. of partial sums}, \eqref{eqn: dual FO-expn along subseq. of partial sums} and Proposition \ref{prop: contracted (dual) Farey--Ostrowski expansion digits in terms of induced system}, the two series in the following definition do in fact converge to $y$ and $y^*$, respectively.  

\begin{defn}\label{defn: contracted (dual) Farey--Ostrowski expansion}
The \emph{contracted Farey--Ostrowski expansion} of $y$ with respect to $\bm R$ and $x$ is
\[y=\sum_{n\ge 0}\left(D_{n+1}^{\bm R}|\theta(x,t_n^{\bm R}/r_n^{\bm R})|+E_{n+1}^{\bm R}|\theta(x,u_n^{\bm R}/s_n^{\bm R})|\right),\]
where $D_{n+1}^{\bm R}=D_{n+1}^{\bm R}(z)\coloneqq S_{\bm R}(\bm z_n^{\bm R})$ and $E_{n+1}^{\bm R}=E_{n+1}^{\bm R}(z)\coloneqq-U_{\bm R}(\bm z_n^{\bm R})$.  The \emph{contracted dual Farey--Ostrowski expansion} of $y^*$ with respect to $\bm R$ and $x^*$
\[y^*=\sum_{n\ge 0}\left(D_{n+1}^{*,\bm R}\theta(x^*,t_n^{*,\bm R}/r_n^{*,\bm R})+E_{n+1}^{*,\bm R}\theta(x^*,u_n^{*,\bm R}/s_n^{*,\bm R})\right),\]
where $D_{n+1}^{*,\bm R}=D_{n+1}^{*,\bm R}(z^*)\coloneqq U_{\bm R}^*(\bm z_n^{*,\bm R})$ and $E_{n+1}^{*,\bm R}=E_{n+1}^{*,\bm R}(z^*)\coloneqq S_{\bm R}^*(\bm z_n^{*,\bm R})$. 
\end{defn}

\subsection{Examples}\label{subsec: Examples}

From \S\ref{subsec: Contracted (dual) Farey expansions} and \S\ref{subsec: Contracted (dual) Farey--Ostrowski expansions}, the induced system $(\bm R,\mathcal{B},\bm \nu_{\bm R},\bm F_{O,\bm R})$ simultaneously provides contracted Farey expansions and contracted Farey--Ostrowski expansions
\[x=[d_0^{\bm R}/e_0^{\bm R};e_1^{\bm R}/d_1^{\bm R},\dots] \quad \text{and} \quad y=\sum_{n\ge 0}\left(D_{n+1}^{\bm R}|\theta(x,t_n^{\bm R}/r_n^{\bm R})|+E_{n+1}^{\bm R}|\theta(x,u_n^{\bm R}/s_n^{\bm R})|\right)\]
of a.e.~$z=(x,y)\in \Omega$, and $(\bm R,\mathcal{B},\bm \nu_{\bm R},\bm F_{O,\bm R}^*)$ provides contracted dual Farey expansions and contracted dual Farey--Ostrowski expansions
\[x^*=[0/1;e_1^{*,\bm R}/d_1^{*,\bm R},e_2^{*,\bm R}/d_2^{*,\bm R},\dots] \quad \text{and} \quad y^*=\sum_{n\ge 0}\left(D_{n+1}^{*,\bm R}\theta(x^*,t_n^{*,\bm R}/r_n^{*,\bm R})+E_{n+1}^{*,\bm R}\theta(x^*,u_n^{*,\bm R}/s_n^{*,\bm R})\right)\]
of a.e.~$z^*=(x^*,y^*)\in\Omega^*$.  We consider several examples for given regions $\bm R$.

\subsubsection{(Dual) Ostrowski expansions}\label{subsubsec: (Dual) Ostrowski expansions}

Set $\bm R=\bm \Delta$, and let $\bm z=(z,z^*)=(x,y,x^*,y^*)\in\bm R$ and $\bm z_n^{\bm R}=\bm F_{O,\bm R}^n(\bm z)$ with $x$ irrational.  From Example \ref{eg: R=Delta}, we have $M_{\bm R}(\bm z)=B_{a(z),b(z)}$, $N_{\bm R}(\bm z)=B_{a(z),b(z)}^*$, and $\bm F_{O,\bm R}=\bm T$ is the Ostrowski map.  Then $M_{\bm R}(\bm z_n^{\bm R})=B_{a_{n+1},b_{n+1}}$ and $N_{\bm R}(\bm z_n^{\bm R})=B_{a_{n+1},b_{n+1}}^*$, i.e.,
\[\begin{pmatrix} 
u_{\bm R}(\bm z_n^{\bm R}) & 0 & s_{\bm R}(\bm z_n^{\bm R})\\ 
(-1)^{j_{\bm R}(\bm z_n^{\bm R})+1}U_{\bm R}(\bm z_n^{\bm R}) & (-1)^{j_{\bm R}(\bm z_n^{\bm R})} & (-1)^{j_{\bm R}(\bm z_n^{\bm R})+1}S_{\bm R}(\bm z_n^{\bm R})\\ 
t_{\bm R}(\bm z_n^{\bm R}) & 0 & r_{\bm R}(\bm z_n^{\bm R})
\end{pmatrix}=N_{\bm R}(\bm z_k^{\bm R})=\begin{pmatrix}
0 & 0 & 1\\
0 & -1 & b_{n+1}\\
1 & 0 & a_{n+1}
\end{pmatrix},\]
where $x=[0;a_1,a_2,\dots]$ and $y=\sum_{n\ge 0}b_{n+1}|\theta_n|$ are the {\sc rcf}- and Ostrowski expansions of $x$ and $y$, respectively.  Using this and Lemma \ref{lem: product of B_ab's and B_ab^*'s}, 
\begin{multline*}
\begin{pmatrix}
u_n^{\bm R} & 0 & s_n^{\bm R}\\
(-1)^{j_n^{\bm R}+1}U_n^{\bm R} & (-1)^{j_n^{\bm R}} & (-1)^{j_n^{\bm R}+1}S_n^{\bm R}\\
t_n^{\bm R} & 0 & r_n^{\bm R}
\end{pmatrix}=N_{[n,0]}^{\bm R}
=B_{a_n,b_n}^*\cdots B_{a_1,b_1}^*\\
=\begin{pmatrix}
p_{n-1} & 0 & q_{n-1}\\
(-1)^{n-1}P_n & (-1)^n & (-1)^{n-1}Q_n\\
p_n & 0 & q_n
\end{pmatrix}.
\end{multline*}

Suppose $z^*=(0,0)$.  With these observations and Definition \ref{defn: contracted Farey expansion}, the contracted Farey expansion of $x$ with respect to $\bm R$ and $y$ is 
\[[d_0^{\bm R}/e_0^{\bm R}; e_1^{\bm R}/d_1^{\bm R},e_2^{\bm R}/d_2^{\bm R},\dots]=[0/1;1/a_1,1/a_2,\dots],\]
i.e., we recover the {\sc rcf}-expansion of $x$ (see also Example 7.1 of \cite{DKS2026}); Proposition \ref{prop: contracted (dual) Farey expansion digits in terms of induced system} asserts that the $n^\text{th}$ convergent of this expansion is $u_{n+1}^{\bm R}=s_{n+1}^{\bm R}=p_n/q_n$, as expected.  Moreover, the observations above and Definition \ref{defn: contracted (dual) Farey--Ostrowski expansion} give that the contracted Farey--Ostrowski expansion of $y$ with respect to $\bm R$ and $x$ is
\[y=\sum_{n\ge 0}\left(D_{n+1}^{\bm R}|\theta(x,t_n^{\bm R}/r_n^{\bm R})|+E_{n+1}^{\bm R}|\theta(x,u_n^{\bm R}/s_n^{\bm R})|\right)=\sum_{n\ge 0}b_{n+1}|\theta(x,p_n/q_n)|,\]
i.e., we recover the Ostrowski expansion of $y$ with respect to $x$; Proposition \ref{prop: contracted (dual) Farey--Ostrowski expansion digits in terms of induced system} asserts that the partial sums are $S_n^{\bm R}(\bm z)x-U_n^{\bm R}(\bm z)=Q_nx-P_n$.

A similar analysis shows that for $\bm z=(0,0,x^*,y^*)$ with $x^*$ irrational, the contracted dual Farey expansion 
\[x^*=[0/1;e_1^{*,\bm R}/d_1^{*,\bm R},e_2^{*,\bm R}/d_2^{*,\bm R},\dots]=[0/1;1/a_1^*,1/a_2^*,\dots]\]
recovers the {\sc rcf}-expansion of $x^*$, and the contracted dual Farey--Ostrowski expansion
\[y^*=\sum_{n\ge 0}\left(D_{n+1}^{*,\bm R}\theta(x^*,t_n^{*,\bm R}/r_n^{*,\bm R})+E_{n+1}^{*,\bm R}\theta(x^*,u_n^{*,\bm R}/s_n^{*,\bm R})\right)=\sum_{n\ge 0}b_{n+1}^*\theta(x^*,p_n^*/q_n^*)\]
recovers the dual Ostrowski expansion of $y^*$ with respect to $x^*$.

\subsubsection{Ostrowski expansions driven by $\alpha$-{\sc cf}s and $S$-expansions}\label{subsubsec: Ostrowski expansions driven by alpha-cfs and $S$-expansions}

Recall from \S\ref{subsec: Contracted Farey--Ostrowski expansions} that for specific regions $R\subset [0,1]\times [0,\infty)$, (the natural extensions of) several existing continued fraction algorithms are realised as induced transformations $(R,\mathcal{B},(\mu_{\F})|_R,\F_R)$ of the natural extension $([0,1]\times[0,\infty),\mathcal{B},\mu_{\F},\F)$ of the Farey map.  Moreover, from Remark \ref{rmk: Farey NE a factor of F_O NE}, $\F$ is a factor of the Farey--Ostrowski natural extension $\bm F_{O}$ via the projection $(x,y,x^*,y^*)\mapsto (x,x^*)$.  Thus, for suitable $R\subset[0,1]\times[0,\infty)$ (i.e., for measurable $R$ with $0<\mu_\F(R)<\infty$ and non-empty interior), setting
\[\bm R=\{(x,y,x^*,y^*)\in\bm \Omega \mid (x,x^*)\in R\},\]
the contracted Farey expansion of $x$ with respect to $\bm R$ and $y$ recovers the contracted Farey expansion of $x$ with respect to $R$ (in the sense of \S\ref{subsec: Contracted Farey--Ostrowski expansions}), while also giving a contracted Farey--Ostrowski expansion of $y$.  Using the results of \cite{DKS2026} and the regions $R$ described there, one can thus obtain a contracted Farey--Ostrowski expansion of $y$ driven, e.g., by each of Nakada's $\alpha$-continued fraction maps for $0<\alpha\le 1$ and by each of Kraaikamp's $S$-expansions.  We illustrate with the $\alpha$-{\sc cf}s.  

For each $\alpha\in(0,1]$, Nakada's $\alpha$-{\sc cf} map $G_\alpha:[\alpha-1,\alpha)\to[\alpha-1,\alpha)$ is defined by $G_\alpha(0)\coloneqq 0$ and 
\[G_\alpha(u)\coloneqq \frac1{|u|}-\left\lfloor\frac1{|u|}+1-\alpha\right\rfloor, \qquad u\neq 0.\]
Each $G_\alpha$ has a unique, a.c.i.p.~$\rho_\alpha$; with respect to this measure, the system $([\alpha-1,\alpha),\mathcal{B},\rho_\alpha,G_\alpha)$ is exact (\cite{LM2008}).  The map $G_\alpha$ generates a {\sc gcf}-expansion of each $x\in\mathbb{R}$ as follows: setting $u=x-\left\lfloor x+1-\alpha\right\rfloor\in [\alpha-1,\alpha)$, the $\alpha$-{\sc cf} expansion of $x$ is 
\[x=[d_0^\alpha/e_0^\alpha;e_1^\alpha/d_1^\alpha,e_2^\alpha/d_2^\alpha,\dots],\]
where
\[(e_0^\alpha,d_0^\alpha)=(1,\left\lfloor x+1-\alpha\right\rfloor)
\qquad \text{and} \qquad 
(e_{n+1}^\alpha, d_{n+1}^\alpha)=
\left(\mathrm{sgn}(G_\alpha^{n}(u)), \left\lfloor\frac{1}{|G_\alpha^n(u)|}+1-\alpha\right\rfloor\right), \qquad n\ge 0.\]

We briefly recall the planar natural extension of $G_\alpha$ given in \cite{DKS2026}.  Define $k:[0,1]^2\to \mathbb{N}_+\cup\{\infty\}$ by
\[k(x,x^*)\coloneqq\inf\{j>0 \mid [0;a_j^*,\dots,a_1^*,a_1,a_2,\dots]<\alpha\},\]
where $x=[0;a_1,a_2,\dots]$ and $x^*=[0;a_1^*,a_2^*,\dots]$; in words, $k$ is the hitting time of the inverse $\G^{-1}$ of the natural extension of the Gauss map to the set $[0,\alpha)\times [0,1]$.  Set
\[A\coloneqq\{(x,x^*)\in [0,1]^2 \mid k(x,x^*)\ \text{is odd}\},
\qquad
A_a\coloneqq\{(x,x^*)\in A \mid x\ge \alpha\ \text{and}\ \lfloor1/x\rfloor=a\} \quad \text{for} \quad a\in\mathbb{N}_+,\]
and
\[R\coloneqq A\cup \bigcup_{a>1}\bigcup_{\lambda=1}^{a-1}\F^\lambda(A_a),\]
where $\F$ is the natural extension of the Farey map defined by \eqref{eqn: Ito's NE of Farey}.  Define $\varphi:R\to [\alpha-1,\alpha)$ by
\[\varphi(x,x^*)\coloneqq\begin{cases}
x, & x<\alpha,\\
x-1, & x\ge \alpha.
\end{cases}\]

\begin{thm}[Theorem 7.11, \cite{DKS2026}]\label{thm: alpha-CF NE}
The induced system $(R,\mathcal{B},(\bm m_{\F})|_R,\F_R)$ is the natural extension of $([\alpha-1,\alpha),\mathcal{B},\rho_\alpha,G_\alpha)$ with factor map $\varphi$.
\end{thm}

Now, with $\bm R=\{(x,y,x^*,y^*)\in\bm \Omega \mid (x,x^*)\in R\}$ as above, the hitting times of $\bm F_O$ to $\bm R$ for $\bm z=(z,z^*)=(x,y,x^*,y^*)\in\bm R$ are the same as the hitting times of $\F$ to $R$ for $(x,x^*)\in R$.  In particular, from Corollary 7.9 of \cite{DKS2026}, we have for $\bm z\in\bm R$ and $\alpha\le 1/2$ (the case that $\alpha>1/2$ is simpler; see \cite{DKS2026}) that
\[H_{\bm R}(\bm z)=\begin{cases}
a(z), & x<\alpha,\\
1, & \alpha\le x\le 1/2,\\
a(z)+a(T(z)), & 1/2<x,
\end{cases}\]
where $a(z)=\lfloor 1/x\rfloor$ and $T$ denotes the Ostrowski map.  Using Example \ref{eg: R=Delta}, the definitions of the matrices $M_{\varepsilon,\delta}$ and $B_{a,b}$, \eqref{eqn: a and b} and \eqref{eqn: varepsilon and delta}, one finds that
\[M_{\bm R}(\bm z)=\left\{\begin{array}{lr}
B_{a(z),b(z)}, & x<\alpha\\
M_{\varepsilon(z),\delta(z)}, & \alpha\le x\le 1/2\\
B_{a(z),b(z)}B_{a(T(z)),b(T(z))}, & 1/2<x
\end{array}\right\}
=\begin{cases}
\left(\begin{smallmatrix}
0 & 0 & 1\\
0 & 1 & \lfloor y/x\rfloor\\
1 & 0 & \lfloor 1/x\rfloor
\end{smallmatrix}\right), & x<\alpha\\
\\[-10pt]
\left(\begin{smallmatrix}
1 & 0 & 0\\
0 & 1 & 0\\
1 & 0 & 1
\end{smallmatrix}\right), & z\in\Omega_{0,0},\ x\ge \alpha,\\
\\[-10pt]
\left(\begin{smallmatrix}
1 & 0 & 0\\
1 & 1 & 0\\
1 & 0 & 1
\end{smallmatrix}\right), & z\in\Omega_{0,1},\ x\ge \alpha,\\
\\[-10pt]
\left(\begin{smallmatrix}
1 & 0 & \lfloor x/(1-x)\rfloor\\
0 & 1 & \lfloor y/(1-x)\rfloor\\
1 & 0 & \lfloor 1/(1-x)\rfloor 
\end{smallmatrix}\right), & z\in\Omega_{1,0},\\
\\[-10pt]
\left(\begin{smallmatrix}
1 & 0 & \lfloor x/(1-x)\rfloor\\
1 & 1 & \lfloor x/(1-x)\rfloor\\
1 & 0 & \lfloor 1/(1-x)\rfloor 
\end{smallmatrix}\right), & z\in\Omega_{1,1},
\end{cases}
\]
and
\[N_{\bm R}(\bm z)=\left\{\begin{array}{lr}
B_{a(z),b(z)}^*, & x<\alpha\\
M_{\varepsilon(z),\delta(z)}^*, & \alpha\le x\le 1/2\\
B_{a(T(z)),b(T(z))}^*B_{a(z),b(z)}^*, & 1/2<x
\end{array}\right\}
=\begin{cases}
\left(\begin{smallmatrix}
0 & 0 & 1\\
0 & -1 & \lfloor y/x\rfloor\\
1 & 0 & \lfloor 1/x\rfloor
\end{smallmatrix}\right), & x<\alpha\\
\\[-10pt]
\left(\begin{smallmatrix}
1 & 0 & 1\\
0 & 1 & 0\\
0 & 0 & 1
\end{smallmatrix}\right), & z\in\Omega_{0,0},\ x\ge \alpha,\\
\\[-10pt]
\left(\begin{smallmatrix}
1 & 0 & 1\\
0 & 1 & -1\\
0 & 0 & 1
\end{smallmatrix}\right), & z\in\Omega_{0,1},\ x\ge \alpha,\\
\\[-10pt]
\left(\begin{smallmatrix}
1 & 0 & 1\\
\left\lfloor y/(1-x)\right\rfloor & 1 & \left\lfloor y/(1-x)\right\rfloor\\
\left\lfloor x/(1-x)\right\rfloor & 0 & \lfloor 1/(1-x)\rfloor 
\end{smallmatrix}\right), & z\in\Omega_{1,0},\\
\\[-10pt]
\left(\begin{smallmatrix}
1 & 0 & 1\\
0 & 1 & -1\\
\left\lfloor x/(1-x)\right\rfloor & 0 & \lfloor 1/(1-x)\rfloor 
\end{smallmatrix}\right), & z\in\Omega_{1,1}.
\end{cases}\]

\begin{remark}\label{rmk: skew product of G_alpha}
Since the matrices $M_{\bm R}(\bm z)$ depend only on the coordinate $z$ of $\bm z=(z,z^*)$, one may define a factor $F_{O,\bm R}: \Omega \to \Omega$ through the projection $\bm\pi(z,z^*)=z$, namely $F_{O,\bm R}(z)\coloneqq (M_{\bm R}(\bm z))^{-1}\cdot z$, where $\bm z$ is any point in the fiber $\bm \pi^{-1}(\{z\})$ above $z$.  The $\alpha$-{\sc cf} map $G_\alpha$ is itself a factor of $F_{O,\bm R}$ (with factor map defined as $\varphi$ from above, but on the domain $\Omega$ rather than $R$), so $F_{O,\bm R}$ may be viewed as an `Ostrowski-like' skew product of $G_\alpha$.
\end{remark}

\begin{figure}[t]
\includestandalone[width=.6\textwidth]{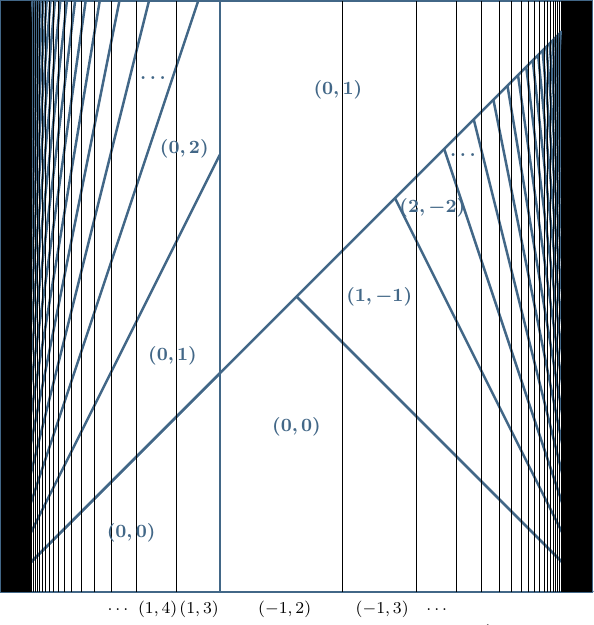}
\caption{Subregions of $\Omega$ determining the digits of contracted Farey expansions and contracted Farey--Ostrowski expansions corresponding to $\alpha$-{\sc cf}s with $\alpha=.37$.  The digits $(e_{n+1}^{\bm R},d_{n+1}^{\bm R})$ (thin, black) are determined by the location of $(x_n^{\bm R},y_n^{\bm R})$ with respect to the rectangles.  The digits $(E_{n+1}^{\bm R},D_{n+1}^{\bm R})$ ({\color{myBlue} \bf bold, blue}) are determined by the location of $(x_n^{\bm R},y_n^{\bm R})$ with respect to the bold, blue, non-vertical lines and vertical line at $x=\alpha$.}
\label{fig: alpha cfs}
\end{figure}

Now suppose that $\bm z=(x,y,0,0)$ with $x$ irrational, and let $\bm z_n^{\bm R}=(x_n^{\bm R},y_n^{\bm R},x_n^{*,\bm R},y_n^{*,\bm R})=\bm F_{O,\bm R}^n(\bm z)$, $n\in\mathbb{N}$.  Using the matrices $M_{\bm R}$ and $N_{\bm R}$ above, one finds that the contracted Farey expansion of $x$ with respect to $\bm R$ and $y$ from Definition \ref{defn: contracted Farey expansion} coincides with the $\alpha$-{\sc cf} expansion of $x$, i.e., 
\[
  (e_0^{\bm R}, d_0^{\bm R})=
  \left\{\begin{array}{lr}
  (1,0), & x<\alpha\\
  (1,1), & x\ge\alpha\\
  \end{array}\right\}=
  (e_0^\alpha, d_0^\alpha)
\]
and
\[
  (e_{n+1}^{\bm R}, d_{n+1}^{\bm R})=
  \left\{\begin{array}{lr}
  \left(1, \left\lfloor \frac1{x_n^{\bm R}}+1-\alpha\right\rfloor\right), & x_n^{\bm R}<\alpha\\
  \left(-1, \left\lfloor \frac1{1-x_n^{\bm R}}+1-\alpha\right\rfloor\right), & x_n^{\bm R}\ge \alpha\\  
  \end{array}\right\}=
  (e_{n+1}^\alpha, d_{n+1}^\alpha), \qquad n\in\mathbb{N};
\]
see Lemma 7.10 of \cite{DKS2026}.  Moreover, the contracted Farey--Ostrowski expansion of $y$ with respect to $\bm R$ and $x$ from Definition \ref{defn: contracted (dual) Farey--Ostrowski expansion} has digits 
\[\left(E_{n+1}^{\bm R},D_{n+1}^{\bm R}\right)=\begin{cases}
\left(0,\left\lfloor \frac{y_n^{\bm R}}{x_n^{\bm R}}\right\rfloor\right), & x_n^{\bm R}<\alpha,\\
\left(0,1\right), & (x_n^{\bm R},y_n^{\bm R})\in \Omega_U,\ x_n^{\bm R}\ge \alpha,\\
\left(\left\lfloor \frac{y_n^{\bm R}}{1-x_n^{\bm R}}\right\rfloor,-\left\lfloor \frac{y_n^{\bm R}}{1-x_n^{\bm R}}\right\rfloor\right), & (x_n^{\bm R},y_n^{\bm R})\in \Omega_D,\ x_n^{\bm R}\ge \alpha.
\end{cases}\]
Note that in this example, all of the digits $(e_{n+1}^{\bm R}, d_{n+1}^{\bm R})$ and $\left(E_{n+1}^{\bm R},D_{n+1}^{\bm R}\right)$ are determined by orbits under the factor $F_{O,\bm R}$ described in Remark \ref{rmk: skew product of G_alpha}; see Figure \ref{fig: alpha cfs}.

\subsubsection{Expansions of prescribed quality}\label{subsubsec: Expansions of prescribed quality}

Let $\varepsilon>0$ and choose a positive, finite-measure $\bm R\subset f_{\mathrm{hom}}^{-1}([0,\varepsilon))$ with non-empty interior.  Then for a.e.~$(x,y)\in\Omega$, Theorem \ref{thm: approx. of (dual) Farey--Ostrowski expns in terms of orbit} implies that the contracted Farey convergents satisfy $s_n^{\bm R}|s_n^{\bm R}x-u_n^{\bm R}|<\varepsilon$ for all $n$.  Such contracted Farey expansions contain the superoptimal continued fractions from \cite{S2026}.  One can similarly define contracted (dual) Farey--Ostrowski expansions whose approximations are of any prescribed quality.  For instance, letting $\bm R\subset f_{\mathrm{inhom},S}^{-1}([0,\varepsilon))$, one has $|S_n^{\bm R}|\cdot |S_n^{\bm R}x-y-U_n^{\bm R}|<\varepsilon$ for all $n$.  Together with Theorem \ref{thm: approx. of (dual) Farey--Ostrowski expns in terms of orbit}, analogous statements hold for each of the observables in \eqref{eqn: observables} (replacing $(x,y)$ by $(x^*,y^*)\in\Omega^*$ where necessary).

\section{Metric theory}\label{sec: Metric theory}

We now turn to the metric theory of the contracted (dual) Farey expansions and contracted (dual) Farey--Ostrowski expansions of \S\ref{sec: Inducing contractions}.  Among other results, we shall prove in this section Theorems \ref{thm: simplified inhom. Levy} and \ref{thm: simplified inhom. BJW}, which we recall are inhomogenous analogues of L\'evy's theorem and the Doeblin--Lenstra conjecture (Theorems \ref{thm: levy} and \ref{thm: BJW}).  These results extend and complement the previous inhomogeneous analogues of Ito--Nakada (Theorem \ref{thm: Ito-Nakada's Levy and BJW}).

\subsection{Relative equidistribution}\label{subsec: Relative equidistribution}

Recall that contracted (dual) Farey expansions and contracted (dual) Farey--Ostrowski expansions are determined by the $\bm F_{O,\bm R}$-orbit of $(x,y,0,0)$ (resp., $\bm F_{O,\bm R}^*$-orbit of $(0,0,x^*,y^*)$).  Since such points comprise a $\bm \nu$-null set of $\bm \Omega$, we cannot directly apply ergodic theorems to their orbits.  In Theorem \ref{thm: NE rel. equid.} below, we prove nonetheless that for a.e.~$(x,y)\in\Omega$ and a.e.~$(x^*,y^*)\in\Omega^*$, the orbits of $(x,y,0,0)$ and $(0,0,x^*,y^*)$ satisfy Gerl's notion of \emph{relative equidistribution} (\cite{G1971A}), which is reminiscent of the ratio ergodic theorem applied to certain indicator functions; see Definition \ref{defn: rel. equid.}.  Theorem \ref{thm: NE rel. equid.} is an application of the more general Theorem \ref{thm: general rel. equid. thm}, whose proof is given in \S\ref{subsubsec: Proof of Theorem ref{thm: general rel. equid. thm}}.

\subsubsection{Proof of Theorem \ref{thm: general rel. equid. thm}}\label{subsubsec: Proof of Theorem ref{thm: general rel. equid. thm}}

We consider here a $\sigma$-finite measure space $(\bm X,\mathcal{B},\bm m)$, where $\bm X$ is locally compact, second countable and Hausdorff, and where $\bm m$ is a positive Radon measure (i.e., a positive measure which is finite on compact sets, inner regular on open sets and outer regular on Borel sets).  A set $\bm S\subset \bm X$ is called an \emph{$\bm m$-continuity set} if $\bm S\in\mathcal{B}$ and $\bm m(\partial \bm S)=0$.  Following Gerl (\cite{G1971A}), we make the following:

\begin{defn}\label{defn: rel. equid.}
A sequence $(\bm x_n)_{n\ge 0}$ in $\bm X$ is \emph{$\bm m$-relatively equidistributed} if, for any relatively compact $\bm m$-continuity sets $\bm S$ and $\bm R$ with $\bm m(\bm R)>0$,
\[\lim_{n\to\infty}\frac{\sum_{k=0}^{n-1}\mathbf{1}_{\bm S}(\bm x_k)}{\sum_{k=0}^{n-1}\mathbf{1}_{\bm R}(\bm x_k)}=\frac{\bm m(\bm S)}{\bm m(\bm R)}.\]
\end{defn}

\begin{remark}
Gerl's definition of $\bm m$-relative equidistribution is stated for sequences in a general (possibly infinite) measure space.  If $\bm X$ is compact and $\bm m$ is a probability measure, then a sequence is $\bm m$-relatively equidistributed if and only if for any $\bm m$-continuity set $\bm S$, 
\[\lim_{n\to\infty}\frac 1n\sum_{k=0}^{n-1}\mathbf{1}_{\bm S}(\bm x_k)=\bm m(\bm S),\]
and this is equivalent to the usual definition of $\bm m$-equidistribution (or $\bm m$-uniform distribution); see Theorem 1.2 of Chapter 3 of \cite{KN1974}.
\end{remark}

Now suppose\footnote{The notation $\bm T$ and $T$ here is recycled, i.e., it does not necessarily refer to (the natural extension of) the Ostrowski map defined in \S\ref{sec: The (dual) Ostrowski map, (dual) Ostrowski expansions, and the natural extension}.} $\bm T:\bm X\to \bm X$ is conservative, ergodic and measure-preserving.  Suppose, moreover, that $\bm X$ is metrizable with metric $\bm d$, and that $(X,\mathcal{B},m,T)$ is a factor of $(\bm X,\mathcal{B},\bm m,\bm T)$ with factor map $\bm \varphi:\bm X\to X$.  
\begin{defn}\label{defn: uniformly contracts fibers}
We say that $\bm T$ \emph{uniformly contracts fibers} if, for $m$-a.e.~$x\in X$ and any $\varepsilon>0$, there exists some $n_0=n_0(x,\varepsilon)\in\mathbb{N}$ such that for all $n\ge n_0$, $\bm d(\bm T^n(\bm x),\bm T^n(\bm x'))<\varepsilon$ for any $\bm x,\bm x'\in\bm \varphi^{-1}(\{x\})$.
\end{defn}

Note that the $\bm m$-relative equidistribution of an orbit $(\bm T^n(\bm x))_{n\ge 0}$ is reminiscent of the ratio ergodic theorem: for any $f,g\in L^1(\bm m)$ with $g\ge 0$ and $\int_{\bm \Omega}gd\bm m >0$,
\[\lim_{n\to\infty}\frac{\sum_{k=0}^{n-1} f(\bm T^k(\bm x))}{\sum_{k=0}^{n-1} g(\bm T^k(\bm x))}=\frac{\int_{\bm \Omega}fd\bm m}{\int_{\bm \Omega}gd\bm m} \qquad \text{$\bm m$-a.e.}\]
The ratio ergodic theorem is a statement about $\bm m$-a.e.~point in $\bm X$; in contrast, Theorem \ref{thm: general rel. equid. thm} is a statement about \emph{every point} $\bm x$ in the fiber $\bm \varphi^{-1}(\{x\})\subset \bm X$ above $m$-a.e.~point $x$ in \emph{the factor space} $X$.  

\begin{proof}[Proof of Theorem \ref{thm: general rel. equid. thm}]
Let $\mathcal{U}$ be a countable base for $\bm X$, and let $\mathcal{C}$ denote the countable collection of all finite unions of finite $\bm m$-measure elements of $\mathcal{U}$, along with the empty set.  Moreover, for $\bm A,\bm B\in\mathcal{C}$ with $\bm m(\bm B)>0$, let $E(\bm A,\bm B)\subset X$ denote the set of $x\in X$ for which there is \emph{no} $\bm x\in\bm \varphi^{-1}(\{x\})$ satisfying 
\begin{equation}\label{eqn: rel_equid}
\lim_{n\to\infty}\frac{\sum_{k=0}^{n-1}\mathbf{1}_{\bm A}(\bm T^n(\bm x))}{\sum_{k=0}^{n-1}\mathbf{1}_{\bm B}(\bm T^n(\bm x))}=\frac{\bm m(\bm A)}{\bm m(\bm B)}.
\end{equation}
Note that $m(E(\bm A,\bm B))=0$: otherwise $\bm \varphi^{-1}(E(\bm A,\bm B))\subset\bm X$ is a positive $\bm m$-measure set on which \eqref{eqn: rel_equid} fails, contradicting the ratio ergodic theorem.  Let $E$ denote the union of all such $E(\bm A,\bm B)$.  Since $\mathcal{C}$ is countable, we also have $m(E)=0$.  By definition, for all $x\in X\setminus E$, it follows that for all $\bm A,\bm B\in\mathcal{C}$  with $\bm m(\bm B)>0$, there is some $\bm x\in\bm \varphi^{-1}(\{x\})$ such that \eqref{eqn: rel_equid} holds.  

We claim that for any relatively compact $\bm m$-continuity set $\bm S\in\mathcal{B}$ and any $\delta>0$, there exist $\bm S_{+\delta},\bm S_{-\delta}\in \mathcal{C}$ satisfying
\begin{enumerate}
\item[(i)] $\bm S_{-\delta}\subset \bm S\subset \bm S_{+\delta}$,
\item[(ii)] $\bm m(\bm S_{+\delta}\setminus \bm S),\bm m(\bm S\setminus \bm S_{-\delta})<\delta$, and 
\item[(iii)] $\bm d(\bm S,\bm X\setminus \bm S_{+\delta})>0$, and if $\bm m(\bm S)>0$, also $\bm d(\bm S_{-\delta},\bm X\setminus \bm S)>0$.  
\end{enumerate}

Indeed, fix $\bm S$ and $\delta$ as above.  By outer regularity of $\bm m$, there exists an open cover $\{\bm U_i\}_{i\in I}\subset \mathcal{U}$ of the closure $\overline{\bm S}$ of $\bm S$ for which $\bm m(\cup_{i\in I} \bm U_i\setminus \overline{\bm S})<\delta$.  Since $\overline{\bm S}$ is compact, $\{\bm U_i\}_{i\in I}$ has a finite subcover, the union of which we denote by $\bm S_{+\delta}\in\mathcal{C}$.  Then $\bm S\subset \bm S_{+\delta}\subset\cup_{i\in I}\bm U_i$, and since $\bm m(\partial \bm S)=0$, $\bm m(\bm S_{+\delta}\setminus \bm S)\le \bm m(\cup_{i\in I}\bm U_i\setminus \overline{\bm S})<\delta$.  Moreover, since $\overline{\bm S}$ is compact, $\bm X\setminus \bm S_{+\delta}$ is closed, and these two sets are disjoint, we have $\bm d(\bm S,\bm X\setminus \bm S_{+\delta})\ge \bm d(\overline{\bm S},\bm X\setminus \bm S_{+\delta})>0$, as desired.

Next, we construct $\bm S_{-\delta}$.  If $\bm m(\bm S)=0$, then $\bm S_{-\delta}\coloneqq \varnothing$ trivially satisfies the conditions, so assume $\bm m(\bm S)>0$.  By inner regularity of $\bm m$ on open sets, there exists some compact $\bm K\subset\text{int}(\bm S)$ with $\bm m(\text{int}(\bm S)\setminus \bm K)<\delta$.  Since $\bm X$ is a metric space, it is normal, so there exist open, disjoint sets $\bm U,\bm V\in\mathcal{B}$ containing the closed, disjoint sets $\bm X\setminus\text{int}(\bm S)$ and $\bm K$, respectively.  Let $\{\bm V_j\}_{j\in J}\subset \mathcal{U}$ be a collection of open sets whose union equals $\bm V$.  This open cover of $\bm K$ has some finite subcover whose union we denote by $\bm S_{-\delta}$.  Note that $\bm S_{-\delta}\subset \text{int}(\bm S)\subset \bm S$ and, moreover, $\bm S_{-\delta}\in \mathcal{C}$ since $\bm S$ has finite measure.  Furthermore, since $\bm m(\partial \bm S)=0$, $\bm m(\bm S\setminus \bm S_{-\delta})\le \bm m(\text{int}(\bm S)\setminus \bm K)<\delta$.  Lastly, since $\bm S_{-\delta}\subset \bm X\setminus \bm U$ and $\bm X\setminus \bm S\subset \bm X\setminus \text{int}(\bm S)$, we have $\bm d(\bm S_{-\delta}, \bm X\setminus \bm S)\ge \bm d(\bm X\setminus \bm U,\bm X\setminus \text{int}(\bm S))$.  But $\bm X\setminus \bm U$ is compact (as a closed subset of the compact $\overline{\bm S}$), $\bm X\setminus \text{int}(\bm S)$ is closed, and these two sets are disjoint, so the distance between them is positive.  Hence $\bm S_{-\delta}$ satisfies the claimed properties.  

With $\bm S$ and $\delta$ as above, let
\[\bm d_{\bm S}(\delta)\coloneqq \begin{cases}
\bm d(\bm S,\bm X\setminus \bm S_{+\delta}), & \bm m(\bm S)=0,\\
\min\{\bm d(\bm S,\bm X\setminus \bm S_{+\delta}),\bm d(\bm S_{-\delta},\bm X\setminus \bm S)\}, & \bm m(\bm S)>0.
\end{cases}\]
Since $\bm T$ uniformly contracts fibers, we have for $m$-a.e.~$x\in X$ that there is some $n_{\bm S}=n_{\bm S}(x,\delta)\in\mathbb{N}$ such that for any $\bm x,\bm x'\in \bm \varphi^{-1}(\{x\})$ and $n\ge n_{\bm S}$, $\bm d(\bm T^n(\bm x),\bm T^n(\bm x'))<\bm d_{\bm S}(\delta)$.  In particular, by definition of $\bm d_{\bm S}(\delta)$, it follows that for any $n\ge n_{\bm S}$,
\[\bm T^n(\bm x)\in \bm S \implies \bm T^n(\bm x')\in \bm S_{+\delta},
\quad \text{and} \quad
\bm T^n(\bm x')\in \bm S_{-\delta} \implies \bm T^n(\bm x)\in \bm S.\]

Now suppose $x$ belongs to the full measure subset of $X\setminus E$ such that $\bm d(\bm T^n(\bm x),\bm T^n(\bm x'))\to 0$ uniformly, where $\bm x,\bm x'\in \bm \varphi^{-1}(\{x\})$.  Fix $\bm x\in \bm \varphi^{-1}(\{x\})$, and let $\bm S,\bm R\in\mathcal{B}$ be relatively compact $\bm m$-continuity sets with $\bm m(\bm R)>0$.  For $\delta>0$, let $\bm S_{\pm \delta},\ \bm R_{\pm\delta}\in\mathcal{C}$ be the sets constructed above.  Since $x\in X\setminus E$, there exist $\bm x',\bm x''\in \bm \varphi^{-1}(\{x\})$ such that \eqref{eqn: rel_equid} holds with $\bm x,\ \bm A,$ and $\bm B$ replaced by $\bm x', \bm S_{-\delta}, \bm R_{+\delta}$ and by $\bm x'', \bm S_{+\delta}, \bm R_{-\delta}$, respectively.  Then
\begin{align*}
\frac{\bm m(\bm S_{-\delta})}{\bm m(\bm R_{+\delta})}=\liminf_{n\to\infty}\frac{\sum_{k=0}^{n-1}\mathbf{1}_{\bm S_{-\delta}}(\bm T^n(\bm x'))}{\sum_{k=0}^{n-1}\mathbf{1}_{\bm R_{+\delta}}(\bm T^n(\bm x'))}\le& \liminf_{n\to\infty}\frac{\sum_{k=0}^{n-1}\mathbf{1}_{\bm S}(\bm T^n(\bm x))}{\sum_{k=0}^{n-1}\mathbf{1}_{\bm R}(\bm T^n(\bm x))}\\
 \le & \limsup_{n\to\infty}\frac{\sum_{k=0}^{n-1}\mathbf{1}_{\bm S}(\bm T^n(\bm x))}{\sum_{k=0}^{n-1}\mathbf{1}_{\bm R}(\bm T^n(\bm x))}\\
 \le & \limsup_{n\to\infty}\frac{\sum_{k=0}^{n-1}\mathbf{1}_{\bm S_{+\delta}}(\bm T^n(\bm x''))}{\sum_{k=0}^{n-1}\mathbf{1}_{\bm R_{-\delta}}(\bm T^n(\bm x''))}=\frac{\bm m(\bm S_{+\delta})}{\bm m(\bm R_{-\delta})}.
\end{align*}
By properties (i) and (ii) above, taking $\delta\to 0$ gives the result.
\end{proof}

\begin{remark}\label{rmk: on Thm. 4.8 of DKS}
As mentioned in Remark \ref{rmk: applications of general rel. equid. thm}, our proof of Theorem \ref{thm: general rel. equid. thm} largely follows that of Theorem 4.8 of \cite{DKS2025} (together with the corrigendum \cite{DKS2025_cor}) concerning the Farey map $F$ and its natural extension $\F$.  There, $\F$ is defined on the unit square $\{(x,x^*)\in [0,1]^2\}$ (see Footnote \ref{ftnt: Ito NE change of coords}), and the a.c.i.m.~$\mu_{\F}$ has density $(x+x^*-xx^*)^{-2}$.  This measure is \emph{not} a Radon measure, as, e.g., it is not outer regular: the singleton $\{(0,0)\}$ is a null set, but any open neighborhood of the origin has infinite measure.  Nevertheless Theorem 4.8 of \cite{DKS2025} (together with the corrigendum \cite{DKS2025_cor}) shows that for a.e.~$x\in (0,1)$, 
\[\lim_{n\to\infty}\frac{\sum_{k=0}^{n-1}{\bf 1}_S(\F^k(x,1))}{\sum_{k=0}^{n-1}{\bf 1}_R(\F^k(x,1))}=\frac{\mu_{\F}(S)}{\mu_{\F}(R)}\]
for any finite-measure, $\mu_{\F}$-continuity sets $S,R$ with $\mu_{\F}(R)>0$ and $(0,0)\notin\overline S\cup \overline R$.  Note that this conclusion differs slightly from the $\mu_{\F}$-relative equidistribution of $(\F^n(x,1))_{n\ge 0}$ in the sense of Definition \ref{defn: rel. equid.}: $\mu_{\F}$ is not a Radon measure, and the statement is not about relatively compact sets $S, R$.  

If, however, one considers the (metrically isomorphic) dynamical system given by $\F$ restricted to $[0,1]^2\setminus\{(0,0)\}$, then: the restriction of $\mu_{\F}$~\emph{is} a Radon measure; the aforementioned sets $S,R\subset[0,1]^2$ are precisely the relatively compact $\mu_{\F}$-continuity sets in $[0,1]^2\setminus\{(0,0)\}$ with $\mu_{\F}(R)>0$; and the conclusion of Theorem 4.8 of \cite{DKS2025} (and \cite{DKS2025_cor}) is that for a.e.~$x$, $(\F^n(x,1))_{n\ge 0}$ is $\mu_{\F}$-relatively equidistribituted.
\end{remark}

\subsubsection{Relative equidistribution of $\bm F_O$- and $\bm F_O^*$-orbits}\label{subsubsec: Relative equidistribution of bm F_O-orbits}

Theorem \ref{thm: general rel. equid. thm} can be applied in our setting of the (dual) Farey--Ostrowski natural extension $\bm F_O$ (resp., $\bm F_O^*$).  Indeed, it is not difficult to verify that the natural extension $(\bm\Omega,\mathcal{B},\bm\nu,\bm F_O)$ satisfies the running assumptions of \S\ref{subsubsec: Proof of Theorem ref{thm: general rel. equid. thm}} with the metric induced by the $1$-norm $||\cdot ||_1$.  The Farey--Ostrowski system $(\Omega,\mathcal{B},\nu,F_O)$ is a factor of the natural extension $(\bm\Omega,\mathcal{B},\bm\nu,\bm F_O)$ with factor map $\bm\pi(z,z^*)=z$.  By Lemma \ref{lem: uniform convergence bm F_O and bm F_O^*} and the triangle inequality, $\bm F_O$ uniformly contracts fibers.  Together with Theorem \ref{thm: general rel. equid. thm} (and a similar argument in the dual case), this proves:

\begin{thm}\label{thm: NE rel. equid.}
For a.e.~$z\in\Omega$, $(\bm F_O^n(z,z^*))_{n\ge 0}$ is $\bm \nu$-relatively equidistributed for any $z^*\in\Omega^*$.  Similarly, for a.e.~$z^*\in\Omega^*$, $((\bm F_O^*)^n(z,z^*))_{n\ge 0}$ is $\bm \nu$-relatively equidistributed for any $z\in\Omega$.  
\end{thm}

\begin{remark}\label{rmk: dropping relative compactness}
By Definition \ref{defn: rel. equid.}, the first statement of the previous result says that for a.e.~$z\in\Omega$,
\[\lim_{n\to\infty}\frac{\sum_{k=0}^{n-1}\bm 1_{\bm S}(\bm F_O^k(z,z^*))}{\sum_{k=0}^{n-1}\bm 1_{\bm R}(\bm F_O^k(z,z^*))}=\frac{\bm \nu(\bm S)}{\bm \nu(\bm R)}\]
for any $z^*\in\Omega^*$ and any relatively compact $\bm \nu$-continuity sets $\bm S$ and $\bm R$ with $\bm \nu(\bm R)>0$.  For such $z$, the same statement holds with relative-compactness of $\bm S,\bm R$ replaced by relative compactness of $\bm F_O^N(\bm S),\bm F_O^M(\bm R)$ for some $M,N\in\mathbb{Z}$.  Indeed,
\[\lim_{n\to\infty}\frac{\sum_{k=0}^{n-1}\bm 1_{\bm S}(\bm F_O^k(z,z^*))}{\sum_{k=0}^{n-1}\bm 1_{\bm R}(\bm F_O^k(z,z^*))}
=\lim_{n\to\infty}\frac{\sum_{k=N}^{n-1+N}\bm 1_{\bm F_O^N(\bm S)}(\bm F_O^{k}(z,z^*))}{\sum_{k=M}^{n-1+M}\bm 1_{\bm F_O^M(\bm R)}(\bm F_O^{k}(z,z^*))}
=\frac{\bm \nu(\bm F_O^N(\bm S))}{\bm \nu(\bm F_O^M(\bm R))}
=\frac{\bm \nu(\bm S)}{\bm \nu(\bm R)}.\]
An analogous generalisation applies in the dual case.
\end{remark}

\begin{remark}\label{rmk: on AS examples}
A similar analysis leading to Theorem \ref{thm: NE rel. equid.} applies to each of the algorithms mentioned in Remark \ref{rmk: applications of general rel. equid. thm}.  Indeed, these examples are considered in \cite{AS2019}, where they are shown to be `uniformly contracting'---a notion stronger than Definition \ref{defn: uniformly contracts fibers}.
\end{remark}

\subsection{(Inhomogeneous) L\'evy constants}\label{subsec: (Inhomogeneous) Levy constants}

Recall L\'evy's theorem (Theorem \ref{thm: levy}) and the Ito--Nakada inhomogenous version for dual Ostrowski expansions (first statement of Theorem \ref{thm: Ito-Nakada's Levy and BJW}).  Essentially the same proof from \cite{IN1988} (but with $\bm T$) results also in an inhomogenous L\'evy theorem for Ostrowski expansions.  Moreover, the first statement of Theorem \ref{thm: Ito-Nakada's Levy and BJW} can easily be extended to a.e.~$(x^*,y^*)\in\Gamma^*=\Omega^*$.  We summarise these results in the following:

\begin{thm}\label{thm: Ito-Nakada inhomog. Levy}
For a.e.~$(x,y)\in\Delta=\Omega$ and a.e.~$(x^*,y^*)\in\Gamma^*=\Omega^*$, 
\[\lim_{n\to\infty}\frac1n\log q_n=\lim_{n\to\infty}\frac1n\log q_n^*=\lim_{n\to\infty}\frac1n\log |Q_n|=\lim_{n\to\infty}\frac1n\log Q_n^*=\frac{\pi^2}{12\log2}.\]
\end{thm}

In this subsection, we extend these results to contracted (dual) Farey expansions and contracted (dual) Farey--Ostrowski expansions (see also Theorem 5.29 of \cite{DKS2025} and \cite{DKS2025_cor} for the contracted Farey expansion case).  
\begin{thm}\label{thm: inhomog. Levy}
For a.e.~$(x,y)\in\Omega$ and a.e.~$(x^*,y^*)\in\Omega^*$, 
\[\lim_{n\to\infty}\frac1n\log s_n^{\bm R}=\lim_{n\to\infty}\frac1n\log s_n^{*,\bm R}=\lim_{n\to\infty}\frac1n\log |S_n^{\bm R}|=\lim_{n\to\infty}\frac1n\log S_n^{*,\bm R}=\frac{\pi^2}{12\bm\nu(\bm R)}\]
for any relatively compact $\bm\nu$-continuity set $\bm R\subset\bm\Omega$ with $\bm\nu(\bm R)>0$.
\end{thm}

Note that the previous result contains Theorem \ref{thm: simplified inhom. Levy} from the introduction.  To prove this, we need the following lemma (recall $j_n^{\bm R}$ and $j_n^{*,\bm R}$ from \eqref{eqn: znR, HnR, jnR and duals}):
\begin{lem}\label{lem: limit j_n^R/n}
For a.e.~$(x,y)\in\Omega$ and a.e.~$(x^*,y^*)\in\Omega^*$, 
\[\lim_{n\to\infty}\frac{j_n^{\bm R}}{n}=\lim_{n\to\infty}\frac{j_n^{*,\bm R}}{n}=\frac{\log 2}{\bm\nu(\bm R)}\]
for any relatively compact $\bm\nu$-continuity set $\bm R\subset\bm\Omega$ with $\bm\nu(\bm R)>0$.
\end{lem}
\begin{proof}
Fix $\bm z=(x,y,0,0)\in\bm \Omega$ where $z\in\Omega$ belongs to the full-measure set satisfying the first statement of Theorem \ref{thm: NE rel. equid.}, and let $\bm z_n=\bm F_O^n(x,y,0,0)$ and $\bm S\coloneqq\bm F_O^{-1}(\bm \Delta)=(\Omega_{1,0}\times\Omega^*)\sqcup (\Omega_{1,1}\times\Omega_D^*)$.  From \eqref{eqn: j_n}, we have
\[j_n=\sum_{k=0}^{n-1}\bm 1_{\bm S}(\bm z_k),\]
so by Theorem \ref{thm: NE rel. equid.} and Remark \ref{rmk: dropping relative compactness},
\[\lim_{n\to\infty}\frac{j_n^{\bm R}}{n}=\lim_{n\to\infty}\frac{j_{H_n^{\bm R}}}{n}=\lim_{n\to\infty}\frac{\sum_{k=0}^{H_n^{\bm R}-1}\bm 1_{\bm S}(\bm z_k)}{\sum_{k=0}^{H_n^{\bm R}-1}\bm 1_{\bm R}(\bm z_k)}=\frac{\bm\nu(\bm S)}{\bm \nu(\bm R)}=\frac{\bm\nu(\bm \Delta)}{\bm \nu(\bm R)}=\frac{\log 2}{\bm \nu(\bm R)}\]
for any relatively compact $\bm\nu$-continuity set $\bm R$ with $\bm\nu(\bm R)>0$. The proof of the second limit is similar.
\end{proof}

\begin{proof}[Proof of Theorem \ref{thm: inhomog. Levy}]
We prove the statement for $S_n^{\bm R}$; the other limits are similar.  Let $(x,y)\in\Omega$ belong to the full-measure set of points satisfying both Theorem \ref{thm: Ito-Nakada inhomog. Levy} and Lemma \ref{lem: limit j_n^R/n}.  By \eqref{eqn: U_n, S_n in terms of P_j, Q_j}, $|S_n^{\bm R}|=|S_{H_n^{\bm R}}|$ lies between $|Q_{j_n^{\bm R}}|=|Q_{j_{H_n^{\bm R}}}|$ and $|Q_{j_n^{\bm R}+1}|=|Q_{j_{H_n^{\bm R}}+1}|$, so $\frac{1}{n}\log|S_n^{\bm R}|$ lies between
\[\frac{j_n^{\bm R}}{n}\frac1{j_n^{\bm R}}\log |Q_{j_n^{\bm R}}| \qquad \text{and} \qquad \frac{j_n^{\bm R}+1}{n}\frac1{j_n^{\bm R}+1}\log |Q_{j_n^{\bm R}+1}|.\]
By Theorem \ref{thm: Ito-Nakada inhomog. Levy} and Lemma \ref{lem: limit j_n^R/n}, each of these final expressions---hence also $\frac{1}{n}\log|S_n^{\bm R}|$---tends to $\frac{\pi^2}{12\bm\nu(\bm R)}$ as $n\to\infty$.  
\end{proof}

\subsection{(Inhomogeneous) Doeblin--Lenstra limiting distributions}\label{subsec: (Inhomogeneous) Doeblin--Lenstra limiting distributions}

Recall the observables from \eqref{eqn: observables}.  Together, Theorems \ref{thm: approx. of (dual) Farey--Ostrowski expns in terms of orbit} and \ref{thm: NE rel. equid.} yield several limiting distributions analogous to the Doeblin--Lenstra conjecture (Theorem \ref{thm: BJW}; see also Theorem 5.2 of \cite{DKS2025} and \cite{DKS2025_cor} for the contracted Farey expansion case).  Note that---using the fact that $f_{\mathrm{inhom},S}=f_{\mathrm{inhom},S}^*$---the following contains Theorem \ref{thm: simplified inhom. BJW} from the introduction.

\begin{thm}\label{thm: general limiting distributions}
For a.e.~$(x,y)\in\Omega$,
\[\lim_{n\to\infty}\frac1{n}\#\left\{0\le k<n \mid s_k^{\bm R}||s_k^{\bm R}x||<c \right\}=\bm \nu_{\bm R}(f_{\mathrm{hom}}^{-1}([0,c))\cap \bm R),\]
\[\lim_{n\to\infty}\frac1{n}\#\left\{0\le k<n \mid |S_k^{\bm R}|\cdot||S_k^{\bm R}x-y||<c \right\}=\bm \nu_{\bm R}(f_{\mathrm{inhom},S}^{-1}([0,c))\cap \bm R),\]
\[\lim_{n\to\infty}\frac1{n}\#\left\{0\le k<n \mid s_k^{\bm R}||S_k^{\bm R}x-y||<c \right\}=\bm \nu_{\bm R}(f_{\mathrm{inhom},s}^{-1}([0,c))\cap \bm R),\]
and
\[\lim_{n\to\infty}\frac1{n}\#\left\{0\le k<n \mid r_k^{\bm R}||S_k^{\bm R}x-y||<c \right\}=\bm \nu_{\bm R}(f_{\mathrm{inhom},r}^{-1}([0,c))\cap \bm R)\]
for any $c>0$ and any relatively compact $\bm \nu$-continuity set $\bm R\subset\bm \Omega$ with $\bm\nu(\bm R)>0$.  Similarly, for a.e.~$(x^*,y^*)\in\Omega^*$,
\[\lim_{n\to\infty}\frac1{n}\#\left\{0\le k<n \mid s_k^{*,\bm R}||s_k^{*,\bm R}x^*||<c \right\}=\bm \nu_{\bm R}((f_{\mathrm{hom}}^*)^{-1}([0,c))\cap \bm R),\]
\[\lim_{n\to\infty}\frac1{n}\#\left\{0\le k<n \mid S_k^{*,\bm R}||S_k^{*,\bm R}x^*-y^*||<c \right\}=\bm \nu_{\bm R}((f_{\mathrm{inhom},S}^*)^{-1}([0,c))\cap \bm R),\]
\[\lim_{n\to\infty}\frac1{n}\#\left\{0\le k<n \mid s_k^{*,\bm R}||S_k^{*,\bm R}x^*-y^*||<c \right\}=\bm \nu_{\bm R}((f_{\mathrm{inhom},s}^*)^{-1}([0,c))\cap \bm R),\]
and
\[\lim_{n\to\infty}\frac1{n}\#\left\{0\le k<n \mid r_k^{*,\bm R}||S_k^{*,\bm R}x^*-y^*||<c \right\}=\bm \nu_{\bm R}((f_{\mathrm{inhom},r}^*)^{-1}([0,c))\cap \bm R)\]
for any $c>0$ and any relatively compact $\bm \nu$-continuity set $\bm R\subset\bm \Omega$ with $\bm\nu(\bm R)>0$.
\end{thm}
\begin{proof}
Let $z=(x,y)\in\Omega$ belong to the full-measure set of points satisfying the first statement of Theorem \ref{thm: NE rel. equid.}, and let $\bm z=(z,z^*)$ with $z^*=(0,0)$.  For any $c>0$ and $\bm R$ as stated, set $\bm S=f_{\mathrm{hom}}^{-1}([0,c))\cap \bm R$.  Replacing $n$ by $H_n^{\bm R}(\bm z)$ in Theorem \ref{thm: approx. of (dual) Farey--Ostrowski expns in terms of orbit} and Remark \ref{rmk: distance to nearest integer for large n}, we have 
\begin{align*}
\lim_{n\to\infty}\frac1{n}\#\left\{0\le k<n \mid s_k^{\bm R}||s_k^{\bm R}x||<c \right\}=&\lim_{n\to\infty}\frac1{n}\#\left\{0\le k<n \mid \bm F_{O,\bm R}^k(\bm z)\in\bm S \right\}\\
=&\lim_{n\to\infty}\frac{\sum_{k=0}^{n-1}\bm 1_{\bm S}\left(\bm F_{O,\bm R}^k(\bm z)\right)}{\sum_{k=0}^{n-1}\bm 1_{\bm R}\left(\bm F_{O,\bm R}^k(\bm z)\right)}\\
=&\lim_{n\to\infty}\frac{\sum_{k=0}^{n-1}\bm 1_{\bm S}\left(\bm F_{O}^{H_k^{\bm R}(\bm z)}(\bm z)\right)}{\sum_{k=0}^{n-1}\bm 1_{\bm R}\left(\bm F_{O}^{H_k^{\bm R}(\bm z)}(\bm z)\right)}\\
=&\lim_{n\to\infty}\frac{\sum_{k=0}^{H_{n-1}^{\bm R}(\bm z)}\bm 1_{\bm S}\left(\bm F_{O}^k(\bm z)\right)}{\sum_{k=0}^{H_{n-1}^{\bm R}(\bm z)}\bm 1_{\bm R}\left(\bm F_{O}^k(\bm z)\right)}
=\frac{\bm\nu(\bm S)}{\bm\nu(\bm R)}=\bm \nu_{\bm R}(f_{\mathrm{hom}}^{-1}([0,c))\cap \bm R).
\end{align*}
The proofs of the remaining statements are similar.
\end{proof}

For specific regions $\bm R$, the above result (with integration) yields concrete limiting distributions.  We illustrate with an example.

\begin{eg}
\begin{figure}[t]
\includestandalone[width=.6\textwidth]{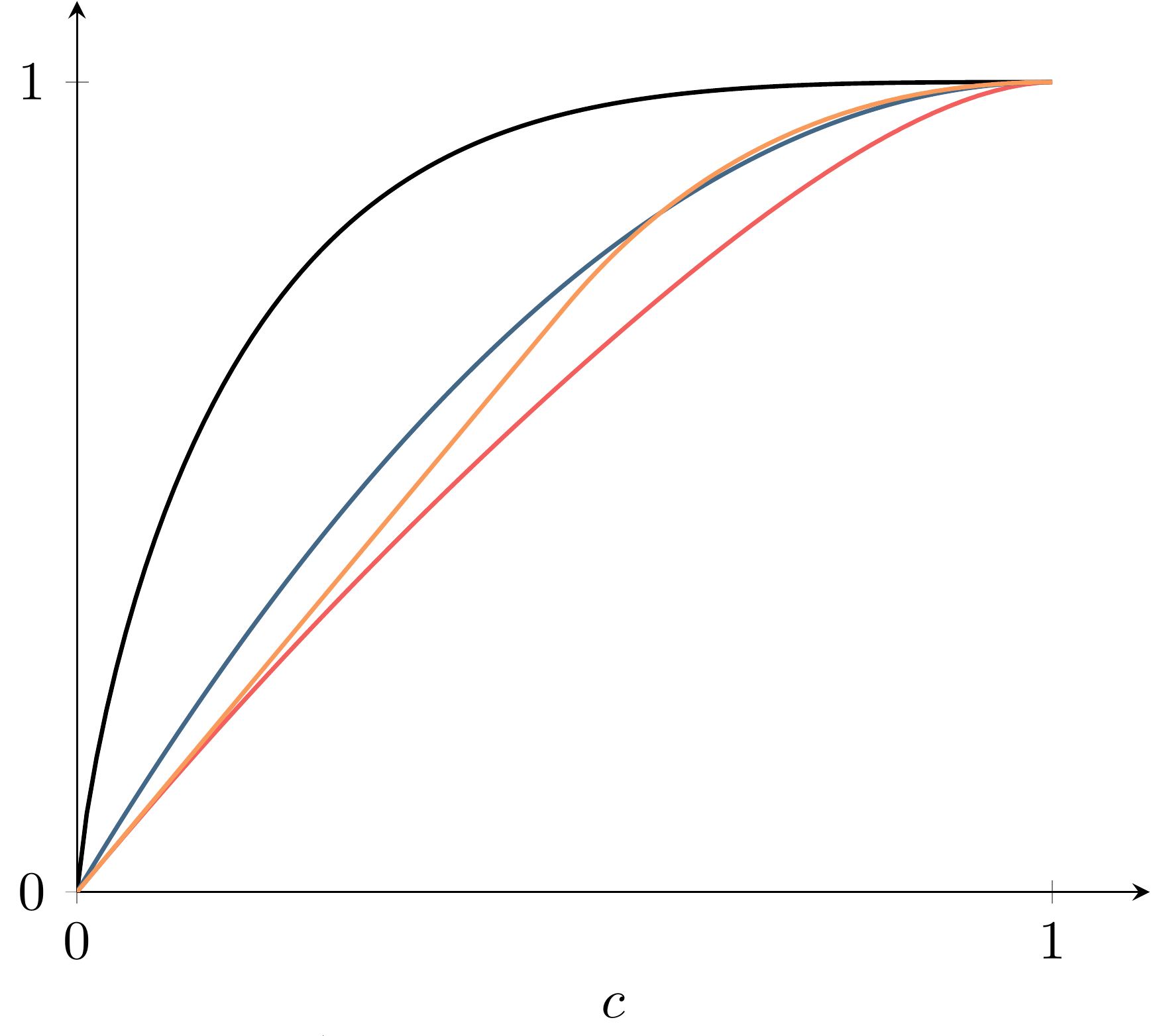}
\caption{Graphs of the limiting distributions of $|Q_k|\cdot||Q_kx-y||$ and $Q_k^*||Q_k^*x^*-y^*||$ (black), of $q_k||Q_kx-y||$ ({\color{myRed} red}), of $q_k^*||Q_k^*x^*-y^*||$ ({\color{myBlue} blue}), and of $q_k||q_kx||$ ({\color{myOrange} orange}).}
\label{fig: limiting distributions}
\end{figure}

Setting $\bm R=\bm \Delta$, we obtain inhomogeneous analogues of the classical Doeblin--Lenstra conjecture for (dual) Ostrowski expansions, complementing Ito and Nakada's result (second statement of Theorem \ref{thm: Ito-Nakada's Levy and BJW}).  Graphs of the following distributions (as well as those of Theorems \ref{thm: BJW} and \ref{thm: Ito-Nakada's Levy and BJW} ) are shown in Figure \ref{fig: limiting distributions}; explicit computations are included in the appendix (\S\ref{subsec: Computations}).

\begin{thm}\label{thm: inhomogeneous BJW for Ostrowski}
For a.e.~$(x,y)\in\Delta$ and $(x^*,y^*)\in\Delta^*$,
\[\lim_{n\to\infty}\frac1{n}\#\left\{0\le k<n \mid q_k||Q_kx-y||<c \right\}
=\begin{cases}
\frac1{\log2}\left(c-\frac{c^2}{4}\right), & c\le 1/2,\\
\frac1{\log2}\left(\frac12(1-c)^2\log \left(\frac{1-c}{c}\right)+\log (2c)-\frac{1}{4}(c+3)(c-1)\right), & c\ge 1/2,
\end{cases}
\]
and
\begin{multline*}
\lim_{n\to\infty}\frac1{n}\#\left\{0\le k<n \mid |Q_k|\cdot||Q_kx-y||<c \right\}=\lim_{n\to\infty}\frac1{n}\#\left\{0\le k<n \mid Q_k^*||Q_k^*x^*-y^*||<c \right\}\\
=\begin{cases}
\frac{1}{\log2}\bigg(c^2\left(\log 2+\frac12\log\left(\frac{c}{1+c}\right)+1\right)\\
 \qquad +c\left(\frac{\pi^2}{12}+\mathrm{Li}_2(-c)+(\log c)^2-(\log 2c)^2-\frac12\right)+\frac12\log(1+c)\bigg), & c\le 1/2,\\
\frac{1}{\log2}\bigg(c^2\left(\log 2+\frac12\log\left(\frac{c}{1+c}\right)-1\right)\\
 \qquad +c\left(\frac{\pi^2}{12}+\mathrm{Li}_2(-c)+(\log c)^2+\frac32\right)+\frac12\log(1+c)-\frac12\bigg), & c\ge 1/2,
\end{cases}
\end{multline*}
for any $c\in(0,1)$.
\end{thm}
\begin{proof}
Set $\bm R=\bm \Delta$.  By \S\ref{subsubsec: (Dual) Ostrowski expansions} $r_k^{\bm R}=q_{k},$ $S_k^{\bm R}=Q_k$ and $S_k^{*,\bm R}=Q_k^*$.   The two statements follow from Theorem \ref{thm: general limiting distributions}, Lemmas \ref{lem: measure of g^-1([0,c)) in bm Delta} and \ref{lem: measure of h^-1([0,c)) in bm Delta} and the fact that $\bm\nu(\bm \Delta)=\log 2$.
\end{proof}
\end{eg}

\begin{remark}
Besides these new limiting distributions, one can also reobtain several existing limiting distributions from the literature via Theorem \ref{thm: general limiting distributions} and integration.  For instance, when $\bm R=\bm \Delta$ as above, one can obtain both Theorem \ref{thm: BJW} and the second statement of Theorem \ref{thm: Ito-Nakada's Levy and BJW}.  The limiting distribution of $s_k^{\bm R}||s_k^{\bm R}x||$ for more general $\bm R=\bm\pi^{-1}(R)$ (together with Remark \ref{rmk: dropping relative compactness}), extends Theorem 5.2 of \cite{DKS2025} (see also \cite{DKS2025_cor}), which itself realises results of \cite{B1990,BY1996,J91} for specific $R\subset[0,1]\times [0,\infty)$ corresponding to certain subsequences of Farey convergents.  
\end{remark}

\section{Appendix}\label{Appendix}

\subsection{Matrix products}\label{subsec: Matrix products}

Suppose $z=(x,y)\in\Delta$, where $x$ and $y$ have {\sc rcf}- and Ostrowski expansions
\[x=[0;a_1,a_2,\dots] \quad \text{and} \quad y=\sum_{n\ge 0}b_{n+1}|\theta_n|,\]
respectively; see \eqref{eqn: Ost. exp'n}.  For each $n\ge 0$, set $\alpha_n\coloneqq p_nQ_n-q_nP_n$, where $p_n/q_n$ denotes the $n^\text{th}$ {\sc rcf}-convergent of $x$, and $P_n$ and $Q_n$ are the integers defined by \eqref{eqn: Qn and Pn}.

\begin{lem}\label{lem: product of B_ab's}
For each $n\ge 1$, 
\[B_{a_1,b_1}\cdots B_{a_n,b_n}=\begin{pmatrix}
p_{n-1} & 0 & p_n\\
\alpha_{n-1} & 1 & \alpha_n\\
q_{n-1} & 0 & q_n\\
\end{pmatrix}
\quad \text{and} \quad 
B_{a_n,b_n}^*\cdots B_{a_1,b_1}^*=\begin{pmatrix}
p_{n-1} & 0 & q_{n-1}\\
(-1)^{n-1}P_n & (-1)^n & (-1)^{n-1}Q_n\\
p_n & 0 & q_n\\
\end{pmatrix}.
\]
\end{lem}
\begin{proof}
The proof is by induction on $n$.  We begin with the first matrix product.  For $n=1$, $P_1=b_1p_0=0$, $Q_1=b_1q_0=b_1$, and 
\[
  \begin{pmatrix}p_0 & 0 & p_1\\
 \alpha_0 & 1 & \alpha _1\\
 q_0 & 0 & q_1\end{pmatrix}
 =\begin{pmatrix}0 & 0 & 1\\
 0 & 1 & b_1\\
 1 & 0 & a_1\end{pmatrix}
=B_{a_1,b_1}.\]
Now suppose the claim is true for some $n\ge 1$, and note that for any $m\ge 0$, $p_mQ_{m+1}-q_mP_{m+1}=\alpha_m$.  Using this, we find
\begin{align*}
\alpha_{n+1}=&p_{n+1}Q_{n+1}-q_{n+1}P_{n+1}\\
=&(a_{n+1}p_n+p_{n-1})Q_{n+1}-(a_{n+1}q_n+q_{n-1})P_{n+1}\\
=&a_{n+1}\alpha_n+p_{n-1}Q_{n+1}-q_{n-1}P_{n+1}\\
=&a_{n+1}\alpha_n+p_{n-1}(Q_n+(-1)^nb_{n+1}q_n)-q_{n-1}(P_n+(-1)^nb_{n+1}p_n)\\
=&a_{n+1}\alpha_n+\alpha_{n-1}+b_{n+1}.
\end{align*}
Using the inductive hypothesis and this computation, 
\[
B_{a_1,b_1}\cdots B_{a_{n+1},b_{n+1}}=
\begin{pmatrix}p_{n-1} & 0 & p_n\\
 \alpha_{n-1} & 1 & \alpha _n\\
 q_{n-1} & 0 & q_n\end{pmatrix}
 \begin{pmatrix}0 & 0 & 1\\
 0 & 1 & b_{n+1}\\
 1 & 0 & a_{n+1}\end{pmatrix}
 =\begin{pmatrix}p_n & 0 & p_{n+1}\\
 \alpha_n & 1 & \alpha _{n+1}\\
 q_n & 0 & q_{n+1}\end{pmatrix}.
\]

Now consider the second matrix product.  For $n=1$,
\[\begin{pmatrix}p_0 & 0 & q_0\\
 P_1 & -1 & Q_1\\
 p_1 & 0 & q_1\end{pmatrix}=
 \begin{pmatrix}0 & 0 & 1\\
 0 & -1 & b_1\\
 1 & 0 & a_1\end{pmatrix}=
 B_{a_1, b_1}^*.
 \]
 Now suppose the claim is true for some $n\ge 1$.  Then 
 \begin{align*}
 B_{a_{n+1},b_{n+1}}^*\cdots B_{a_1,b_1}^*=&
 \begin{pmatrix}0 & 0 & 1\\
 0 & -1 & b_{n+1}\\
 1 & 0 & a_{n+1}\end{pmatrix}
 \begin{pmatrix}p_{n-1} & 0 & q_{n-1}\\
 (-1)^{n-1}P_n & (-1)^n & (-1)^{n-1}Q_n\\
 p_n & 0 & q_n\end{pmatrix}\\
 =&
 \begin{pmatrix}p_n & 0 & q_n\\
 b_{n+1}p_n+(-1)^{n}P_n & (-1)^{n+1} & b_{n+1}q_n+(-1)^{n}Q_n\\
 a_{n+1}p_n+p_{n-1} & 0 & a_{n+1}q_n+q_{n-1}\end{pmatrix}\\
 =&\begin{pmatrix}p_n & 0 & q_n\\
 (-1)^{n}P_{n+1} & (-1)^{n+1} & (-1)^{n}Q_{n+1}\\
 p_{n+1} & 0 & q_{n+1}\end{pmatrix}. \qedhere
\end{align*}
\end{proof}

Continuing with the assumptions above, suppose $x$ and $y$ have Farey- and Farey--Ostrowski expansions
\[x=[(1-\varepsilon_1)/1;(-1)^{\varepsilon_1+1}/(2-\varepsilon_2),(-1)^{\varepsilon_2+1}/(2-\varepsilon_3),\dots] \quad \text{and} \quad y=\sum_{n\ge 0}\delta_{n+1}|\theta_{j_n}|\]
as in \eqref{eqn: Farey expansion} and \eqref{eqn: Farey--Ostrowski expn}, respectively.  Let $u_n$, $t_n$, $s_n$, $r_n$, $U_n$ and $S_n$ be defined as in \eqref{eqn: un, tn, sn, rn} and \eqref{eqn: Sn and Un}.  Moreover, for $n\ge 1$, set
\[w_n\coloneqq \lambda_n\alpha_{j_n}+\alpha_{j_n-1}+\ell_n \quad \text{and} \quad v_n\coloneqq \alpha_{j_n},\]
where $\alpha_{-1}\coloneqq 0$, $j_n$ and $\lambda_n$ are the integers from \eqref{eqn: j_n, lambda_n}, and $\ell_n\coloneqq \min\{\lambda_n,b_{j_{n}+1}\}$.

\begin{lem}\label{lem: appendix: product of M_eps,delta's}
For $n\ge 1$,
\[
M_{\varepsilon_1,\delta_1}\cdots M_{\varepsilon_n,\delta_n}=\begin{pmatrix}
u_n & 0 & t_n\\
w_n & 1 & v_n\\
s_n & 0 & r_n
\end{pmatrix}
\quad \text{and} \quad 
M_{\varepsilon_n,\delta_n}^*\cdots M_{\varepsilon_1,\delta_1}^*=\begin{pmatrix}
u_n & 0 & s_n\\
(-1)^{j_n+1}U_n & (-1)^{j_n} & (-1)^{j_n+1}S_n\\
t_n & 0 & r_n\\
\end{pmatrix}.\]
\end{lem}

\begin{proof}
We begin with the first matrix product.  Let $a,b$ be integers with $a\ge1$ and $0\le b\le a$.  As in the proof of Proposition \ref{prop: T_is_jump_trans}, one finds that if $b<a$, then $M_{0,1}^bM_{0,0}^{a-b-1}M_{1,0}=B_{a,b}$, and if $b=a$, then $M_{0,1}^{a-1}M_{1,1}=B_{a,b}$.  From \eqref{eqn: varepsilon_n, delta_n sequence} and \eqref{eqn: j_n, lambda_n},
\[\begin{pmatrix}
\varepsilon_1\cdots \varepsilon_n\\
\delta_1\cdots \delta_n
\end{pmatrix}=\begin{pmatrix}
\overbrace{0\hspace{11pt}\cdots\hspace{11pt} 01}^{a_1}\hspace{6pt}\cdots \hspace{6pt} \overbrace{0\hspace{11pt}\cdots\hspace{11pt} 01}^{a_{j_n}} \hspace{6pt} \overbrace{0\hspace{11pt}\cdots\hspace{11pt} 00}^{\lambda_n}\\
\underbrace{1\cdots1}_{b_1}\underbrace{0\cdots 0}_{a_1-b_1}\hspace{5pt}\cdots\hspace{5pt} \underbrace{1\cdots1}_{b_{j_n}}\underbrace{0\cdots 0}_{a_{j_n}-b_{j_n}}\hspace{5pt} \underbrace{1\cdots1}_{\ell_n}\underbrace{0\cdots 0}_{\lambda_n-\ell_n}
\end{pmatrix},
\]
so
\[M_{\varepsilon_1,\delta_1}\cdots M_{\varepsilon_n,\delta_n}=B_{a_1,b_1}\cdots B_{a_{j_n},b_{j_n}}M_{0,1}^{\ell_n}M_{0,0}^{\lambda_n-\ell_n}.\]
The result follows from this, Lemma \ref{lem: product of B_ab's} and the fact that 
\[M_{0,1}^{\ell_n}M_{0,0}^{\lambda_n-\ell_n}=\begin{pmatrix}1 & 0 & 0\\
\ell_n & 1 & 0\\
\lambda_n & 0 & 1
\end{pmatrix}.\]

The claim for the second matrix product is proven via induction on $n$.  Suppose $n=1$.  Now $U_1=(-1)^{j_0}\delta_1p_{j_0}=0$ and $S_1=(-1)^{j_0}\delta_1q_{j_0}=\delta_1$, and from \eqref{eqn: j_n}, $j_1=\varepsilon_1$.  Using \eqref{eqn: M_eps,delt^*}, \eqref{eqn: M_eps,delt}, the first statement of this lemma, and these observations, one has
\[M_{\varepsilon_1,\delta_1}^*=\begin{pmatrix}1-\varepsilon_1 & 0 & 1\\ 0 & (-1)^{\varepsilon_1} & (-1)^{\varepsilon_1+1}\delta_1\\ \varepsilon_1 & 0 & 1\end{pmatrix}=\begin{pmatrix}u_1 & 0 & s_1\\ (-1)^{j_1+1}U_1 & (-1)^{j_1} & (-1)^{j_1+1}S_1\\ t_1 & 0 & r_1\end{pmatrix}.\]
Now suppose the statement is true for some $n\ge 1$.  The first statement of this lemma and \eqref{eqn: M_eps,delt} imply
\[\begin{pmatrix}
u_{n+1} & t_{n+1}\\
s_{n+1} & r_{n+1}
\end{pmatrix}
=
\begin{pmatrix}
(1-\varepsilon_{n+1})u_n+t_n & \varepsilon_{n+1}u_n+t_n\\
(1-\varepsilon_{n+1})s_n+r_n & \varepsilon_{n+1}s_n+r_n
\end{pmatrix}.
\]
Using the inductive hypothesis, this observation, the facts that $t_n=p_{j_n}$ and $r_n=q_{j_n}$, and \eqref{eqn: j_n},
\begin{multline*}
M_{\varepsilon_{n+1},\delta_{n+1}}^*\cdots M_{\varepsilon_{1},\delta_1}^*=\begin{pmatrix}1-\varepsilon_{n+1} & 0 & 1\\ 0 & (-1)^{\varepsilon_{n+1}} & (-1)^{\varepsilon_{n+1}+1}\delta_{n+1}\\ \varepsilon_{n+1} & 0 & 1\end{pmatrix}\begin{pmatrix}
u_n & 0 & s_n\\
(-1)^{j_n+1}U_n & (-1)^{j_n} & (-1)^{j_n+1}S_n\\
t_n & 0 & r_n\\
\end{pmatrix}\\
=\begin{pmatrix}
u_{n+1} & 0 & s_{n+1}\\
(-1)^{j_n+\varepsilon_{n+1}+1}((-1)^{j_n}\delta_{n+1}t_n+U_n) & (-1)^{j_n+\varepsilon_{n+1}} & (-1)^{j_n+\varepsilon_{n+1}+1}((-1)^{j_n}\delta_{n+1}r_n+S_n)\\
t_{n+1} & 0 & r_{n+1}\\
\end{pmatrix}\\
=\begin{pmatrix}
u_{n+1} & 0 & s_{n+1}\\
(-1)^{j_{n+1}+1}U_{n+1} & (-1)^{j_{n+1}} & (-1)^{j_{n+1}+1}S_{n+1}\\
t_{n+1} & 0 & r_{n+1}\\
\end{pmatrix}. \qedhere
\end{multline*}
\end{proof}

Now suppose $z^*=(x^*,y^*)\in\Gamma^*$, where $x^*$ and $y^*$ have {\sc rcf}- and dual Ostrowski expansions
\[x^*=[a_0^*;a_1^*,a_2^*,\dots] \quad \text{and} \quad y^*=\sum_{n\ge 0}b_{n}^*\theta_{n-1}^*,\]
respectively; see \eqref{eqn: dual Ost. exp'n}.  Set $\alpha_{n}^*\coloneqq 0,$ $n<0$, and for each $n\ge 0$, $\alpha_n^*\coloneqq p_n^*Q_n^*-q_n^*P_n^*$, where $p_n^*/q_n^*$ denotes the $n^\text{th}$ {\sc rcf}-convergent of $x^*$, and $P_n^*$ and $Q_n^*$ are the integers defined by \eqref{eqn: Qn^* and Pn^*}.

\begin{lem}\label{lem: product of B_ab^*'s}
For each $n\ge 0$,
\[\begin{pmatrix}1 & 0 & a_0^*\\
0 & 1 & -b_0^*\\
0 & 0 & 1\\\end{pmatrix}B_{a_1^*,b_1^*}^*\cdots B_{a_n^*,b_n^*}^*=\begin{pmatrix}
p_{n-1}^* & 0 & p_n^*\\
\alpha_{n-1}^* & (-1)^n & \alpha_n^*\\
q_{n-1}^* & 0 & q_n^*\\
\end{pmatrix}.\]
Moreover, if $a_0^*=b_0^*=0$ (i.e., $z\in\Delta^*$), then for each $n\ge 1$,
\[
B_{a_n^*,b_n^*}\cdots B_{a_1^*,b_1^*}=\begin{pmatrix}
p_{n-1}^* & 0 & q_{n-1}^*\\
P_n^* & 1 & Q_n^*\\
p_n^* & 0 & q_n^*\\
\end{pmatrix}.
\]
\end{lem}
\begin{proof}
The proof is by induction on $n$.  We begin with the first matrix product.  When $n=0$, $P_0^*=b_0^*p_{-1}^*=b_0^*$, $Q_0^*=b_0^*q_{-1}^*=0$, and
\[\begin{pmatrix}
p_{-1}^* & 0 & p_0^*\\
\alpha_{-1}^* & 1 & \alpha_0^*\\
q_{-1}^* & 0 & q_0^*\\
\end{pmatrix}=\begin{pmatrix}
1 & 0 & a_0^*\\
0 & 1 & -b_0^*\\
0 & 0 & 1\\
\end{pmatrix}\]
as desired.  Now suppose the claim is true for some $n\ge 0$, and note that for any $m\ge -1$, $p_m^*Q_{m+1}^*-q_m^*P_{m+1}^*=\alpha_m^*$.  Using this, we find
\begin{align*}
\alpha_{n+1}^*=&p_{n+1}^*Q_{n+1}^*-q_{n+1}^*P_{n+1}^*\\
=&(a_{n+1}^*p_n^*+p_{n-1}^*)Q_{n+1}^*-(a_{n+1}^*q_n^*+q_{n-1}^*)P_{n+1}^*\\
=&a_{n+1}^*\alpha_n^*+p_{n-1}^*Q_{n+1}^*-q_{n-1}^*P_{n+1}^*\\
=&a_{n+1}^*\alpha_n^*+p_{n-1}^*(Q_n^*+b_{n+1}^*q_n^*)-q_{n-1}^*(P_n^*+b_{n+1}^*p_n^*)\\
=&a_{n+1}^*\alpha_n^*+\alpha_{n-1}^*+(-1)^nb_{n+1}^*.
\end{align*}
With the inductive hypothesis and this computation,
\[\begin{pmatrix}1 & 0 & a_0^*\\
0 & 1 & -b_0^*\\
0 & 0 & 1\\\end{pmatrix}B_{a_1^*,b_1^*}^*\cdots B_{a_{n+1}^*,b_{n+1}^*}^*=\begin{pmatrix}
p_{n-1}^* & 0 & p_n^*\\
\alpha_{n-1}^* & (-1)^n & \alpha_n^*\\
q_{n-1}^* & 0 & q_n^*\\
\end{pmatrix}\begin{pmatrix}
0 & 0 & 1\\
0 & -1 & b_{n+1}^*\\
1 & 0 & a_{n+1}^*\\
\end{pmatrix}
=\begin{pmatrix}
p_{n}^* & 0 & p_{n+1}^*\\
\alpha_{n}^* & (-1)^{n+1} & \alpha_{n+1}^*\\
q_{n}^* & 0 & q_{n+1}^*\\
\end{pmatrix}.\]

Now consider the second matrix product (assuming $a_0^*=b_0^*=0$).  When $n=1$, $P_1^*=b_1^*p_0^*=0$ and $Q_1^*=b_1^*q_0^*=b_1^*$, so
\[\begin{pmatrix}
p_{0}^* & 0 & q_{0}^*\\
P_1^* & 1 & Q_1^*\\
p_1^* & 0 & q_1^*\\
\end{pmatrix}=\begin{pmatrix}
0 & 0 & 1\\
0 & 1 & b_1^*\\
1 & 0 & a_1^*
\end{pmatrix}=B_{a_1^*,b_1^*}.\]
Now suppose the claim is true for some $n\ge 1$.  Then
\[
B_{a_{n+1}^*,b_{n+1}^*}\cdots B_{a_1^*,b_1^*}=\begin{pmatrix}
0 & 0 & 1\\
0 & 1 & b_{n+1}^*\\
1 & 0 & a_{n+1}^*
\end{pmatrix}\begin{pmatrix}
p_{n-1}^* & 0 & q_{n-1}^*\\
P_n^* & 1 & Q_n^*\\
p_n^* & 0 & q_n^*\\
\end{pmatrix}
=\begin{pmatrix}
p_{n}^* & 0 & q_{n}^*\\
P_{n+1}^* & 1 & Q_{n+1}^*\\
p_{n+1}^* & 0 & q_{n+1}^*\\
\end{pmatrix}. \qedhere
\]
\end{proof}

Continuing with the assumptions above, suppose $x^*$ and $y^*$ have dual Farey- and dual Farey--Ostrowski expansions
\[x^*=[0/1;1/1,(-1)^{\varepsilon_1^*+1}/(2-\varepsilon_1^*),(-1)^{\varepsilon_2^*+1}/(2-\varepsilon_2^*),(-1)^{\varepsilon_3^*+1}/(2-\varepsilon_3^*),\dots] 
\quad \text{and} \quad
y^*=\sum_{n\ge 0}\delta_{n}^*\theta_{j_n^*}^*\]
as in \eqref{eqn: dual Farey expn} and \eqref{eqn: dual Farey--Ostrowski expn}, respectively.  Let $u_n^*$, $t_n^*$, $s_n^*$, $r_n^*$, $U_n^*$ and $S_n^*$ be defined as in \eqref{eqn: tn^*, un^*, rn^*, sn^*} and \eqref{eqn: Sn^* and Un^*}.  Moreover, for $n\ge 1$, set
 \[w_n^*\coloneqq \lambda_n^*\alpha_{j_n^*}^*+\alpha_{j_n^*-1}^*+(-1)^{j_n^*}\ell_n^*
\quad \text{and} \quad 
v_n^*\coloneqq \alpha_{j_n^*}^* 
\]
where $j_n^*$ and $\lambda_n^*$ are the integers from \eqref{eqn: j_n^*, lambda_n^*} and $\ell_n^*=\max\{\lambda_n^*-(a_{j_n^*+1}^*-b_{j_n^*+1}^*),0\}$.

\begin{lem}\label{lem: appendix: product of M_eps,delta^*'s}
For $n\ge 1$,
\[
M_{\varepsilon_1^*,\delta_1^*}^*\cdots M_{\varepsilon_n^*,\delta_n^*}^*=\begin{pmatrix}
t_n^* & 0 & u_n^*\\
v_n^* & (-1)^{j_n^*+1} & w_n^*\\
r_n^* & 0 & s_n^*
\end{pmatrix}
\quad \text{and} \quad 
M_{\varepsilon_n^*,\delta_n^*}\cdots M_{\varepsilon_1^*,\delta_1^*}=\begin{pmatrix}
t_n^* & 0 & r_n^*\\
U_n^* & 1 & S_n^*\\
u_n^* & 0 & s_n^*\\
\end{pmatrix}.
\]
\end{lem}
\begin{proof}
We begin with the first matrix product.  From \eqref{eqn: varepslon_n^*, delta_n^* sequence} and \eqref{eqn: j_n^*, lambda_n^*},
\[\begin{pmatrix}
\varepsilon_1^*\cdots \varepsilon_n^*\\
\delta_1^*\cdots \delta_n^*
\end{pmatrix}=\begin{cases}
\begin{pmatrix}
\overbrace{0\hspace{13pt}\cdots\hspace{12pt} 0}^{\lambda_n^*}\\
\underbrace{0\cdots0}_{\lambda_n^*-\ell_n^*}\underbrace{1\cdots 1}_{\ell_n^*}
\end{pmatrix}, & j_n^*=-1,\\
\begin{pmatrix}
\overbrace{0\hspace{13pt}\cdots\hspace{12pt} 0}^{a_0^*}\hspace{6pt} \overbrace{10\hspace{11pt}\cdots\hspace{11pt} 0}^{a_1^*}\hspace{6pt}\cdots \hspace{6pt} \overbrace{10\hspace{11pt}\cdots\hspace{11pt} 0}^{a_{j_n^*}^*} \hspace{6pt} \overbrace{10\hspace{11pt}\cdots\hspace{11pt} 0}^{\lambda_n^*}\\
\underbrace{0\cdots0}_{a_0^*-b_0^*}\underbrace{1\cdots 1}_{b_0^*}\hspace{5pt} \underbrace{0\cdots0}_{a_1^*-b_1^*}\underbrace{1\cdots 1}_{b_1^*}\hspace{5pt}\cdots\hspace{5pt} \underbrace{0\cdots0}_{a_{j_n^*}^*-b_{j_n^*}^*}\underbrace{1\cdots 1}_{b_{j_n^*}^*}\hspace{5pt} \underbrace{0\cdots0}_{\lambda_n^*-\ell_n^*}\underbrace{1\cdots 1}_{\ell_n^*}
\end{pmatrix}, & j_n^*\ge 0.
\end{cases}
\]
For $j_n^*=-1$,
\[M_{\varepsilon_1^*,\delta_1^*}^*\cdots M_{\varepsilon_n^*,\delta_n^*}^*=(M_{0,0}^*)^{\lambda_n^*-\ell_n^*}(M_{0,1}^*)^{\ell_n^*}=\begin{pmatrix}1 & 0 & \lambda_n^*\\ 0 & 1 & -\ell_n^*\\ 0 & 0 & 1\end{pmatrix}=\begin{pmatrix}
t_n^* & 0 & u_n^*\\
v_n^* & (-1)^{j_n^*+1} & w_n^*\\
r_n^* & 0 & s_n^*
\end{pmatrix}.\]
Suppose $j_n^*\ge 0$.  One verifies that for integers $0\le b\le a$, $(M_{0,0}^*)^{a-b}(M_{0,1}^*)^{b}=\left(\begin{smallmatrix}1 & 0 & a\\ 0 & 1 & -b\\ 0 & 0 & 1\end{smallmatrix}\right)$, and---as in the proof of Proposition \ref{prop: T^*_is_induced_trans}---for $a>0$, if $b<a$, then $M_{1,0}^*(M_{0,0}^*)^{a-b-1}(M_{0,1}^*)^b=B_{a,b}^*$, while if $b=a$, then $M_{1,1}^*(M_{0,1}^*)^{a-1}=B_{a,b}^*$.  
Using this and Lemma \ref{lem: product of B_ab^*'s},
\begin{multline*}
M_{\varepsilon_1^*,\delta_1^*}^*\cdots M_{\varepsilon_n^*,\delta_n^*}^*=\begin{pmatrix}1 & 0 & a_0^*\\
0 & 1 & -b_0^*\\
0 & 0 & 1\\\end{pmatrix}B_{a_1^*,b_1^*}^*\cdots B_{a_{j_n}^*,b_{j_n}^*}^*B_{\lambda_n^*,\ell_n^*}^*\\
=\begin{pmatrix}
p_{j_n^*-1}^* & 0 & p_{j_n^*}^*\\
\alpha_{j_n^*-1}^* & (-1)^{j_n^*} & \alpha_{j_n^*}^*\\
q_{j_n^*-1}^* & 0 & q_{j_n^*}^*\\
\end{pmatrix}\begin{pmatrix}
0 & 0 & 1\\
0 & -1 & \ell_n^*\\
1 & 0 & \lambda_n^*
\end{pmatrix}
=\begin{pmatrix}
t_n^* & 0 & u_n^*\\
v_n^* & (-1)^{j_n^*+1} & w_n^*\\
r_n^* & 0 & s_n^*
\end{pmatrix}.
\end{multline*}

The claim for the second matrix product is proven via induction on $n$.  When $n=1$, we have $(j_1^*,\lambda_1^*)=(\varepsilon_1^*-1,1)$, so 
\begin{multline*}
\begin{pmatrix}
t_1^* & 0 & r_1^*\\
U_1^* & 1 & S_1^*\\
u_1^* & 0 & s_1^*
\end{pmatrix}=
\begin{pmatrix}
p_{j_1^*}^* & 0 & q_{j_1^*}^*\\
\delta_1^*p_{j_1^*}^* & 1 & \delta_1^*q_{j_1^*}^*\\
\lambda_1^*p_{j_1^*}^*+p_{j_1^*-1}^* & 0 & \lambda_1^*q_{j_1^*}^*+q_{j_1^*-1}^*
\end{pmatrix}
=\left\{\begin{array}{lr}
\begin{pmatrix}
p_{-1}^* & 0 & q_{-1}^*\\
\delta_1^*p_{-1}^* & 1 & \delta_1^*q_{-1}^*\\
p_{-1}^*+p_{-2}^* & 0 & q_{-1}^*+q_{-2}^*
\end{pmatrix}, & \varepsilon_1^*=0\\
\begin{pmatrix}
p_0^* & 0 & q_0^*\\
\delta_1^*p_0^* & 1 & \delta_1^*q_0^*\\
p_0^*+p_{-1}^* & 0 & q_0^*+q_1^*
\end{pmatrix}, & \varepsilon_1^*=1
\end{array}\right\}\\
=\left\{\begin{array}{lr}
\begin{pmatrix}
1 & 0 & 0\\
\delta_1^* & 1 & 0\\
1 & 0 & 1
\end{pmatrix}, & \varepsilon_1^*=0\\
\begin{pmatrix}
0 & 0 & 1\\
0 & 1 & \delta_1^*\\
1 & 0 & 1
\end{pmatrix}, & \varepsilon_1^*=1
\end{array}\right\}
=M_{\varepsilon_1^*,\delta_1^*}.
\end{multline*}
Now suppose the statement is true for some $n\ge 1$.  The first statement of this lemma and Equation \eqref{eqn: M_eps,delt^*} imply 
\[\begin{pmatrix}
t_{n+1}^* & u_{n+1}^*\\
r_{n+1}^* & s_{n+1}^*
\end{pmatrix}
=
\begin{pmatrix}
(1-\varepsilon_{n+1}^*)t_n^*+\varepsilon_{n+1}^*u_n^* & t_n^*+u_n^*\\
(1-\varepsilon_{n+1}^*)r_n^*+\varepsilon_{n+1}^*s_n^* & r_n^*+s_n^*
\end{pmatrix}.\]
Using the inductive hypothesis, this observation and the facts that $t_{n+1}^*=p_{j_{n+1}^*}^*$ and $r_{n+1}^*=q_{j_{n+1}^*}^*$,
\begin{multline*}
M_{\varepsilon_{n+1}^*,\delta_{n+1}^*}\cdots M_{\varepsilon_1^*,\delta_1^*}=\begin{pmatrix}
1-\varepsilon_{n+1}^* & 0 & \varepsilon_{n+1}^*\\
(1-\varepsilon_{n+1}^*)\delta_{n+1}^* & 1 & \varepsilon_{n+1}^*\delta_{n+1}^*\\
1 & 0 & 1
\end{pmatrix}
\begin{pmatrix}
t_n^* & 0 & r_n^*\\
U_n^* & 1 & S_n^*\\
u_n^* & 0 & s_n^*
\end{pmatrix}\\
=\begin{pmatrix}
t_{n+1}^* & 0 & r_{n+1}^*\\
U_n^*+\delta_{n+1}^*t_{n+1}^* & 1 & S_n^*+\delta_{n+1}^*r_{n+1}^*\\
u_{n+1}^* & 0 & s_{n+1}^*
\end{pmatrix}
=\begin{pmatrix}
t_{n+1}^* & 0 & r_{n+1}^*\\
U_{n+1}^* & 1 & S_{n+1}^*\\
u_{n+1}^* & 0 & s_{n+1}^*
\end{pmatrix}. \qedhere
\end{multline*}
\end{proof}

\subsection{Computations}\label{subsec: Computations}

The following two lemmas are used in the proof of Theorem \ref{thm: inhomogeneous BJW for Ostrowski}.

\begin{lem}\label{lem: measure of g^-1([0,c)) in bm Delta}
For any $c\in[0,1)$,
\[\bm \nu(f_{\mathrm{inhom},r}^{-1}([0,c))\cap \bm \Delta)=
\begin{cases}
c-\frac{c^2}{4}, & c\le 1/2,\\
\frac12(1-c)^2\log \left(\frac{1-c}{c}\right)+\log (2c)-\frac{1}{4}(c+3)(c-1), & c\ge 1/2.
\end{cases}\]
\end{lem}
\begin{proof}
Set $\bm S=f_{\mathrm{inhom},r}^{-1}([0,c))\cap \bm \Delta$.  By definition of $\bm \Delta=(\Delta\times\Delta_D^*)\sqcup(\Delta_D\times\Delta_U^*)$, $\bm \nu$ and $f_{\mathrm{inhom},r}$ (see \eqref{eqn: bm Delta}, \eqref{eqn: bm nu density} and \eqref{eqn: observables}),
\begin{align*}
\bm\nu(\bm S)=&\int_{0}^{1}\int_{0}^{1}\int_{0}^{\min\{1,c(1+xx^*)\}}\int_{-x^*}^{1-x^*}\frac{dy^*dydx^*dx}{(1+xx^*)^3}
  +\int_{0}^{1}\int_{0}^{1}\int_{0}^{\min\{x,c(1+xx^*)\}}\int_{1-x^*}^{1}\frac{dy^*dydx^*dx}{(1+xx^*)^3}\\
=&\int_{0}^{1}\int_{0}^{1}\frac{\min\{1,c(1+xx^*)\}}{(1+xx^*)^3}dx^*dx
  +\int_{0}^{1}\int_{0}^{1}\frac{x^*\min\{x,c(1+xx^*)\}}{(1+xx^*)^3}dx^*dx.
\end{align*}
Set
\[I_1\coloneqq \int_{0}^{1}\int_{0}^{1}\frac{\min\{1,c(1+xx^*)\}}{(1+xx^*)^3}dx^*dx
 \quad \text{and} \quad 
 I_2\coloneqq \int_{0}^{1}\int_{0}^{1}\frac{x^*\min\{x,c(1+xx^*)\}}{(1+xx^*)^3}dx^*dx.\]
We compute
\begin{align*}
I_1=&\int_{0}^{1}\int_{0}^{1}\frac{\min\{1,c(1+xx^*)\}}{(1+xx^*)^3}dx^*dx \displaybreak[0]\\
=&\int_{0}^{1}\int_{0}^{\min\{1,(1-c)/cx\}}\frac{c}{(1+xx^*)^2}dx^*dx
  +\int_{0}^{1}\int_{\min\{1,(1-c)/cx\}}^{1}\frac{1}{(1+xx^*)^3}dx^*dx \displaybreak[0]\\
=&\int_{0}^{\min\{1,(1-c)/c\}}\int_{0}^{1}\frac{c}{(1+xx^*)^2}dx^*dx
  +\int_{\min\{1,(1-c)/c\}}^{1}\int_{0}^{(1-c)/cx}\frac{c}{(1+xx^*)^2}dx^*dx\\
  &+\int_{\min\{1,(1-c)/c\}}^{1}\int_{(1-c)/cx}^{1}\frac{1}{(1+xx^*)^3}dx^*dx \displaybreak[0]\\
=&\int_{0}^{\min\{1,(1-c)/c\}}\left(\frac{c}{x}-\frac{c}{x(1+x)}\right)dx
  +\int_{\min\{1,(1-c)/c\}}^{1}\left(\frac{c}{x}-\frac{c^2}{x}\right)dx
  +\int_{\min\{1,(1-c)/c\}}^{1}\left(\frac{c^2}{2x}-\frac{1}{2x(1+x)^2}\right) dx \displaybreak[0]\\  
=&\int_{0}^{\min\{1,(1-c)/c\}}\frac{c}{1+x}dx
  +\int_{\min\{1,(1-c)/c\}}^{1}\left(\frac{c}{x}-\frac{c^2}{2x}-\frac{1}{2x(1+x)^2}\right)dx \displaybreak[0]\\    
=&c\log(1+m(c))+\left(\frac12\log2-\frac14\right)-\left(\left(c-\frac{c^2}{2}\right)\log m(c)-\frac12\log\left(\frac{m(c)}{1+m(c)}\right)-\frac{1}{2(1+m(c))}\right),
\end{align*}
where $m(c)\coloneqq \min\{1,(1-c)/c\}$.  Using $m(c)=1$ if and only if $c\le 1/2$, the previous line simplifies to 
\[I_1=\begin{cases}
c\log 2, & c\le 1/2,\\
\frac12(c^2-2c+1)\log(1-c)-\frac{c^2}{2}\log c +\frac{c}{2}-\frac14+\frac12\log2, & c\ge 1/2.
\end{cases}\]

Next, 
\begin{align*}
I_2=& \int_{0}^{1}\int_{0}^{1}\frac{x^*\min\{x,c(1+xx^*)\}}{(1+xx^*)^3}dx^*dx\\
=&\int_{0}^{c}\int_{0}^{1}\frac{xx^*}{(1+xx^*)^3}dx^*dx
  +\int_{c}^{1}\int_{\min\{1,(x-c)/cx\}}^{1}\frac{xx^*}{(1+xx^*)^3}dx^*dx
  +\int_{c}^{1}\int_{0}^{\min\{1,(x-c)/cx\}}\frac{cx^*}{(1+xx^*)^2}dx^*dx\\
=&\int_{0}^{c}\int_{0}^{1}\frac{xx^*}{(1+xx^*)^3}dx^*dx
  +\int_{c}^{\min\{1,c/(1-c)\}}\int_{(x-c)/cx}^{1}\frac{xx^*}{(1+xx^*)^3}dx^*dx\\
  &+\int_{c}^{\min\{1,c/(1-c)\}}\int_{0}^{(x-c)/cx}\frac{cx^*}{(1+xx^*)^2}dx^*dx
  +\int_{\min\{1,c/(1-c)\}}^{1}\int_{0}^{1}\frac{cx^*}{(1+xx^*)^2}dx^*dx\\
=&\int_{0}^{c}\frac{x}{2(1+x)^2}dx
  +\int_{c}^{\min\{1,c/(1-c)\}}\left(\frac{c}{x^2}-\frac{c^2}{2x^3}-\frac{1+2x}{2x(1+x)^2}\right)dx\\
  &+\int_{c}^{\min\{1,c/(1-c)\}}\left(\frac{c}{x^2}\log\left(\frac{x}{c}\right)-\frac{c}{x^2}+\frac{c^2}{x^3}\right)dx
  +\int_{\min\{1,c/(1-c)\}}^{1}\left(\frac{c}{x^2}\log(1+x)-\frac{c}{x(1+x)}\right)dx\\
=&\int_{0}^{c}\frac{x}{2(1+x)^2}dx
  +\int_{c}^{\min\{1,c/(1-c)\}}\left(\frac{c}{x^2}\log\left(\frac{x}{c}\right)+\frac{c^2}{2x^3}-\frac{1+2x}{2x(1+x)^2}\right)dx\\
  &+\int_{\min\{1,c/(1-c)\}}^{1}\left(\frac{c}{x^2}\log(1+x)-\frac{c}{x(1+x)}\right)dx.
\end{align*}
Recycling notation and now letting $m(c)\coloneqq \min\{1,c/(1-c)\}$, we have
\begin{align*}
I_2=&\left(\frac{1}{2}\log(1+c)+\frac{1}{2(1+c)}-\frac{1}{2}\right)
  +\bigg(\frac{1}{2}\log\left(\frac{1+m(c)}{m(c)}\right)-\frac{c}{m(c)}\left(\log\left(\frac{m(c)}{c}\right)+1\right)+\frac{1}{2(1+m(c))}-\frac{c^2}{4m(c)^2}\bigg)\\
  &-\left(\frac{1}{2}\log\left(\frac{1+c}{c}\right)-1+\frac{1}{2(1+c)}-\frac{1}{4}\right)+\left(\frac{c}{m(c)}\log(1+m(c))-c\log2\right)\\    
=&\frac{1}{2}\log c + \frac{3}{4} + \frac{c}{m(c)}\log\left(\frac{c(1+m(c))}{m(c)}\right) + \frac{1}{2}\log\left(\frac{1+m(c)}{m(c)}\right)-\frac{c}{m(c)}+\frac{1}{2(1+m(c))}-\frac{c^2}{4m(c)^2}-c\log2.\\      
\end{align*}
Using the fact that $m(c)=1$ if and only if $c\ge 1/2$, the previous line simplifies to 
\[
I_2=\begin{cases}
c-\frac{c^2}{4}-c\log 2 & c\le 1/2,\\
\left(c+\frac12\right)\log c+\frac12 \log 2-\frac{c^2}{4}-c+1 & c\ge 1/2.
\end{cases}
\]
Using $\bm\nu(\bm S)=I_1+I_2$ and rearranging terms gives the result. 
\end{proof}

\begin{lem}\label{lem: measure of h^-1([0,c)) in bm Delta}
For any $c\in(0,1]$,
\begin{multline*}\bm \nu(f_{\mathrm{inhom},S}^{-1}([0,c))\cap \bm \Delta)=\bm \nu((f_{\mathrm{inhom},S}^*)^{-1}([0,c))\cap \bm \Delta)\\
=\begin{cases}
c^2\left(\log 2+\frac12\log\left(\frac{c}{1+c}\right)+1\right)\\
 \qquad +c\left(\frac{\pi^2}{12}+\mathrm{Li}_2(-c)+(\log c)^2-(\log 2c)^2-\frac12\right)+\frac12\log(1+c), & c\le 1/2,\\
c^2\left(\log 2+\frac12\log\left(\frac{c}{1+c}\right)-1\right)\\
 \qquad +c\left(\frac{\pi^2}{12}+\mathrm{Li}_2(-c)+(\log c)^2+\frac32\right)+\frac12\log(1+c)-\frac12, & c\ge 1/2.
\end{cases}
\end{multline*}
\end{lem}
\begin{proof}
Set $\bm S=f_{\mathrm{inhom},S}^{-1}([0,c))\cap \bm \Delta$.  By definition of $\bm \Delta=(\Delta_D\times\Delta^*)\sqcup(\Delta_U\times\Delta_D^*)$, $\bm \nu$ and $f_{\mathrm{inhom},S}=f_{\mathrm{inhom},S}^*$ (see \eqref{eqn: bm Delta}, \eqref{eqn: bm nu density} and \eqref{eqn: observables}),
\begin{align*}
\bm\nu(\bm S)=&\int_{0}^{1} \int_{0}^{1} \int_{0}^{x} \int_{\max\{-x^*,-c(1+xx^*)/y\}}^{\min\{1,c(1+xx^*)/y\}} \frac{dy^*dydx^*dx}{(1+xx^*)^3}
 +\int_{0}^{1} \int_{0}^{1} \int_{x}^{1} \int_{\max\{-x^*,-c(1+xx^*)/y\}}^{\min\{1-x^*,c(1+xx^*)/y\}} \frac{dy^*dydx^*dx}{(1+xx^*)^3} \displaybreak[0]\\
=&\int_{0}^{1} \int_{0}^{1} \int_{0}^{x} \left(\min\{1,c(1+xx^*)/y\}+\min\{x^*,c(1+xx^*)/y\}\right) \frac{dydx^*dx}{(1+xx^*)^3}\\
&+\int_{0}^{1} \int_{0}^{1} \int_{x}^{1} \left(\min\{1-x^*,c(1+xx^*)/y\}+\min\{x^*,c(1+xx^*)/y\}\right) \frac{dydx^*dx}{(1+xx^*)^3}.
\end{align*}
Setting
\[I_1\coloneqq \int_{0}^{1} \int_{0}^{1} \int_{0}^{x} \min\{1,c(1+xx^*)/y\} \frac{dydx^*dx}{(1+xx^*)^3}, \quad I_2\coloneqq \int_{0}^{1} \int_{0}^{1} \int_{0}^{1} \min\{x^*,c(1+xx^*)/y\} \frac{dydx^*dx}{(1+xx^*)^3}\]
and 
\[I_3\coloneqq \int_{0}^{1} \int_{0}^{1} \int_{x}^{1} \min\{1-x^*,c(1+xx^*)/y\} \frac{dydx^*dx}{(1+xx^*)^3},\]
we thus have $\bm \nu(\bm S)=I_1+I_2+I_3$.  Note that with a change of variables $u=y/x$,{}
\[\int_{0}^{x} \min\{1,c(1+xx^*)/y\} dy=\int_{0}^{1} \min\{x,c(1+xx^*)/u\} du.\]
Using this, a relabeling of variables and Fubini's theorem, it follows that $I_1=I_2$, and we compute 
\begin{align*}
I_1=&I_2=\int_{0}^{1} \int_{0}^{1} \int_{0}^{1} \min\{x^*,c(1+xx^*)/y\} \frac{dydx^*dx}{(1+xx^*)^3} \displaybreak[0]\\
=&\int_{0}^{1} \int_{0}^{1} \int_{0}^{\min\{1,c(1+xx^*)/x^*\}} \frac{x^*}{(1+xx^*)^3}dydx^*dx + \int_{0}^{1} \int_{0}^{1} \int_{\min\{1,c(1+xx^*)/x^*\}}^1 \frac{c}{y(1+xx^*)^2}dydx^*dx \displaybreak[0]\\
=&\int_{0}^{1} \int_{0}^{1} \frac{x^*\min\{1,c(1+xx^*)/x^*\}}{(1+xx^*)^3}dx^*dx - \int_{0}^{1} \int_{0}^{1} \frac{c\log \min\{1,c(1+xx^*)/x^*\}}{(1+xx^*)^2}dx^*dx \displaybreak[0] \\
=&\int_{0}^{1} \int_{0}^{\min\{1,c/(1-cx)\}} \frac{x^*}{(1+xx^*)^3}dx^*dx + \int_{0}^{1} \int_{\min\{1,c/(1-cx)\}}^1 \frac{c}{(1+xx^*)^2}dx^*dx\\
 &+ \int_{0}^{1} \int_{\min\{1,c/(1-cx)\}}^1 \frac{c(\log x^*-\log c(1+xx^*))}{(1+xx^*)^2}dx^*dx \displaybreak[0] \\
=&\int_{0}^{\min\{1,(1-c)/c\}} \int_{0}^{c/(1-cx)} \frac{x^*}{(1+xx^*)^3}dx^*dx + \int_{\min\{1,(1-c)/c\}}^1 \int_{0}^{1} \frac{x^*}{(1+xx^*)^3}dx^*dx\\
 &+ \int_{0}^{\min\{1,(1-c)/c\}} \int_{c/(1-cx)}^1 \frac{c(1+\log x^*-\log c(1+xx^*))}{(1+xx^*)^2}dx^*dx \displaybreak[0] \\
=&\int_{0}^{\min\{1,(1-c)/c\}} \frac{c^2}{2}dx
 + \int_{\min\{1,(1-c)/c\}}^1 \frac{1}{2(1+x)^2}dx
 - \int_{0}^{\min\{1,(1-c)/c\}} \frac{c}{1+x}\log c(1+x)dx \displaybreak[0] \\
 =&\frac{c^2}{2}\min\{1,(1-c)/c\}
 + \frac{1}{2(1+\min\{1,(1-c)/c\})}-\frac{1}{4}\\
 &- \frac{c}{2}\left((\log c(1+\min\{1,(1-c)/c\}))^2-(\log c)^2\right) \displaybreak[0] \\
 =&\begin{cases}
\frac{c^2}{2}  - \frac{c}{2}\left((\log 2c)^2-(\log c)^2\right), & c\le 1/2,\\
\frac{c(1-c)}{2} + \frac{c}{2}-\frac{1}{4}
 + \frac{c}{2}(\log c)^2, & c\ge 1/2.
 \end{cases}
\end{align*}

On the other hand,
\begin{align*}
I_3=&\int_{0}^{1} \int_{0}^{1} \int_{x}^{1} \min\{1-x^*,c(1+xx^*)/y\} \frac{dydx^*dx}{(1+xx^*)^3} \displaybreak[0] \\
=& \int_{0}^{1} \int_{0}^{1} \int_{0}^{1} \min\{1-x^*,c(1+xx^*)/y\} \frac{dydx^*dx}{(1+xx^*)^3}
 - \int_{0}^{1} \int_{0}^{1} \int_{0}^{x} \min\{1-x^*,c(1+xx^*)/y\} \frac{dydx^*dx}{(1+xx^*)^3} \displaybreak[0] \\
=& \int_{0}^{1} \int_{0}^{1} \int_{0}^{\min\{1,c(1+xx^*)/(1-x^*)\}} \frac{1-x^*}{(1+xx^*)^3} dydx^*dx
 + \int_{0}^{1} \int_{0}^{1} \int_{\min\{1,c(1+xx^*)/(1-x^*)\}}^1 \frac{c}{y(1+xx^*)^2} dydx^*dx\\
 &- \int_{0}^{1} \int_{0}^{1} \int_{0}^{\min\{x,c(1+xx^*)/(1-x^*)\}} \frac{1-x^*}{(1+xx^*)^3} dydx^*dx
 - \int_{0}^{1} \int_{0}^{1} \int_{\min\{x,c(1+xx^*)/(1-x^*)\}}^x \frac{c}{y(1+xx^*)^2} dydx^*dx \displaybreak[0] \\
=& \int_{0}^{1} \int_{0}^{1} \left( \frac{(1-x^*)\min\{1,c(1+xx^*)/(1-x^*)\}}{(1+xx^*)^3}
 - \frac{c\log \min\{1,c(1+xx^*)/(1-x^*)\}}{(1+xx^*)^2} \right) dx^*dx\\
 &- \int_{0}^{1} \int_{0}^{1} \left( \frac{(1-x^*)\min\{x,c(1+xx^*)/(1-x^*)\}}{(1+xx^*)^3}
 + \frac{c(\log x - \log \min\{x,c(1+xx^*)/(1-x^*)\})}{(1+xx^*)^2} \right) dx^*dx \displaybreak[0] \\ 
=& \int_{0}^{1} \int_{0}^{(1-c)/(1+cx)} \frac{c(1-\log (c(1+xx^*)/(1-x^*)))}{(1+xx^*)^2} dx^*dx
 + \int_{0}^{1} \int_{(1-c)/(1+cx)}^1 \frac{1-x^*}{(1+xx^*)^3} dx^*dx\\
 &- \bigg(\int_{0}^{c}\int_{0}^{1} \frac{(1-x^*)x}{(1+xx^*)^3} dx^*dx
 + \int_{c}^{1}\int_{0}^{(x-c)/(x(1+c))} \frac{c(1+\log x-\log (c(1+xx^*)/(1-x^*)))}{(1+xx^*)^2} dx^* dx\\
 &+ \int_{c}^{1}\int_{(x-c)/(x(1+c))}^{1} \frac{(1-x^*)x}{(1+xx^*)^3} dx^* dx\bigg) \displaybreak[0] \\
=& \int_{0}^{1} \left(-\frac{c\log c}{1+x}\right) dx
 + \int_{0}^{1} \frac{c^2}{2(1+x)} dx
 - \left(\int_{0}^{c} \frac{x}{2(1+x)} dx
 + \int_{c}^{1} \left(-\frac{c(\log c - \log x)}{1+x}\right) dx
 + \int_{c}^{1} \frac{c^2}{2x(1+x)} dx\right) \displaybreak[0] \\
=& -(\log 2) c (\log c)
 + (\log 2)\frac{c^2}{2}\\
 &- \left(\frac{c-\log(1+c)}{2}
 + c(\mathrm{Li}_2(-1)-\mathrm{Li}_2(-c)-(\log 2)(\log c))
 + \frac{c^2}{2}(\log(1+c)-\log c-\log 2)\right) \displaybreak[0] \\
=&(\log 2) c^2+\frac{c^2}{2}\log \left(\frac{c}{1+c}\right)+\frac12 \log (1+c)+\frac{\pi^2}{12}c+c\mathrm{Li}_2(-c)-\frac{c}{2}.
\end{align*}

Using the fact that $\bm \nu(\bm S)=I_1+I_2+I_3$ and rearranging terms gives the result.
\end{proof}


\bibliography{bib/bib}
\bibliographystyle{acm}

\end{document}